\documentclass[11pt,a4paper]{article}
\usepackage[margin=27mm]{geometry}
\usepackage[T1]{fontenc}
\usepackage{lmodern}
\usepackage{amsmath,amssymb,amsthm,mathtools}
\usepackage{microtype}
\usepackage[hidelinks]{hyperref}
\usepackage{xcolor}
\usepackage[norefs,nocites,ignoreunlbld]{refcheck}
\ifdefined\XeTeXversion
  \catcode"2013=13 \catcode"2019=13
  \def–{\textendash}\def’{\textquoteright}
\fi
\numberwithin{equation}{section}
\newtheorem{theorem}{Theorem}[section]

\newtheorem{lemma}[theorem]{Lemma}
\newtheorem{proposition}[theorem]{Proposition}
\newtheorem{corollary}[theorem]{Corollary}
\theoremstyle{remark}
\newtheorem{remark}[theorem]{Remark}
\newcommand{\R}{\mathbb R}
\newcommand{\Sph}{\mathbb S}
\newcommand{\dd}{\,\mathrm d}
\newcommand{\im}{\operatorname{Im} }
\newcommand{\osc}{\operatorname{osc}}
\newcommand{\Div}{\operatorname{div} }
\newcommand{\diam}{\operatorname{diam}}
\newcommand{\Hess}{\operatorname{Hess}}
\title{Energy identities, no-neck convergence and min–max constructions for $n$-harmonic maps}
\author{Gianmichele Di Matteo \and Tobias Lamm}
\date{}
\begin{document}
\maketitle
\begin{abstract}
We study regular critical maps $M^n\to N$ of the Sacks--Uhlenbeck energies $E_{p,\delta}$ on closed manifolds,
$n\ge2$, as $p\searrow n$ and $\delta\searrow0$. Assuming only a uniform bound on the $n$-energy $D_n$,
we compute the limits of both energies along a subsequence. If $S$ denotes the sum of the $n$-energies of the
base map and the bubbles, then $\lim E_{p,\delta}-S=n(\lim D_n-S)$. The energy
identity holds precisely when $(p-n)\log(1/\rho)\to0$ at every bubble scale $\rho$. No-neck convergence is equivalent
to $(p-n)^{1/n}\log(1/\rho)\to0$ at every such scale. For smooth critical maps into homogeneous targets both
conclusions hold without an entropy assumption, and $\|\nabla u\|_\infty\le C(p-n)^{-A}$ for $p>n$ close to $n$.

Below the first bubbling threshold we realize min-max widths on the original domain. When bubbling
is possible, we use the energy identity to prove multiplicity. For every $n\ge3$ we find an open set of smooth
metrics on $\Sph^{n+1}$ admitting at least $n+3$ inequivalent non-constant $n$-harmonic maps from the round
$\Sph^n$. We also construct smooth metrics on $\Sph^n\times\Sph^1$ admitting infinitely many non-minimizing $n$-harmonic
spheres of degree one under projection onto $\Sph^n$. Their distinct energies converge from above to the minimum in their homotopy class.
\end{abstract}
\medskip
\noindent\textbf{Keywords.} $n$-harmonic maps, bubbling, no-neck convergence, min-max methods.
\par\smallskip
\noindent\textbf{2020 Mathematics Subject Classification.}
58E20, 53C43, 35J60.

\section{Introduction}\label{sec.introduction}
Let $(M^n,g)$ and $(N,h)$ be smooth, closed and connected Riemannian manifolds, with $n\geq2$.
For $p\in(1,+\infty)$, the $p$-Dirichlet energy of a map $u\in W^{1,p}(M;N)$ is defined as
\begin{equation} D_p(u;\Omega):=\tfrac1p\int_\Omega |\nabla u|^p\,d\mu_g,
 \quad D_p(u):=D_p(u;M),
\end{equation}
where $\Omega\subseteq M$ and $|\nabla u|$ denotes the Hilbert--Schmidt norm of the differential. Critical points of
this functional with respect to variations in the target are called \textit{$p$-harmonic maps} in this paper. When $p=n$,
the energy is invariant under conformal changes of the domain metric. A sequence of maps with bounded $n$-energy may concentrate
energy at points, and the weak limit may lose both energy and topological information. See, for instance,~\cite{mou1,par,wan1}.

The question of which homotopy classes admit a minimizing $n$-harmonic representative has been studied in~\cite{duz1,har1,KNT,wei0}.
For maps from $\Sph^3$ to $\Sph^2$, Rivi\`ere~\cite{riv} proved that infinitely many homotopy classes admit minimizing $3$-harmonic representatives.
See also~\cite{det,wan3}.

For maps from $\Sph^n$ to $\Sph^{n+1}$, minimization gives only constants since every map is null-homotopic. Suppose
we already know several non-constant $n$-harmonic spheres in this target. How can we tell whether a min-max construction gives
a new one? The width may split among several spheres, and we must also account for the energy on the necks joining them.

Sacks and Uhlenbeck~\cite{sac} approached the existence problem on surfaces by approximating the Dirichlet energy
by functionals of supercritical growth. Their min-max argument produces a harmonic sphere even when $\pi_2(N)=0$, provided
the universal cover of $N$ is non-contractible. The sphere may appear only after rescaling at a point of concentration.

In our previous work~\cite{DML}, we introduced a two-parameter approximation of the $n$-energy and used it
to obtain non-constant, regular, $n$-harmonic spheres $\Sph^n$ whenever $\pi_{n+k}(N)\neq0$ for some
$k\geq0$, for homogeneous targets and any dimension $n$, and for arbitrary targets when $n=3$. Under
an entropy assumption we also obtained an energy identity and used it to realize min-max levels modulo
bubbling. Martino, Mazowiecka and Schikorra~\cite{MMS} subsequently proved the existence of a non-constant
$n$-harmonic sphere under the same topological assumption for every closed target and every $n\ge3$.

Here we consider min-max problems for the $n$-energy at some level $c$ and approach them through our approximation. Below the first bubble
energy, we prove strong compactness and obtain an $n$-harmonic map of energy $c$ defined on $M$. For the higher widths $c$, we use
Struwe's monotonicity argument~\cite{Struwe} to select critical maps for which the energy of the limiting bubble tree is
exactly $c$. When $M=\Sph^n$, every component of it is a sphere. We can therefore force a new sphere
to occur by arranging that $c$ is not a sum of the energies of the known spheres, even allowing repetitions.

\subsection{The approximating energies and some existence results}

Let us recall the functionals introduced in~\cite{DML}. For all $p\geq n$ and $\delta\in[0,1]$, we set
\begin{equation}\label{eq:energy}\small 
 E_{p,\delta}(u;\Omega):=
 \frac1p\int_\Omega
 \left[\left(1+(\delta+|\nabla u|^2)^{n/2}\right)^{p/n}
       -\left(1+\delta^{n/2}\right)^{p/n}\right]d\mu_g, \quad E_{p,\delta}(u):=E_{p,\delta}(u;M).
\end{equation}
Notice that $E_{n,0}=D_n$. For $n=2$ and $\delta=0$, these are the original Sacks-Uhlenbeck energies, up to an affine transformation. The
parameter $p>n$ permits the use of Palais-Smale theory, while $\delta>0$ removes the degeneracy at vanishing gradients. At $\delta=0$ the
density has $n$-growth for small gradients and $p$-growth for large gradients. For convenience of notation, let us introduce the weight
\begin{equation}
 w_{p,\delta}(s):=(\delta+s)^{\frac{n-2}{2} } \left(1+(\delta+s)^{\frac{n}{2} }\right)^{\frac{p-n}{n} }.
\end{equation}
After fixing an isometric embedding $N\hookrightarrow\mathbb R^L$, we can write the Euler-Lagrange system of the energy $E_{p,\delta}$ as
\begin{equation}\label{eq.ELsystem}
 -\Div_g\!\left[w_{p,\delta}(|\nabla u|^2)\nabla u\right]
 =w_{p,\delta}(|\nabla u|^2)A_u(\nabla u,\nabla u).
\end{equation}
Here we use the sign convention for which $A_u(\nabla u,\nabla u)=|\nabla u|^2 u$ when $(N,h)$ is the unit round sphere
$(\Sph^k,g_{\Sph^k})$ of some dimension $k$. For parameters $(p,\delta)=(n,0)$ we recover the $n$-harmonic map system
\begin{equation}\label{eq.nharmonic}
-\Div_g\!\left[|\nabla u|^{n-2}\nabla u\right]
 =|\nabla u|^{n-2}A_u(\nabla u,\nabla u).
\end{equation}
For $n\ge3$ we adapt the higher integrability argument of~\cite{MMS} to~\eqref{eq.ELsystem} and its rescalings.
For $p>n$ close to $n$ and $0<\delta\le1$, we prove interior $C^{1,\alpha}$ estimates uniform
in both parameters and in the scale assuming smallness of $D_n$, and no bound on $E_{p,\delta}$ (Theorem~\ref{th.epsilon}).

We define the first bubbling threshold by
\begin{equation}\label{eq.threshold}
 \mathcal{E}_*^{(n)}(N,h):=  \inf\left\{D_n(\omega):
 \begin{array}{l}
 \omega:(\Sph^n,g_{\Sph^n})\longrightarrow (N,h)
 \text{ is a non-constant,}\\[-2pt]
 C^{1,\alpha}\text{-regular }n\text{-harmonic map}
 \end{array}\right\},
\end{equation}
with the convention $\inf\varnothing=+\infty$. Whenever it is finite, this number is positive. For $p>n$, let
$Y_0^p$ denote the connected component of the constant maps in $W^{1,p}(M;N)$, based at the constant map with
value $y_0\in N$. Write $\iota:N\to Y_0^p$ for the inclusion of the constant maps. In the following statements,
the homotopy classes in $W^{ 1,p}$ are identified for the different exponents by smooth representatives.
\begin{theorem}\label{th.existencebelowbubble}
Let $n\geq3$ and let $(M,g)$ and $(N,h)$ be arbitrary smooth closed manifolds. Suppose that a smooth pointed family
$\Phi:\mathbb S^\ell\times M\to N$, $\ell\geq1$, represents a class $\gamma_p\in\pi_\ell(Y_0^p,y_0)$ such that
\begin{equation}\label{eq.belowbubblehypotheses} \gamma_p\notin \im \bigl(\iota_*:\pi_\ell(N,y_0)\longrightarrow\pi_\ell(Y_0^p,y_0)\bigr)
 \quad \text{and} \quad
 \max_{t\in\mathbb S^\ell}D_n(\Phi_t)< \mathcal{E}_*^{(n)}(N,h) .
\end{equation}
Then there is a non-constant, null-homotopic, $C^{1,\alpha}$-regular, $n$-harmonic map $u:M\to N$ which realizes the width
\[
 0<D_n(u)=c_n(\gamma):=
 \inf_{\Psi\in\Gamma_\infty}\max_{t\in\mathbb S^\ell}D_n(\Psi_t),
\]
where $\Gamma_\infty$ consists of the smooth pointed families in the prescribed homotopy class.
\end{theorem}
The first condition in~\eqref{eq.belowbubblehypotheses} precludes a deformation to a family of constant
maps, which could itself represent a non-zero class (Remark~\ref{rem.contractibility}). The second rules out
bubbling. In this case, we obtain subsequential $C^{1,\alpha}$ convergence of the min-max critical
maps for any $p_j\searrow n$, $\delta_j\searrow0$ with $p_j>n$ and $\delta_j>0$, without an entropy assumption, see Proposition~\ref{prop.sphereminmax}. 

As a simple application, take $M=P\times\Sph^k$ with metric $\epsilon^2 g_P+g_{\Sph^k}$, where $\dim
P=n-k>0$ and $k\ge1$. Sweeping out $\Sph^{k+1}$ by its latitudes and composing with the projection $q:M\to\Sph^k$ we get a loop, closed by a path of constant maps, with maximal energy $D_n(q)=O(\epsilon^{n-k})$. On a slice
$\{x\}\times\Sph^k$ the loop defines a map $\Sph^1\times\Sph^k\to\Sph^{k+1}$ of degree one. Hence we can apply
Theorem~\ref{th.existencebelowbubble} for small $\epsilon$, and also for nearby domain metrics. We give the construction
in Remark~\ref{prop:circle-minmax} and treat more general bundles and targets in Section~\ref{sub:higherparameter}.
\medskip

We next allow the width to exceed the first bubbling threshold. In the following statement we identify two maps if they differ
by a conformal diffeomorphism of the domain and an isometry of the target. For an equivariant approach to multiplicity see~\cite{BS}.
\begin{theorem}\label{th.multiplicity}
For every $n\geq3$ there is a smooth metric $h_\chi$ on $\Sph^{n+1}$ and a $C^{3,\beta}$-neighborhood $\mathcal{U}$ of $h_\chi$ such that
every smooth metric $\hat{h}\in\mathcal{U}$ admits at least $n+3$ inequivalent, non-constant, $C^{1,\alpha}$-regular, $n$-harmonic maps
\[
 (\Sph^n,g_{\rm round})\longrightarrow(\Sph^{n+1},\hat{h}).
\]
All these maps are null-homotopic. The reference metric $h_\chi$ can be chosen as $h_\chi=(1+\chi)h_T$, where $h_T$ is induced by an ellipsoid with
distinct axes, sufficiently near to the round sphere, and $\chi$ is a suitable, non-negative smooth function, invariant under the coordinate reflections.
\end{theorem}
From a delicate implicit function Theorem argument, we show that in a nearly round ellipsoid with different axes, its $n+2$ coordinate sections admit $n$-harmonic parametrizations
$v_1,\ldots,v_{n+2}$ with distinct energies. Each is non-degenerate modulo conformal transformations of the domain
and persists under small perturbations of the target metric. A conformal change of the
metric supported away from these sections leaves their energies and Jacobi operators unchanged. We can nevertheless
make the width $c$ of the degree-one sweepouts arbitrarily large. By continuity we can therefore arrange that
\[
 \max_{1\le i\le n+2} D_n(v_i)<c<2\min_{1\le i\le n+2} D_n(v_i).
\]
No single $v_i$ has energy $c$, and the energies of any two of them, even with repetitions, add up to more
than $c$. Applying the energy identity we deduce the existence of a further sphere, whether it occurs as the base map or as a bubble. The
strict inequalities persist under small perturbations of the modified metric. The conformal change itself need not be
small, and we do not assert that the neighborhood in Theorem~\ref{th.multiplicity} contains the round metric.

A different variational construction allows us to get infinitely many critical values in a single homotopy class. On
$\Sph^n\times\Sph^1$, $n\ge3$, we construct smooth metrics for which there are infinitely many non-minimizing $n$-harmonic
spheres of degree one under projection onto $\Sph^n$. Their energies are pairwise distinct and converge from above to
the minimum in this class. Indeed, we use a calibration argument to separate successive minimizing slices by a positive energy barrier.
The paths of coordinate slices give upper bounds for the corresponding widths $c_j$ which tend to the minimum $b_n$.
Since the degrees of the components of each tree add up to one, some component has energy at least $b_n$. For large $j$ the difference
$c_j-b_n$ is smaller than the first bubble energy, so by the energy identity this is the only non-constant component. Since the construction just described is variational, we can prove that the conclusion persists under suitable non-symmetric perturbations, as specified in Theorem~\ref{thm:infinite-perturb}.

\subsection{Bubbling, energy identities and the no-neck property}

Let us turn to the compactness theory underlying these existence results.
We call a map \emph{regular} if it belongs to $C^{1,\alpha}$ for some $\alpha>0$. Let $u_k$ be regular solutions of \eqref{eq.ELsystem} with
$(p_k,\delta_k)\to(n,0)$ and uniformly bounded $n$-energy. From Proposition~\ref{prop:auto-energy}, a uniform bound on $E_{p_k,\delta_k}(u_k)$ holds as well.
After possibly extracting a subsequence, the maps converge away from finitely many points to a base map. At any of these points, the $n$-energy
concentrates, and we can rescale to obtain non-constant $n$-harmonic spheres, called \textit{bubbles}. This procedure can be iterated finitely many times.
On the annuli between successive scales, the \emph{necks}, we have to control both the energy and the diameter
of the image. We say that the \emph{energy identity} holds for $D_n$ or $E_{p_k,\delta_k}$ if the corresponding limiting
energy equals the sum of the $n$-energies of the base map and the bubbles. The \emph{no-neck property} means that
the diameter of the image of each neck tends to zero in the order of limits specified in~\eqref{eq:tree-gradient}.

On surfaces Lamm~\cite{lam1} proved the Sacks--Uhlenbeck energy identity under an entropy condition.
Li and Wang~\cite{liw0} identified the scales governing energy loss and neck length. Da Lio and Rivi\`ere~\cite{dal} studied necks for systems with antisymmetric potentials.
Li and Zhu~\cite{liz} proved the energy identity and no-neck convergence for round spheres without an entropy assumption. Bayer and Roberts~\cite{BR} extended their result to homogeneous targets.
For $L^{2,1}$-quantization see Da Lio, Rivi\`ere and Schlagenhauf~\cite{DLRS} in the spherical case and Schlagenhauf~\cite[Theorem~3.7]{Schlagenhauf} in the homogeneous case.
Roberts~\cite{Roberts} studied energy loss and neck length for $\varepsilon$-harmonic maps.
For related energy identities see~\cite{din,duz1,JLZ,LR,LZZ,lin1,nab2,wan2} and for Lorentz estimates see~\cite{mar,mar2}.

For the functionals~\eqref{eq:energy} we proved the energy identity in~\cite{DML} for
arbitrary targets when $n=3$ and for homogeneous targets when $n\ge4$, under the entropy condition
\begin{equation}\label{eq.entropy}
 (p_j-n)\int_M
 \left(1+(\delta_j+|\nabla u_j|^2)^{\frac{n}{2}}\right)^{\frac{p_j}{n}}\cdot
 \log\left(1+(\delta_j+|\nabla u_j|^2)^{\frac{n}{2}}\right)d\mu_g
 \longrightarrow0.
\end{equation}
Here we obtain the energy identity under~\eqref{eq.entropy} for every closed target in every dimension $n\ge2$. For the
min-max problems in Section~\ref{sec:minmax}, provided the prescribed maps have energy strictly below the limiting width, we can
select a sequence of critical maps at the approximating widths satisfying~\eqref{eq.entropy} (Corollary~\ref{cor.generaltarget}).
\medskip

 For a general target condition~\eqref{eq.entropy} can fail, as the example of Li and Wang~\cite{liw1} shows.
We compute both limiting energies even in this case.

\begin{theorem}[Energy distribution]\label{th:scales-intro}
Let $(M^n,g)$ and $(N,h)$ be smooth closed Riemannian manifolds, $n\ge2$, and let $u_k:M\to N$ be regular critical
points of $E_{p_k,\delta_k}$ with $p_k\ge n$, $0\le\delta_k\le1$, $(p_k,\delta_k)\to(n,0)$ and $\sup_k D_n(u_k)<\infty$.
After passage to a subsequence there are a regular $n$-harmonic base map $u_\infty$ and finitely many non-constant
regular $n$-harmonic spheres $\omega_i$ at scales $\rho_{i,k}\to0$. There is local $C^{1,\alpha}$ convergence on
each component away from the attachment points. The limits $\lambda_i:=\lim_k\rho_{i,k}^{\,n-p_k}$ are finite and
\begin{align}
 \lim_k E_{p_k,\delta_k}(u_k)
 &=D_n(u_\infty)+\sum_i\lambda_i^{\,n/(n-1)}D_n(\omega_i),\label{eq:original-identity}\\
 \lim_k D_n(u_k)
 &=D_n(u_\infty)+\sum_i\frac{n-1+\lambda_i^{\,n/(n-1)}}n D_n(\omega_i). \label{eq:critical-identity}
\end{align}
Let us write $S:=D_n(u_\infty)+\sum_i D_n(\omega_i)$. The two limits equal $S$ if and only if \eqref{eq.entropy}
holds, or equivalently if $(p_k-n)\log(1/\rho_{i,k})\to0$ for every $i$. The no-neck property holds if and only if
\begin{equation}\label{eq:intro-length}
 (p_k-n)^{1/n}\log(1/\rho_{i,k})\longrightarrow0
 \qquad\text{for every }i .
\end{equation}
The latter is equivalent to the vanishing of the Lorentz $L^{n,1}$-norm of $\nabla u_k$ on every neck.
\end{theorem}

In particular, the two energy defects satisfy the exact relation

\[
 \lim_k E_{p_k,\delta_k}(u_k)-S=n\big(\lim_k D_n(u_k)-S\big).
\]
At each energy concentration point we compute the distribution of $n$-energy in the
variable $z_k=(p_k-n)\log^+|\nabla u_k|$ in Theorem~\ref{th:weak5}. The $i$-th bubble contributes an atom of mass $D_n(\omega_i)$ at
$\log\lambda_i$ and, if $\lambda_i>1$, an explicit density on $(0,\log\lambda_i)$ accounting for neck energy.
Choosing test functions $1$ and $e^s$ we get \eqref{eq:critical-identity} and \eqref{eq:original-identity}, respectively.
Taking $se^s$ we obtain the entropy formula in Corollary~\ref{cor:entropy-exact}. Even when energy remains on
the necks, their contribution to the integral of the pullback of any smooth $n$-form vanishes for oriented
$M$ by~\eqref{eq:forms5}. We use this to show the additivity of the degrees used in Section~\ref{sub.abovebubble}.

Write $L_k$ for the logarithm of the ratio of the parent scale to the child scale on an edge of the tree. Since logarithmic
lengths add along a branch, the energy identity is equivalent to $(p_k-n)L_k\to0$ on every edge. By Proposition~\ref{prop:rate5}, the
image of an individual neck has vanishing diameter precisely when $(p_k-n)L_k^n\to0$ on that edge, even if other necks carry energy. As further application of the above identities, we exhibit in Corollary~\ref{cor:slope} a sufficient condition for a $n$-energy min-max width to be attained on the original domain in terms of its lower right derivative at $p=n$.

For $p_k=n$ and $\delta_k=0$ we obtain both the energy identity and the no-neck property for regular $n$-harmonic maps into every
closed target. For the energy identity see Wang and Wei~\cite{wan2}. Cheung and Hong~\cite[Section~3]{CheungHong} proved a no-neck result for regular approximate $n$-harmonic maps with bounded $L^2$-tension. No regularity of an arbitrary weak $n$-harmonic map is assumed or deduced.
By Corollary~\ref{cor:classes}, regular $n$-harmonic maps $M\to N$ of bounded $n$-energy
represent only finitely many free homotopy classes.

For a homogeneous target, using the conservation laws we deduce a bound on the diameter of the image of an annulus which is independent of its logarithmic
length. This leads to a polynomial bound on the maximum gradient. The energy identity and no-neck convergence then follow without any entropy assumption.
\begin{theorem}[Energy identities and no-neck convergence]\label{th.bubblinghomogeneous}
Let $(M^n,g)$ be smooth and closed, $n\geq2$, and let $(N,h)$ be a closed homogeneous Riemannian manifold. Suppose that
$u_j:M\to N$ are smooth critical points of $E_{p_j,\delta_j}$, where $n\le p_j\searrow n$, $0\le \delta_j\searrow0$,
and  $\sup_j D_n(u_j)<+\infty$. After passing to a subsequence, there are a regular $n$-harmonic map
$u_\infty:M\to N$ and finitely many non-constant regular $n$-harmonic spheres $\omega_{\textbf{a} }:\Sph^n\to N$ such that
\begin{equation}\label{eq.identities}
 \lim_j E_{p_j,\delta_j}(u_j)
 =\lim_j D_n(u_j) =D_n(u_\infty)+\sum_{\textbf{a} } D_n(\omega_{\textbf{a} }).
\end{equation}
Moreover, the convergence to the base map $u_\infty$ and to each rescaled bubble $\omega_{\textbf{a} }$ is
locally $C^{1,\alpha}$ away from the attachment points, for some $\alpha>0$, and the bubbles can be organized in
a finite tree, allowing constant intermediate vertices, as described in Section \ref{sec:bubbling}. The no-neck
property holds along the sequence.  Finally, there are constants $C,\, A$ depending
only on $(M,g)$, $(N,h)$ and the bound on the $D_n$-energies such that, for $p_j>n$ sufficiently close to $n$,
\begin{equation}\label{eq:poly-gradient}
 1+\|\nabla u_j\|_\infty\le C(p_j-n)^{-A}.
\end{equation}
\end{theorem}
 We choose a point where the gradient is maximal and use the energy bound to find a long sequence
of consecutive annuli with small $n$-energy on slightly larger annuli. We use a first-exit argument
to confine the image of their union to a small ball. In Lemma~\ref{lem:full} we prove a Caccioppoli type estimate
ensuring geometric decay of the energy towards the middle of the neck. Applying the Pohozaev identity
there we prove \eqref{eq:poly-gradient}. Since $\rho_{i,j}\|\nabla u_j\|_\infty\ge c_i>0$ for every non-constant
bubble, we obtain $\rho_{i,j}\ge c'_i(p_j-n)^A$ for $p_j>n$. This implies~\eqref{eq:intro-length}.
\subsection{Diameter estimates}
Set $\gamma=\sup_{A(a,b)}|x||\nabla u(x)|$. Integrating directly along a radius we get the bound $\gamma\log(b/a)$ for the length of its image, which is degenerating on a long bubbling neck, even when $\gamma$ is small. For a homogeneous target we can bound the diameter independently of $b/a$. Set
\[
 \Phi(\gamma,E):=\gamma
\left[1+\log^+\!\left(\tfrac{E^{1/p}}\gamma\right)\right],
 \quad \Phi(0,E):=0,
\]
where $\log^+s:=\log \max\{s,1\}$.

\begin{theorem}[Homogeneous-target diameter estimate]
\label{th.homogeneousdiameter}
Let $N$ be a closed and homogeneous target manifold and fix $P\in[n,+\infty)$. There exists $C_0=C_0(n,P,N)$ with the following property. If
$u$ is a smooth solution of~\eqref{eq.ELsystem} on a neighborhood of $\overline{B_b}$, $0<a<b$, $n\le p\le P$, $0\le \delta \le1$, setting
\[
\gamma:=\sup_{x\in A(a,b)} |x| |\nabla u(x)|,
\]
then
\[
 \operatorname{diam}_N u(A(a,b))\leq C_0\, \Phi \big( \gamma,b^{p-n} E_{p,\delta}(u;A(a,b)) \big).
\]
\end{theorem}
The Killing fields of $N$ span each tangent space by Riemannian homogeneity. For each such field $X$ the vector field $w_{p,\delta}(|\nabla
u|^2)\langle\nabla u,X(u)\rangle$ is divergence free and has zero flux through every centered sphere (see~\cite{DMLreg}
and Lemma~\ref{lem:generalflux}). Here it is crucial that the solution is defined on the whole ball, since on an annulus the flux
is constant in the radius, but it may be non-zero; in Appendix~\ref{appendix.fluxvsneck} we give examples with values
in $\Sph^1$ for which the energy, $\gamma$ and the flux tend to zero while the image diameter remains equal to $\pi$.

Let us briefly outline the proof of Theorem \ref{th.homogeneousdiameter}. We first suppose that the image lies in a small geodesic ball. The zero flux allows us to subtract the spherical
averages of the coefficients in the test functions for the conservation laws. The resulting Caccioppoli estimate ensures
geometric decay of the energy towards the middle of the annulus. On each dyadic annulus we bound the variation of the
spherical average of $u$ both by $C\gamma$ and by the energy estimate. Summing the smaller of the two bounds over the dyadic annuli we obtain the desired non-linear estimate. We now have two alternatives. Either $\Phi$ is small enough, so we start at the outer sphere and apply the diameter estimate up to the first radius at which
the image leaves the ball, and deduce a contradiction to such an exit. Or, for larger $\Phi$, we estimate the image by the diameter of $N$.

For a round target sphere, the rotational conservation laws lead us to a bound in terms of the oscillations on the individual spheres alone.
\begin{theorem}[Spherical-target diameter estimate]
\label{th.sphericaldiameter}
Let $u$ be a smooth solution of~\eqref{eq.ELsystem} on a neighborhood of $\overline{B_b}$ with values in the unit round sphere
$\Sph^l\subset\R^{l+1}$, where $n\le p<\infty$ and $0\le\delta\le1$. There is a constant $C_1=C_1(l)$ such that for every $0<a<b$ we have
\begin{equation}\label{eq.sphericaldiameter}
\operatorname{osc}_{A(a,b)}u
 \leq C_1\sup_{a\le r\le b}\operatorname{osc}_{\partial B_r}u .
\end{equation}
In particular, if we set $\gamma:= \sup_{x \in A(a,b)} |x| |\nabla u(x)|$, we obtain $\operatorname{diam}_{\mathbb S^l} u(A(a,b))\le C_2\gamma$.
\end{theorem}
We define suitable angular coordinates in Section~\ref{sec:sphere} satisfying a scalar divergence equation with zero flux, and deduce that their ranges
on any two concentric spheres must overlap. This way, we control their oscillation on the annulus, and conclude again through a similar first-exit argument as described above.

\subsection{Outline of the paper}
In Section~\ref{sec:preliminaries} we prove the uniform small-energy estimate.
Sections~\ref{sec:sphere} and~\ref{sec:homogeneous} are devoted to the two diameter estimates.
Section~\ref{sec:bubbling} contains the bubble extraction, the energy distribution theorem and the proof of Theorem~\ref{th:scales-intro}. In Section~\ref{sec:energy} we prove Theorem~\ref{th.bubblinghomogeneous}.
Section~\ref{sec:minmax} contains the min-max constructions and the proofs of Theorems~\ref{th.existencebelowbubble} and~\ref{th.multiplicity}.

\section{Preliminaries}\label{sec:preliminaries}

\subsection{Notation}
All manifolds considered in this paper are connected unless otherwise stated. Open balls in the domain manifold $M$ or $\Sph^n$ will be denoted by $B_r(x)$, where the radius is $r$ and the center is $x$; annuli in the domain manifolds will be denoted by $A(x;r,R):= B_R(x) \setminus \bar{B}_r(x)$; balls in the target will have the upper-script $N$, will be centered at point $y$, with radius $\rho$, hence $B^{N}_\rho(y)$. Given $\Omega \subset M$, the average of a function $u$ on it is denoted by $[u]_\Omega$. When we want to highlight the dependence of a geometric quantity $Q$ on a Riemannian metric $g$ on the domain or $h$ on the target, we will write it as $Q_g$ or $Q_h$ respectively.

We adopt Einstein's convention of summing over repeated indices. The values of the not indexed constants appearing in the proofs of our results may vary from line to line.

\subsection{General framework}
We start by recalling the definition of the energies given already in the Introduction. 
Let $n\ge2$, $p> n$, $\delta \in (0,1]$, and let $(M,g)$ and $(N,h)$ be smooth closed connected
Riemannian manifolds. Fix an isometric embedding of $(N,h)$ into
$\R^L$. We will be considering the following energies:
\begin{equation*}
E_{p,\delta}(u;\Omega)= \tfrac{1}{p} \int_\Omega (1+(\delta+|\nabla u|^2)^{\frac{n}{2}})^{\frac{p}{n}}-(1+\delta^{\frac{n}{2}})^{\frac{p}{n}} \ d \mu_g, \quad D_n(u;\Omega):=\tfrac{1}{n} \int_\Omega |\nabla u|^n \ d \mu_g.
\end{equation*}
Their Euler-Lagrange systems are respectively
{\small \begin{align*}
-\Div[(1+(\delta+|\nabla u|^2)^{\frac{n}{2}})^{\frac{p-n}{n}}(\delta+|\nabla u|^2)^{\frac{n-2}{2}} \nabla u]&=(1+(\delta+|\nabla u|^2)^{\frac{n}{2}})^{\frac{p-n}{n}}(\delta+|\nabla u|^2)^{\frac{n-2}{2}} A_u(\nabla u, \nabla u),\\
-\Div[|\nabla u|^{n-2} \nabla u]&=|\nabla u|^{n-2} A_u(\nabla u, \nabla u).
\end{align*}
}
Here as usual in this context, $A$ denotes the second fundamental form of $N$ inside $\R^L$. When the target is the unit round sphere $(\Sph^l,g_{\Sph^l}) \subset \R^L$, the systems become
{\small
\begin{align}
-\Div[(1+(\delta+|\nabla u|^2)^{\frac{n}{2}})^{\frac{p-n}{n}}(\delta+|\nabla u|^2)^{\frac{n-2}{2}} \nabla u]&=(1+(\delta+|\nabla u|^2)^{\frac{n}{2}})^{\frac{p-n}{n}}(\delta+|\nabla u|^2)^{\frac{n-2}{2}} |\nabla u|^2 u,\label{eq.ELsystemsphere}\\
-\Div[|\nabla u|^{n-2} \nabla u]&=|\nabla u|^{n} u.\notag
\end{align}}

It is convenient to set
\begin{align}
 f_{p,\delta}(s)&=\tfrac1p\bigl[
 (1+(\delta+s)^{n/2})^{p/n}-(1+\delta^{n/2})^{p/n}\bigr],
 \label{eq:density}\\
 w:=w_{p,\delta}(|\nabla u|^2),\qquad
 w_{p,\delta}(s)&=(\delta+s)^{(n-2)/2}
 (1+(\delta+s)^{n/2})^{(p-n)/n}.
 \label{eq:weight}
\end{align}
Thus $2f'_{p,\delta}=w_{p,\delta}$ and we can rewrite the system and the energy as
\begin{equation*}
E_{p,\delta}(u;\Omega)= \int_\Omega f_{p,\delta}(|\nabla u|^2) \ d \mu_g, \quad -\Div[w_{p,\delta} \nabla u]=w_{p,\delta} A_u(\nabla u, \nabla u).
\end{equation*}

Since these systems are not invariant under scaling, it is convenient to introduce more general systems depending on a bounded parameter $\sigma\in [0,1]$:
{\small
\begin{equation}\label{eq.ELsystemrescaled}
-\Div[(\sigma+(\delta+|\nabla u|^2)^{\frac{n}{2}})^{\frac{p-n}{n}}(\delta+|\nabla u|^2)^{\frac{n-2}{2}} \nabla u]=(\sigma+(\delta+|\nabla u|^2)^{\frac{n}{2}})^{\frac{p-n}{n}}(\delta+|\nabla u|^2)^{\frac{n-2}{2}} A_u(\nabla u, \nabla u),
\end{equation}}
and associated energies
\begin{equation}\label{eq.energyrescaled}
E_{p,\delta}^{(\sigma)}(u;\Omega):= \tfrac{1}{p}\int_\Omega [(\sigma+(\delta+|\nabla u|^2)^{\frac{n}{2}})^{\frac{p}{n}} - (\sigma+\delta^{\frac{n}{2}})^{\frac{p}{n}}] \dd \mu_g.
\end{equation}
Given a solution $u$ of \eqref{eq.ELsystem} defined on an annulus $A(x_0;a,b):=B(x_0,b) \setminus \overline{B(x_0,a)} \subset M$, we define its \textbf{bubbling gradient norm} as
\begin{equation}\label{eq:bubblinggradientnorm}
\|\nabla u\|_{\mathfrak{B} (A(a,b))}:=\sup_{a< d_g(x,x_0)< b}d_g(x,x_0)\,|\nabla^g u(x)|_g.
\end{equation}
In an Euclidean annulus, if we set $\sigma_N(r)=\diam_N u(\partial B_r)$, integrating the gradient along great-circle arcs in the domain sphere $\partial B_r$ gives for all $r \in (a,b)$
\begin{equation}\label{eq:gammaosc}
 \sigma_N(r)\le\pi \|\nabla u\|_{\mathfrak{B} (A(a,b))}.
\end{equation}

\subsection{Elementary inequalities}
In this subsection we gather a long list of elementary inequalities satisfied by the integrands considered throughout the paper. We drop the dependence on the domain metric $g$ in order to lighten the notation.
Set
\begin{align}
 w_{p,\delta}^{(\sigma)}(s)
 =& \, (\delta+s)^{(n-2)/2}   (\sigma+(\delta+s)^{n/2})^{(p-n)/n},\label{eq:weightrescaled}\\
\mathfrak{e}:=& \, w_{p,\delta}^{(\sigma)} |\nabla u|^2=(\delta+|\nabla u|^2)^{(n-2)/2}
 (\sigma+(\delta+|\nabla u|^2)^{n/2})^{(p-n)/n}|\nabla u|^2.\label{eq.edefinition}
\end{align}

We are going to use iterative integral estimates on the quantity $\mathfrak{e}$, rather than on the energy density $f_{p,\delta}^{(\sigma)}$.
For any $P < \infty$, there exists a constant $C_3=C_3(P)>0$ with the following property. Let $n\le p\le P$, $\delta,\sigma\in[0,1]$ and $w=w_{p,\delta}^{(\sigma)}(|\nabla u|^2)$. A factor with exponent zero is interpreted as one. Then
\begin{equation}\label{eq:growth}
 \sigma^{(p-n)/n} |\nabla u|^n+|\nabla u|^p\le 2 w|\nabla u|^2,\quad
 w\le C_3 \bigl(|\nabla u|^{n-2}+\delta^{(n-2)/2}+|\nabla u|^{p-2}+\delta^{(p-2)/2}\bigr).
\end{equation}
For any $P \ge 2$ there exists a constant $C_4=C_4(P)$ such that, for all $p\in [2,P]$ we have
\begin{equation}\label{eq.elementary2}
\Big| |X+Y|^{p-2} (X+Y)-|X|^{p-2} X|\le C_4(|X|+|Y|)^{p-2}|Y|.
\end{equation}
\begin{lemma}\label{lem:series}
Suppose $\gamma, A>0$ and $\lambda \in (0,1)$. Then for a constant $C_5=C_5(\lambda)$ we have
\[
 \sum_{j=0}^\infty\min\{\gamma,\lambda^jA\}\le  C_5 \gamma\bigl[1+\log_+(A/\gamma)\bigr].
\]
\end{lemma}
\begin{proof}
If $A\le\gamma$, then
$\lambda^jA\le\gamma$ for every $j$, and hence
\[
 \sum_{j=0}^\infty\lambda^jA
   =\frac{A}{1-\lambda}\le\frac\gamma{1-\lambda}.
\]
If $A>\gamma$, define
\[
J=\left\lceil\frac{\log(A/\gamma)}{|\log\lambda|}\right\rceil.
\]
Then $\lambda^JA\le\gamma$ and $\lambda^jA>\gamma$ for $0\le j<J$.
Splitting the series at exactly this index gives
\begin{align*}
 \sum_{j=0}^{J-1}\gamma+\sum_{j=J}^\infty\lambda^j A
   =J\gamma+\frac{\lambda^JA}{1-\lambda}\le\gamma\left(1+
    \frac{\log(A/\gamma)}{|\log\lambda|}
          +\frac1{1-\lambda}\right).
\end{align*}
Thus in both cases, we see that for a constant $C=C(\lambda)$ we must have
\begin{equation*}
 \sum_{j=0}^\infty\min\{\gamma,\lambda^jA\}
 \le C\gamma\bigl[1+\log_+(A/\gamma)\bigr]. \qedhere
\end{equation*}
\end{proof}
Let us remark that the function $\Phi$ is monotone in both variables. For fixed
$A>0$, if $0<\gamma<A$, then
\[
 \frac{\partial}{\partial\gamma}
 \bigl[\gamma(1+\log(A/\gamma))\bigr]=\log(A/\gamma)\ge0.
\]
Moreover, for fixed finite $A>0$,
$\gamma\log(A/\gamma)\to0$ as $\gamma\searrow0$.
\medskip

\noindent For the original weight $w=w_{p,\delta}^{(1)}(|\nabla u|^2)$ we obtain
\begin{equation}\label{eq.elementary}
\begin{aligned}
 &w |\nabla u|^2=(\delta+|\nabla u|^2)^{(n-2)/2}
 (1+(\delta+|\nabla u|^2)^{n/2})^{(p-n)/n}|\nabla u|^2\\
 &=(1+(\delta+|\nabla u|^2)^{n/2})^{(p-n)/n} \Big( (\delta+|\nabla u|^2)^{n/2}-\delta (\delta+|\nabla u|^2)^{(n-2)/2} \Big)\Longrightarrow \\
& w|\nabla u|^2-\bigl[
 (1+(\delta+|\nabla u|^2)^{n/2})^{p/n}-(1+\delta^{n/2})^{p/n}\bigr]\\
 &=(1+\delta^{n/2})^{p/n}
       -(1+(\delta+|\nabla u|^2)^{n/2})^{(p-n)/n} (1+\delta (\delta+|\nabla u|^2)^{(n-2)/2}).
\end{aligned}
\end{equation}
For $w=w_{p,\delta}^{(\sigma)}(|\nabla u|^2)$ the two-sided bounds are
\begin{equation}\label{eq.elementary3}
\begin{aligned}
&c_0 \Big[ \sigma^{\frac{p-n}{n} } \delta^{\frac{n-2}{2} }+\delta^{\frac{p-2}{2} }+ \sigma^{\frac{p-n}{n} } s^{\frac{n-2}{2} }+s^{\frac{p-2}{2} }\Big] \le c \Big[ (\delta+s)^{\frac{n-2}{2} } \sigma^{\frac{p-n}{n} }+(\delta+s)^{\frac{p-2}{2} } \Big] \le w(s) \\
\le& C \Big[ (\delta+s)^{\frac{n-2}{2} } \sigma^{\frac{p-n}{n} }+(\delta+s)^{\frac{p-2}{2} } \Big] \le C_6 \Big[ \sigma^{\frac{p-n}{n} } \delta^{\frac{n-2}{2} }+\delta^{\frac{p-2}{2} }+ \sigma^{\frac{p-n}{n} } s^{\frac{n-2}{2} }+s^{\frac{p-2}{2} }\Big].
\end{aligned}
\end{equation}
 Moreover, for every $P>n\ge 2$ there exists a constant $C=C(P)$
such that for all $p\in[n,P)$ and $\delta,\, \sigma \in[0,1]$ we have
\begin{equation}\label{eq.elementary4}
    \bigl|p f^{(\sigma)}_{p,\delta}(|\nabla u|^2)-|\nabla u|^p\bigr|
    +\bigl|\mathfrak e-|\nabla u|^p\bigr|
    \le C\bigl(1+|\nabla u|^{p-2}\bigr).
\end{equation}
Indeed, set $t:=|\nabla u|$. Since $a^{n/2}\le\sigma+a^{n/2}\le(1+a)^{n/2}$
for every $a\ge 0$, the definition of the weight and $0\le\delta,\, \sigma \le 1$ imply for all $s \ge 0$
\[
    s^{(p-2)/2}\le w_{p,\delta}^{(\sigma)}(s)\le (s+2)^{(p-2)/2}.
\]
Taking $s=t^2$ and multiplying by $t^2$, we obtain
$t^p\le\mathfrak e=w_{p,\delta}^{(\sigma)}(t^2)t^2\le(t^2+2)^{p/2}$.
Moreover, since $2(f^{(\sigma)}_{p,\delta})'=w^{(\sigma)}_{p,\delta}$ and $f^{(\sigma)}_{p,\delta}(0)=0$,
integrating we get
\[
    t^p\le p f^{(\sigma)}_{p,\delta}(t^2)
    =\tfrac p 2 \int_0^{t^2} w^{(\sigma)}_{p,\delta}(s)\,ds
    \le (t^2+2)^{p/2}-2^{p/2}.
\]
Consequently, by the mean value theorem,
\begin{align*}
    \bigl|p f^{(\sigma)}_{p,\delta}(t^2)-t^p\bigr|+\bigl|\mathfrak e-t^p\bigr|
    &\le 2\bigl((t^2+2)^{p/2}-t^p\bigr)\le 2p(t^2+2)^{(p-2)/2}
    \le 2^{P-1} P \bigl(1+t^{p-2}\bigr),
\end{align*}
so \eqref{eq.elementary4} follows by choosing $C=2^{P-1} P$.

\begin{lemma}\label{lem:comparison}
For all $P \in [n,+\infty)$, $s\ge0$, $\delta,\, \sigma \in [0,1]$ and $p\in [n,P]$, we have
\[
 2^{-(P+2)/2}s\,w_{p,\delta}^{(\sigma)}(s)
 \le f_{p,\delta}^{(\sigma)}(s)\le\frac12s\,w_{p,\delta}^{(\sigma)}(s).
\]
In particular, $\mathfrak{e}$ is equivalent to $f_{p,\delta}^{(\sigma)}(|\nabla u|^2)$ up to multiplicative constants.
\end{lemma}
\begin{proof}
The weight $w$ is nondecreasing and
$f(s)=\frac12\int_0^s w(t)\dd t$, so the upper bound follows trivially.
For the lower bound, first we observe that
\begin{align*}
w(\tfrac{s}{2})&= (\delta+\tfrac{s}{2})^{(n-2)/2}
 (\sigma+(\delta+\tfrac{s}{2})^{n/2})^{(p-n)/n}\\
 &\ge \big(\tfrac{1}{2}\big)^{(n-2)/2}(\delta+s)^{(n-2)/2} \big(\tfrac{1}{2}\big)^{(p-n)/2}
 (\sigma+(\delta+s)^{n/2})^{(p-n)/n}=2^{-(p-2)/2}w(s).
\end{align*}
Integrating this bound over $[s/2,s]$ we reach the claimed lower bound:
\begin{align*}
 f(s)&=\frac12\int_0^s w(t)\dd t
 \ge\frac12\int_{s/2}^s w(t)\dd t
 \ge\frac{s}{4}w(s/2)\ge\frac{s}{4}\,2^{-(p-2)/2}w(s)
 \ge 2^{-(P+2)/2} s \,w(s).
\end{align*}
\end{proof}
\subsection{Homogeneous targets}
For a closed Riemannian homogeneous target $(N=G/H,h)$, let $\mathfrak{g}$ denote its Lie algebra, and call its dimension $\ell:=\dim\mathfrak g$. The relevance of Riemannian homogeneity in the context of harmonic maps was highlighted in \cite{Helein}, and later in \cite{TW} in the $p$-harmonic map setting. For any basis of the Lie algebra, there are corresponding global Killing fields $X_1,\ldots,X_\ell$, spanning the tangent space at each point of $N$. Let $Y_1,\ldots,Y_\ell$ be the associated H\'elein's fields in the sense of \cite[Definition 1.1]{DMLreg}, meaning that for all vector fields $V$ on $N$ it holds
\begin{equation}\label{eq:helein}
V=\sum_{j=1}^{\ell}\langle V,X_j\rangle Y_j.
\end{equation}
This can be constructed for example as follows: the endomorphism
\[
S_q V=\sum_{j=1}^{\ell}\langle V,X_j(q)\rangle X_j(q)
\]
is positive definite: its quadratic form $\langle S_q(V),V\rangle$ is the sum of the squares
$\langle V,X_j(q)\rangle^2$, which cannot all vanish for nonzero $V$ because the $X_j$'s generate.
We can therefore define smooth global fields $Y_j:=S^{-1}X_j$ satisfying equation \eqref{eq:helein} above.
\medskip

Let $J_j=w\langle \nabla u,X_j(u)\rangle$; the next Lemma shows that all these vector fields are divergence free and have null flux through centered spheres.
\begin{lemma}[Conservation law and null flux]\label{lem:generalflux}
For any globally defined Killing field $X$ on $N$, and any $C^1$ solution $u$ to \eqref{eq.ELsystemrescaled} defined on a neighbourhood of the closed ball $\overline{B_b(x_0)}$, the vector field $J_X:=w\langle \nabla u,X(u)\rangle$ satisfies
\[
\Div J_X=0\quad \text{and} \quad 
 \int_{\partial B_s}J_X\cdot\nu\dd S=0\quad \forall 0<s\le b.
\]
\end{lemma}
\begin{proof}
Testing \eqref{eq.ELsystemrescaled} with $\zeta X(u)$, for a smooth compactly supported function $\zeta$, we get
\[
 \int J_X\cdot\nabla\zeta
 =-\int w\sum_\alpha\langle\partial_\alpha u,\nabla^N_{\partial_\alpha u}X\rangle\,\zeta=0,
\]
since $X$ is Killing. Taking $\zeta$ radial and constant near $x_0$, we obtain
$\int_{\partial B_s}J_X\cdot\nu\dd S=0$ for a.e.\ $s$ by the coarea formula.
Since here $J_X$ is continuous, the equality holds for every $0<s\le b$.
\end{proof}

\begin{remark}
If $u$ was defined only on an annulus, the corresponding conservation law for the field $J_X$ as above would only imply its flux to be constant in the radius.
\end{remark}
If the target is the round sphere, we can write the conservation law in more details, thanks to the explicit form of its generating Killing vector fields, obtaining this Corollary.
\begin{corollary}\label{lem:noether}
For any pair of orthonormal vectors $q,e\in\R^{l+1}$, and a $C^1$ solution $u$ to \eqref{eq.ELsystemrescaled} on $B_b$, we have
\begin{equation}\label{eq:current}
 \Div \bigl(w \big( (u\cdot q)\nabla (u\cdot e)-(u\cdot e)\nabla (u\cdot q) \big) \bigr)=0,
\end{equation}
and
\begin{equation}
\int_{\partial B_s}w\big( (u\cdot q)\partial_r (u\cdot e)-(u\cdot e)\partial_r (u\cdot q) \big)\dd S=0 \quad \forall 0<s<b.
\end{equation}
\end{corollary}
In the next Lemma, we prove several useful identities.
\begin{lemma}\label{lem:cancel}
For every $V\in T_q N$,
\begin{equation}\label{eq.cancellation}
     \sum_{j=1}^\ell \langle V,X_j\rangle\nabla^N_V Y_j=0.
\end{equation}
For any smooth function $F:\Omega \rightarrow \R$, where $\Omega \subset N$ is an open set, define
$c_j:=dF(Y_j)$. Then for all $u$ solutions to \eqref{eq.ELsystemrescaled} with image in $\Omega$, we have
\begin{align}
 \sum_{j=1}^\ell c_j(u)J_j&=w\nabla(F\circ u),\label{eq:reconstruct}\\
 \sum_{j=1}^\ell J_j\cdot\nabla(c_j(u))
 &=w\sum_\alpha\Hess_NF(\partial_\alpha u,\partial_\alpha u).
 \label{eq:hess}
\end{align}
\end{lemma}
\begin{proof}
Let $\gamma$ be the geodesic with $\gamma'(0)=V$. Its velocity is
parallel by the geodesic equation, so differentiating the equation
$\gamma'=\sum_j\langle\gamma',X_j\rangle Y_j$, valid by equation \eqref{eq:helein}, we obtain
\[
 0=\sum_j \langle V,\nabla_V X_j\rangle Y_j
       +\sum_j\langle V,X_j\rangle\nabla_V Y_j.
\]
It suffices to notice that each summand in the first sum vanishes by the Killing property of $X_j$, proving the first assertion. Equation \eqref{eq:reconstruct} follows directly from \eqref{eq:helein}:
{\small
\[
 \sum_{j=1}^\ell c_j(u)J_j=\sum_{j=1}^\ell dF(Y_j(u))\cdot w\langle \nabla u,X_j(u)\rangle = w dF \Big( \sum_{j=1}^\ell Y_j(u) \langle \nabla u,X_j(u)\rangle \Big) =w dF(\nabla u) =w\nabla(F\circ u).
\]}
In order to prove equation \eqref{eq:hess}, we firstly differentiate the definition of $c_j$:
\[
 dc_j(V)=\Hess F(V,Y_j)+dF(\nabla_VY_j).
\]
Consequently, by equation \eqref{eq.cancellation} we obtain
\begin{align*}
 \sum_{j=1}^\ell \langle V,X_j\rangle dc_j(V)
 =\Hess_N F\left(V,\sum_{j=1}^\ell \langle V,X_j\rangle Y_j\right)
   +dF\left(\sum_{j=1}^\ell \langle V,X_j\rangle\nabla_VY_j\right)=\Hess_N F(V,V).
\end{align*}
Applying this identity with $V=\partial_\alpha u$, multiplying by $w$, and summing over
$\alpha$, we infer 
\begin{align*}
  \sum_{j=1}^\ell \langle J_j, \nabla (c_j(u))\rangle
=w \sum_{\alpha} \sum_{j=1}^\ell \langle \partial_\alpha u,X_j\rangle dc_j(\partial_\alpha u)
=w \sum_{\alpha} \Hess_N F(\partial_\alpha u,\partial_\alpha u),
\end{align*}
proving \eqref{eq:hess} as claimed.
\end{proof}
\subsection{Uniform regularity for arbitrary targets}
\label{sub.regularity}
Throughout this Subsection $n\ge 3$ and $N\subset \R^L$ is an arbitrary closed smooth 
Riemannian manifold, isometrically embedded in some Euclidean space. We aim to show a uniform Sacks-Uhlenbeck-type regularity result for the solutions of \eqref{eq.ELsystem} under small $D_n$-energy, related to the regularity estimates of \cite[Theorem 1.3]{DML} and \cite[Theorem 1.3]{DMLreg}. More precisely, we obtain higher integrability of the solutions, through the use of nonlinear Hodge-decomposition test functions as in \cite[Lemma~3.2]{MMS}, ultimately relying on Iwaniec-Sbordone's stability estimate \cite[Theorem~4]{IS}. The argument from \cite{MMS} can be adapted since the system \eqref{eq.ELsystem} differs from the $p$-harmonic maps system treated by its authors only by a lower-order term uniform in the parameters. Morrey's embedding allows to convert this higher integrability directly to a uniform $C^{0,\mu}$-regularity, which we combine with the small-image uniqueness and $\varepsilon$-regularity result for locally minimizing maps from \cite[Sections~3.1 and~3.3]{DML} to conclude.
\smallskip

In order to treat solutions to the rescaled system \eqref{eq.ELsystemrescaled}, hence critical maps for the rescaled energies \eqref{eq.energyrescaled}, it is convenient to introduce rescaled version of the energy density defined in \eqref{eq:density}:
\begin{align}
 f_{p,\delta}^{(\sigma)}(s)
 &=\tfrac1p\left[(\sigma+(\delta+s)^{n/2})^{p/n}  -(\sigma+\delta^{n/2})^{p/n}\right].\label{eq:densityrescaled} 
\end{align}

For fixed $p>n$ and $\delta,\, \sigma>0$ the weak solutions under
consideration are smooth, by \cite[Corollaries~3.4-3.5]{DML} and
the argument in Appendix~\ref{appendix.uniformsigma}. In the following Theorem, we get
estimates uniform as $p\searrow n$ and $\delta,\, \sigma\searrow0$.
\begin{theorem}[Uniform regularity under small $n$-energy]
\label{th.epsilon}
For any $n\ge 3$ and closed Riemannian target manifold $(N,h)$, there exist $P_0>n$, $\varepsilon_0>0$,
$\alpha_0\in(0,1)$ and $C_7<\infty$, depending only on $n$ and $N$, such
that the following holds. Suppose that $p\in (n,P_0)$, $0<\delta,\sigma\le1$, and
$u\in W^{1,p}(B_{2R}(x_0),N)$ is a weak solution of
\eqref{eq.ELsystemrescaled}, on the Euclidean ball $B_{2R}(x_0)\subset \R^n$, where $0<R\le1$. If
\begin{equation}
 D_n(u;B_{2R}(x_0))<\varepsilon_0^n,\label{eq.smallnenergy}
\end{equation}
then
\begin{equation}
 R\|\nabla u\|_{L^\infty(B_{R/2}(x_0))}
 +R^{1+\alpha_0}[\nabla u]_{C^{0,\alpha_0}(B_{R/2}(x_0))}
 \le C_7.\label{eq.c1alpha}
\end{equation}
In particular, the estimate is independent of $p$, $\delta$, $\sigma$, and any a priori $E_{p,\delta}^{(\sigma)}$-energy bound. On a fixed smooth closed domain $(M,g)$, the same statement holds on any geodesic ball of radius $R$ smaller than a fixed ambient threshold $r_*(M,g)$. The constants may also depend on $(M,g)$ and are uniform in the center $x_0$ and in $p,\, \delta,\, \sigma$.
\end{theorem}
We consider only the case $n\ge 3$ since the $n=2$-dimensional case has been treated in \cite{sac}. We split the proof into several Lemmas. First of all, notice that for fixed $p>n$ and $\delta,\, \sigma>0$, Morrey's embedding gives local $C^{0,1-n/p}$ control for a weak $W^{1,p}$ solution of \eqref{eq.ELsystemrescaled}. By the theory developped in \cite{DML}, it must be locally minimizing on any small enough ball, and this gives local $C^{1,\alpha}$-regularity on smaller balls by \cite[Theorem 1.3]{DML}. Furthermore, this promotes to smoothness of the solution by uniform ellipticity. From this regularity all the calculations in the next Lemmas are justified.
\begin{lemma}[Lower order correction of $p$-harmonic maps]
\label{lemma.correction}
For any $P_0 \in (n,n+1)$ there exists a constant $C_8(n,P_0)$ such that the following inequalities hold. Consider for all $p\in(n,P_0)$, $0<\delta,\sigma\le1$, the matrix-field $\mathcal R:\R^{L\times n}\longrightarrow \R^{L\times n}$ defined as
\[
 \mathcal R(Z)=w_{p,\delta}^{(\sigma)}(|Z|^2)Z-|Z|^{p-2}Z.
\]
Then uniformly for all $p\in(n,P_0)$ and $0<\delta,\sigma\le1$, we can bound point-wise  $\mathcal R$ as follows
\begin{equation}
 |\mathcal R(Z)|\le C_8(1+|Z|^{p-3}),\qquad
 |\mathcal R(Z)|\,|Z|\le C_8(1+|Z|^{p-2}).
 \label{eq.Rbound}
\end{equation}
Consequently \eqref{eq.ELsystemrescaled} can be written as
\begin{equation}
 -\Div(|Du|^{p-2}Du)
 =|Du|^{p-2}A(u)[Du,Du]+G_0+\operatorname{div}\mathcal R(Du),
 \label{eq.rewrite}
\end{equation}
where $|G_0|\le C_9(1+|Du|^{p-2})$.
\end{lemma}

\begin{proof}
For $s=|Z|\ge1$, factor the weight as
\[
 w_{p,\delta}^{(\sigma)}(s^2)
 =(\delta+s^2)^{(p-2)/2}
 \left(1+\frac{\sigma}{(\delta+s^2)^{n/2}}\right)^{(p-n)/n}.
\]
Therefore, we can write
\begin{equation}\label{eq.factor}
\begin{aligned}
w_{p,\delta}^{(\sigma)}(s^2)
 -s^{p-2}=& \Big[ (\delta+s^2)^{(p-2)/2}-s^{p-2}\Big]
 \left(1+\frac{\sigma}{(\delta+s^2)^{n/2}}\right)^{(p-n)/n}\\
 &+s^{p-2} \Big[
 \left(1+\frac{\sigma}{(\delta+s^2)^{n/2}}\right)^{(p-n)/n}-1\Big].
\end{aligned}
\end{equation}
We now apply the mean-value theorem to the first expression in square brackets as a function of $s^2$, to estimate it uniformly in the parameters $p,\delta$ and $\sigma$ as by the thesis: there exists $\xi \in (s^2,s^2+\delta) \subseteq (s^2,2 s^2)$
\[
|(\delta+s^2)^{(p-2)/2}-s^{p-2}| \le \tfrac{p-2}{2} \delta |\xi|^{(p-4)/2} \le \delta P_0 2^{P_0} s^{p-4}.
\]
Notice that this chain of inequalities holds even for $p<4$ by the lower bound on $\xi$. Next, we apply the mean-value theorem to the second expression in square brackets, this time as a function of
\[
x:=\frac{\sigma}{(\delta+s^2)^{n/2}},
\]
to estimate it again uniformly in the involved parameters: there exists $\zeta \in (1,1+x)$ such that
\[
|(1+x)^{(p-n)/n}-1| \le \tfrac{p-n}{n} \zeta^{(p-2 n)/n}  x \le 2 P_0 (p-n) s^{-n}.
\]
In the last step we have used that $P_0 <2n$, the lower bound on $\zeta$ and the upper bound $x \le s^{-n}$. Altogether, multiplying \eqref{eq.factor} by $s$ and using these two bounds we obtain
\[
 |\mathcal R(Z)|
 \le C\delta (1+x)^{(p-n)/n}|Z|^{p-3}+C(p-n)\,|Z|^{p-n-1} \le C(1+|Z|^{p-3}).
\]
Here $p-n-1<0$ and $p-3\ge0$, and the constant $C$ contains also the factor $(1+x)^{(p-n)/n} \le 2^{P_0}$.

For $s=|Z|\le1$, the weight $w$ is uniformly
bounded, so infer directly that $|\mathcal R(Z)|\le C|Z| \le C$, concluding the proof of the first inequality in \eqref{eq.Rbound}. To prove the second, is enough to multiply by $|Z|$ and use that $p-2 >1$. Finally, if we set
\[
G_0:=\bigl(w_{p,\delta}^{(\sigma)}(|\nabla u|^2)-|\nabla u|^{p-2}\bigr)
   A(u)(\nabla u,\nabla u),
\]
then we can easily rewrite \eqref{eq.ELsystemrescaled} as \eqref{eq.rewrite}.
Moreover, the quantity $G_0$ satisfies the bound asserted in the thesis, because $A$ is bounded and
$|G_0|\le C|\mathcal R(\nabla u)|\,|\nabla u|$.\qedhere
\end{proof}

\begin{lemma}[Uniform higher integrability]
\label{lemma.higherintegrability}
There are $\nu_0>0$, $\varepsilon_1>0$ and $C_{10}<\infty$ such
that, by possibly decreasing $P_0>n$, every solution $u_{p,\delta}^{(\sigma)}$ as in Theorem~\ref{th.epsilon} on $B_2$, with
$D_n(u_{p,\delta}^{(\sigma)};B_2)^{1/n}<\varepsilon_1$, satisfies
\begin{equation}
\|\nabla u_{p,\delta}^{(\sigma)}\|_{L^{n+\nu_0}(B_1)}\le C_{10}.
\label{eq.higherintegrability}
\end{equation}
All constants are independent of $p\in(n,P_0)$ and $\delta,\sigma\in(0,1]$.
\end{lemma}

\begin{proof}
In order to simplify the notation, we are going to denote $u:=u_{p,\delta}^{(\sigma)}$ and analogously for the other quantities depending on these parameters. Consider a cut-off function $\eta\in C_c^\infty(B_{3/2})$, $0\le\eta\le1$, with
$\eta\equiv 1$ on $B_1$, and set
\[
 v:=\eta(u-[u]_{B_2}).
\]
Multiplying
\eqref{eq.rewrite} by $\eta^{p-1}$ and rearranging yields the following system on $B_2$
\begin{equation}
 -\Div [|\nabla v|^{p-2} \nabla v]=T+G+\operatorname{div}F,
 \label{eq.localized}
\end{equation}
where
\begin{align*}
 T&:=\eta^{p-1}|\nabla u|^{p-2}A(u)[\nabla u,\nabla u],\\
 F&:=\eta^{p-1}\mathcal R(\nabla u)+\eta^{p-1}|\nabla u|^{p-2} \nabla u-|\nabla v|^{p-2} \nabla v,\\
 G&:=\eta^{p-1}G_0-\nabla (\eta^{p-1})\mathbin{\cdot}
\bigl(|\nabla u|^{p-2} \nabla u+\mathcal R(\nabla u)\bigr).
\end{align*}
Since $\eta \nabla u=\nabla v-(u-u_{B_2})\otimes \nabla \eta$, and $N$ is closed, elementary inequality \eqref{eq.elementary2} (with $X=\eta \nabla u$ and $Y=(u-u_{B_2})\otimes \nabla \eta$)
and Lemma~\ref{lemma.correction} imply
\begin{equation}
 |T|\le C|\nabla u|\bigl(|\nabla v|^{p-1}+1\bigr),\quad |F|\le C(1+|\nabla u|^{p-2}),\quad
 |G|\le C(1+|\nabla u|^{p-1}).\label{eq.localizederror}
\end{equation}
Choose a small $\nu\in(0,1/4)$ and set $r:=\tfrac{p+\nu}{1+\nu}$. The nonlinear Hodge estimate (see for example \cite{DMLreg,MMS,IS}) gives
$\varphi\in W^{1,r}_0(B_2,\mathbb R^L)$ and $H\in L^r(B_2)$ with
\begin{align}
 |\nabla v|^\nu \nabla v&=\nabla \varphi+H,\label{eq.hodge}\\
 \|\nabla \varphi\|_{L^r}&\le C\|\nabla v\|_{L^{p+\nu}}^{1+\nu},\quad
 \|H\|_{L^r}\le C\nu\|\nabla v\|_{L^{p+\nu}}^{1+\nu}.
 \label{eq.hodgeestimate}
\end{align}
The constants are uniform when $p\in(n,P_0)$ and $\nu\in(0,\tfrac{1}{4})$. Observe that $\|\nabla v\|_{L^{p+\nu}}<\infty$ because of the a-priori smoothness of $u$, although no uniform bound is available.

Fix $\nu=\nu_0$ so small that $C\nu_0\le 1/2$ in the estimate for $H$ in \eqref{eq.hodgeestimate}. Decreasing $P_0>n$ so that $P_0-n<\nu_0/2$, we can assume the following inequalities for all $p\in(n,P_0)$,
\begin{equation}\label{eq.exponents}
 p<n+1,\quad r<n,\quad
 \tfrac{n}{n-p+2}<r,\quad
 \tfrac{n}{n-1}<\tfrac{n}{n-p+1}<r^*.
\end{equation}
Multiplying \eqref{eq.hodge}
with $|\nabla v|^{p-2} \nabla v$ and using \eqref{eq.hodgeestimate} gives
\[
 \int_{B_2} |\nabla v|^{p+\nu}
 \le \left|\int_{B_2}|\nabla v|^{p-2} \nabla v \cdot \nabla \varphi\right|
       +C\nu \int_{B_2} |\nabla v|^{p+\nu}.
\]
By our choice of $\nu_0$ we can absorb the last term. Testing \eqref{eq.localized} with $\varphi$, we obtain
\[
 \int_{B_2} |\nabla v|^{p+\nu}
 \le C\left|\int_{B_2}|\nabla v|^{p-2} \nabla v \cdot \nabla \varphi\right| \le C\int_{B_2} |T| |\varphi|+|G| |\varphi| +|F| |\nabla \varphi|.
\]
The first summand involving $T$ is estimated by a combination of \eqref{eq.hodgeestimate}, \eqref{eq.exponents}, H\"older's (using $\tfrac1n+\tfrac{p-1}{p+\nu}+\tfrac1{r^*}=1.
$) and Sobolev's inequality
\begin{align*}
\int_{B_2} |T| |\varphi|&\le C \int_{B_2}|\nabla u|\,|\nabla v|^{p-1}|\varphi|+|\nabla u| |\varphi|
 \le C D_n(u;B_2)^{\frac{1}{n} }  \Big( \int_{B_2} |\nabla v|^{p+\nu} \Big)^{\frac{p-1}{p+\nu} } \|\varphi\|_{L^{r^*}}\\
 &+C D_n(u;B_2)^{\frac{1}{n} } \|\varphi\|_{L^{\frac{n}{n-1} } }
 \le C D_n(u;B_2)^{\frac{1}{n} } \int_{B_2} |\nabla v|^{p+\nu}+C D_n(u;B_2)^{\frac{1}{n} } \|\nabla \varphi\|_{L^{r} }\\
 &\le C D_n(u;B_2)^{\frac{1}{n} } \int_{B_2} |\nabla v|^{p+\nu}+C D_n(u;B_2)^{\frac{1}{n} } \Big( \int_{B_2} |\nabla v|^{p+\nu} \Big)^{\frac{1+\nu}{p+\nu} }.
\end{align*}
Integrating the last two estimates in \eqref{eq.localizederror} we get
\begin{equation}
 \|F\|_{L^{n/(p-2)}}\le C(1+D_n(u;B_2)^{\frac{p-2}{n} }),\qquad
 \|G\|_{L^{n/(p-1)}}\le C(1+D_n(u;B_2)^{\frac{p-1}{n} }).
 \label{eq.integratederror}
\end{equation}
Their H\"older conjugate exponents are respectively $n/(n-p+2)$ and $n/(n-p+1)$.
From \eqref{eq.exponents}, Holder's and Sobolev's inequalities, we deduce therefore a bound on the other two integral summands involving $F$ and $G$
\begin{align*}
 \int_{B_2}|F|\,|\nabla \varphi|
 &\le C(1+D_n(u;B_2)^{\frac{p-2}{n} })\|\nabla \varphi\|_{n/(n-p+2)}\le C(1+D_n(u;B_2)^{\frac{p-2}{n} })\|\nabla \varphi\|_{r} \\
 &\le C(1+D_n(u;B_2)^{\frac{p-2}{n} })\Big( \int_{B_2} |\nabla v|^{p+\nu} \Big)^{\frac{1+\nu}{p+\nu} },\\
 \int_{B_2}|G|\,|\varphi|
 &\le C(1+D_n(u;B_2)^{\frac{p-1}{n} })\|\varphi\|_{n/(n-p+1)}\le C(1+D_n(u;B_2)^{\frac{p-1}{n} })\| \varphi\|_{r^*} \\
 &\le C(1+D_n(u;B_2)^{\frac{p-1}{n} })\|\nabla \varphi\|_{r} \le C(1+D_n(u;B_2)^{\frac{p-1}{n} })\Big( \int_{B_2} |\nabla v|^{p+\nu} \Big)^{\frac{1+\nu}{p+\nu} }.
\end{align*}
Combining the three estimates obtained above, together with the hypothesis $D_n(u;B_2)^{1/n}<\varepsilon_1$, we arrive at
\[
 \int_{B_2} |\nabla v|^{p+\nu} 
 \le C\varepsilon_1\int_{B_2} |\nabla v|^{p+\nu} 
   +C(1+\varepsilon_1+\varepsilon_1^{p-2}+\varepsilon_1^{p-1})\Big( \int_{B_2} |\nabla v|^{p+\nu} \Big)^{\frac{1+\nu}{p+\nu} }.
\]
Choose now $\varepsilon_1$ so small that
$C\varepsilon_1\le1/2$. After absorbing and rearranging (without loss of generality $\|\nabla v\|_{p+\nu}\neq 0$), we obtain the uniform bound:
\[
\int_{B_2} |\nabla v|^{p+\nu} 
 \le C(\varepsilon_1,\nu) \Longrightarrow \int_{B_1} |\nabla u|^{n+\nu} 
 \le |B_1|^{\frac{p-n}{p+\nu} } \Big( \int_{B_1} |\nabla u|^{p+\nu} \Big)^{\frac{n+\nu}{p+\nu} }
 \le C(\varepsilon_1,\nu).
\]
In the last step, we used the properties of $\eta$, finally proving \eqref{eq.higherintegrability}.
\end{proof}

\begin{proof}[Proof of Theorem~\ref{th.epsilon}]
We will prove here the Theorem for a domain Euclidean ball, leaving the domain Riemannian manifold case to the Appendix \ref{appendix.manifold}. For the uniformity in the parameter $\sigma$, we refer the reader to Appendix \ref{appendix.uniformsigma}. First of all, take $R=1$. Lemma~\ref{lemma.higherintegrability} and Morrey's embedding imply the uniform bound
\begin{equation}
 [u]_{C^{0,\beta}(B_{3/4})}\le C,
 \quad \text{where } \ \beta:=\frac{\nu_0}{n+\nu_0}>0.
 \label{eq.holder}
\end{equation}
Choose a radius $\rho_N>0$ smaller than the uniform small-image
existence and uniqueness radii of \cite[Proposition~2.8 and
Proposition~3.3]{DML} (see also Appendix \ref{appendix.uniformsigma}). Choose a fixed $r_0>0$ so small that
$B_{4r_0}(x)\subset B_{3/4}$ for all $x\in B_{1/2}$ and
\[
 u(B_{4r_0}(x))\subset B^N_{\rho_N/4}(u(x)).
\]
This choice is uniform by \eqref{eq.holder}. By
\cite[Propositions~2.8 and~3.3]{DML} and Appendix~\ref{appendix.uniformsigma},
$u$ agrees with the small-image minimizer having its trace. To compare with
arbitrary competitors, shrink $\rho_N$ so that $d_N(q,\cdot)^2/2$ is strictly
convex on $B^N_{2\rho_N}(q)$, uniformly in $q$. Consider the retraction to $B^N_{\rho_N}(q)$ defined on the sphere $\partial B^N_r(q)$ as follows: we send it to itself if $r \in [0,\rho_N]$, to the sphere $\partial B^N_{2\rho_N-r}(q)$ if $r\in [\rho_N,2\rho_N]$, and to the point $q$ beyond $2\rho_N$. This map is
$1$-Lipschitz. Indeed, the Gauss lemma splits radial and angular lengths,
and strict convexity makes the length of every angular Jacobi field
nondecreasing along the radial segment. Composition preserves the trace
and can only decrease $E^{(\sigma)}_{p,\delta}$. Thus $u$ minimizes among
all competitors with its trace on $B_{4r_0}(x)$, without any constraint on the image.

From the definition of the weight \eqref{eq:weightrescaled}, uniformly in the parameters, we can bound
\begin{equation}
 0\le f_{p,\delta}^{(\sigma)}(s)\le C(s+s^{p/2}),\quad \forall s\ge0.
 \label{eq.energy-upper}
\end{equation}
Hence, by the higher integrability \eqref{eq.higherintegrability}, H\"older's inequality and $p<P_0<n+\nu_0/2$, every ball $B_r(x)\subset B_{1}$ satisfies
\begin{equation}
 E^{(\sigma)}_{p,\delta}(u;B_r(x))
 \le C \int_{B_r(x)} |\nabla u|^2+|\nabla u|^p \le  C\left(r^{n(1-2/(n+\nu_0))}
 +r^{n(1-P_0/(n+\nu_0))}\right).
 \label{eq.smallenergy}
\end{equation}
Both exponents appearing above are positive. Let $\varepsilon_{\rm I}\in(0,1)$ be the small-energy constant in \cite[Theorem~1.3(a)]{DML}, decreased if necessary. Since $r_0^{p-n}\le1$, we may choose $r_0$ smaller so that
\[
 r_0^{p-n} E^{(\sigma)}_{p,\delta}(u;B_{r_0}(x))\le\varepsilon_{\rm I}^{P_0}
 \le\varepsilon_{\rm I}^{p}
\]
for all $x\in B_{1/2}$ (see also Appendix~\ref{appendix.uniformsigma}).
Applying \cite[Theorem~1.3(a)]{DML} we obtain uniform $C^{1,\alpha_1}$-bounds on a fixed smaller ball $B_{\tau_0 r_0}(x)$ where $\alpha_1$ and $\tau_0$ are independent of the parameters. Covering $B_{1/2}$ with the balls $B_{\tau_0 r_0}(x)$ proves \eqref{eq.c1alpha} for $R=1$. For a general $R\le1$, we consider a rescaling $v(y):=u(x_0+Ry)$. This map solves \eqref{eq.ELsystemrescaled} with respect to the parameters
\[
 \delta_R:=R^2\delta \in(0,1],\qquad \sigma_R:=R^n \sigma\in(0,1],
\]
and the same exponent $p$.
Moreover, $D_n(v;B_2)=D_n(u;B_{2R}(x_0))$ is small. Hence, we can apply the estimate above, and rescaling back to $u$ we obtain \eqref{eq.c1alpha}.
\end{proof}
\begin{remark}

The regularity theorem in \cite{DML} is stated for $\sigma=1$.
We give the details for $0<\sigma<1$ in Appendix~\ref{appendix.uniformsigma}.
\end{remark}
As a Corollary, we obtain the following energy gap.
\begin{corollary}[Uniform energy gap for critical maps]\label{cor.gapsolutions}
There is $\varepsilon_2=\varepsilon_2(M,N,P_0)>0$ such that every non-constant $C^{1,\alpha}$-regular
solution of \eqref{eq.ELsystemrescaled}, with parameters $p\in(n,P_0)$ and $\delta,\, \sigma \in (0,1]$, must satisfy
$D_n(u;M) \ge \varepsilon_2^n$.
\end{corollary}
\begin{proof}
We will argue by contradiction. Consider a solution $u$ (we make implicit the dependence on the parameters) of \eqref{eq.ELsystemrescaled} with global energy $D_n(u;M)$ as small as we wish. Restricting $u$ to a small ball $B_r \subsetneq M$, for $r<r_0$, we can apply Theorem \ref{th.epsilon} to deduce uniform $C^{1,\alpha_0}$-bounds when the global $n$-energy of $u$ is smaller than $\varepsilon_1$, and hence uniform small $C^{1,\alpha_1}$-bounds for some fixed $\alpha_1<\alpha_0$ via standard interpolation. Covering $M$ with finitely many such balls, we can apply all these estimates to bound the global oscillation of $u$, and hence to show that its image lies in an arbitrarily small ball inside $N$. On such a ball let $F(z)=\tfrac12 d_N(z,q)^2$, with $\Hess F\ge c h$. Testing \eqref{eq.ELsystemrescaled} on $M$ with $\nabla F(u)$ we get
\[
 0=\int_{M} w_{p,\delta}^{(\sigma)}(|\nabla u|^2) \Hess F(u)(\nabla     u,\nabla u)
 \ge c\int_{M}|\nabla u|^p.
\]
This forces the map $u$ to be constant, a contradiction.
\end{proof}
A similar energy gap holds for $n$-harmonic bubbles as well.
\begin{lemma}[Uniform energy gap for bubbles]\label{lem:bubblegap}
There is $\varepsilon_3=\varepsilon_3(n,N,h)>0$ such that for every $\alpha\in(0,1)$ every non-constant, $C^{1,\alpha}$-regular,
$n$-harmonic map $\omega$ from $\Sph^n$ into $N$ satisfies
$\tfrac{1}{n}\int_{\Sph^n}|\nabla \omega|^n\ge\varepsilon_3$.
\end{lemma}
\begin{proof}
The proof follows by a similar contradiction argument as in Corollary \ref{cor.gapsolutions}, but this time we use the small-energy gradient estimate for $C^1$, $n$-harmonic maps in \cite[Theorem 2.1]{DF} to arrive to a contradiction.
\end{proof}

\section{The spherical case}\label{sec:sphere}
In this Section we are going to prove the linear no-neck estimate valid for spherical targeted maps claimed in Theorem~\ref{th.sphericaldiameter}.  More precisely, we are going to prove for any $C^1$ solution $u$ to the rescaled system \eqref{eq.ELsystemrescaled} on a neighbourhood of $\overline{B_b}$, the exact same estimate \eqref{eq.sphericaldiameter} with the constant $C_1$ independent also of $\sigma \in [0,1]$.
\begin{equation}\label{eq.rescaleddiameterspherical}
\operatorname{osc}_{A(a,b)} u\leq C_1 \sup_{a\le r\le b}\operatorname{osc}_{\partial B_r}u. 
\end{equation}
Throughout this entire Section, the parameters are going to be fixed: $p \in [n,+\infty)$, $\delta \in [0,1]$ and $\sigma \in [0,1]$, and we are going to drop them from our notation, making the dependence upon them implicit. The proof applies for $n\ge 2$.

\subsection{The angular elliptic equation}

For harmonic maps into spheres, Yang~\cite[(2.12)]{Yang} derived a divergence equation for the longitude function. From the rotational conservation law~\eqref{eq:current} we deduce its weighted analogue for our maps.

\begin{lemma}\label{lem:angle}
Fix perpendicular unit vectors $q,e \in S^l$ and an open domain $\Omega$ on which
$u \cdot q>0$. Set
\[
 \vartheta:=\arctan\frac{u \cdot e}{u \cdot q},\qquad
 \Upsilon(x):=w(x)\bigl((u \cdot q)^2+(u \cdot e)^2\bigr).
\]
Then $\Upsilon\ge 0$, $\Upsilon(x)=0$ if and only if $w(x)=0$, and
\begin{equation}\label{eq:angle}
 \Div (\Upsilon\nabla\vartheta)=0.
\end{equation}
In particular, on every sphere $\partial B_s$ contained in $\Omega$, one has
\begin{equation}\label{eq:angleflux}
 \int_{\partial B_s}\Upsilon\, \partial_r\vartheta\dd S=0.
\end{equation}
\end{lemma}
\begin{proof}
Since $u \cdot q>0$, the angular function $\vartheta$ defined is smooth and single-valued. It is easy to see that
\begin{align*}
 ((u \cdot q)^2+(u \cdot e)^2)\nabla\vartheta
 &=\frac{(u \cdot q)^2+(u \cdot e)^2}{1+(u \cdot e/u \cdot q)^2}
       \frac{(u \cdot q)\nabla (u \cdot e)-(u \cdot e)\nabla (u \cdot q)}{(u \cdot q)^2}\\
       &=(u \cdot q)\nabla (u \cdot e)-(u \cdot e)\nabla (u \cdot q).
\end{align*}
Multiplying by the weight $w$ and applying the conservation law \eqref{eq:current} proves equation \eqref{eq:angle}.
The non-negativity of $\Upsilon$ follows from $u \cdot q>0$ on $\Omega$ together with $w\ge 0$, since $\delta,\sigma\ge0$. Similarly, any zero of $\Upsilon$ must annihilate also $w$, and conversely. Finally, to prove the identity \eqref{eq:angleflux} we first integrate the global conservation law \eqref{eq:current} inside $B_s$ and then identify the weighted rotational field on the sphere with $\Upsilon \nabla \vartheta$. In particular we do not need $u \cdot q>0$ on the entire enclosed ball $B_s$.
\end{proof}
The next lemma will give some very mild $L^\infty$-control on the angular functions defined above, which still suffices for our purposes. We state in a weak form which may be of interest in other contexts.
\begin{lemma}[Overlap of images under no flux]\label{lem:overlap}
On an annulus $A=A(a,b)$, consider a function $\vartheta\in W^{1,\infty}(\overline A)$ satisfying
\begin{equation}\label{eq:scalar}
 \Div (\Upsilon\nabla\vartheta)=0,
\end{equation}
where $\Upsilon\in \mathbb{L}^1(\overline A)$ is a non-negative weight function $\Upsilon\ge0$ whose zero-set is contained in that of $\nabla \vartheta$ up to null-sets.
Assume $\int_{\partial B_s}\Upsilon \, \partial_r\vartheta=0$ for a.e. $a\le s\le b$.
Then for all $s_1,\, s_2 \in [a,b]$
\begin{equation}\label{eq:overlap}
 \bigl[\min_{\partial B_{s_1}}\vartheta,\max_{\partial B_{s_1}}\vartheta\bigr]
 \cap
 \bigl[\min_{\partial B_{s_2}}\vartheta,\max_{\partial B_{s_2}}\vartheta\bigr]
 \ne\varnothing.
\end{equation}
\end{lemma}
\begin{proof}
Fix $a\le s_1<s_2\le b$ and suppose that \eqref{eq:overlap} fails.
Replacing $\vartheta$ by $-\vartheta$ if needed, we can assume there exist
$\alpha<\beta$ such that
\[
 \vartheta|_{\partial B_{s_2} }<\alpha<\beta<\vartheta|_{\partial B_{s_1} }.
\]
Choose a smooth nondecreasing function $F:\R\to[0,1]$ with $F=0$
on $(-\infty,\alpha]$, $F=1$ on $[\beta,\infty)$ and $F'>0$ on
$(\alpha,\beta)$. By continuity, $F(\vartheta)$ is equal to $1$ near $\partial B_{s_1}$ and to $0$ near $\partial B_{s_2}$.
Choose a smooth radial function $\zeta$ with the same values near these spheres. We test \eqref{eq:scalar} with
$F(\vartheta)-\zeta$ on $A(s_1,s_2)$, extended by zero. We are allowed to do so, since mollifying this function we get uniformly bounded gradients converging a.e., and $\Upsilon\nabla\vartheta\in L^1(A)$. Thus, by the zero flux assumption,
\[
 \int_{A(s_1,s_2)}\Upsilon F'(\vartheta)|\nabla\vartheta|^2\dd x
 =\int_{s_1}^{s_2}\zeta'(r)\int_{\partial B_r}\Upsilon\,\partial_r\vartheta\dd S\dd r=0.
\]
We know that $0\le F'\le\|F'\|_\infty$, so it follows that
\[
 \int_{A(s_1,s_2)} \Upsilon|\nabla(F\circ\vartheta)|^2\dd x
 \le\|F'\|_\infty\int_{A(s_1,s_2)} \Upsilon \,F'(\vartheta)|\nabla\vartheta|^2\dd x=0.
\]
Since $\nabla\vartheta=0$ a.e.\ on $\{\Upsilon=0\}$, we have $\nabla(F\circ\vartheta)=0$ a.e.\ on $A(s_1,s_2)$. This contradicts the two different values of $F\circ\vartheta$ because the annulus is connected.
\end{proof}

\subsection{Proof of Theorem~\ref{th.sphericaldiameter}}

We are now going to prove Theorem~\ref{th.sphericaldiameter} in two Steps. In the first, we combine the overlap of images Lemma \ref{lem:overlap} above with a first exit argument for solutions with small oscillation. In the second, we use a dichotomy argument to reduce to the first.
\begin{proposition}
\label{prop.smallsphericaldiameter}
Let $u$ be a smooth solution of~\eqref{eq.ELsystemrescaled} with parameters $p \in [n,+\infty)$, $\delta,\, \sigma \in [0,1]$, targeted in the
unit round sphere $(\Sph^l,g_{\Sph^l})$, and defined on a neighborhood of
$\overline{B_b}$. Fix $a\in(0,b)$. There are dimensional constants $\varepsilon_4=\varepsilon_4(l)>0$ and $C_{11}=C_{11}(l)<+\infty$, such that
\begin{equation}\label{eq.smallsphericaldiameter}
\sup_{a\le r\le b}\operatorname{osc}_{\partial B_r}u +\operatorname{osc}_{\partial B_b}u <\varepsilon_4
 \quad\Longrightarrow\quad
\operatorname{osc}_{A(a,b)}u
 \leq C_{11}\sup_{a\le r\le b}\operatorname{osc}_{\partial B_r}u.
\end{equation}
\end{proposition}
\begin{proof}
Let us set $\mu:=\sup_{a\le r\le b}\operatorname{osc}_{\partial B_r}u$ and $\tau:=\operatorname{osc}_{\partial B_b}u$. Choose an arbitrary point $x_b\in\partial B_b$ and set $q=u(x_b)\in\Sph^l$.
By definition of $\tau$ we know that
\begin{equation}\label{eq:outer}
 \sup_{\partial B_b}|u-q|\le\tau.
\end{equation}
Complete $q$ to an orthonormal basis $(q,e_1,\dots,e_l)$ of
$\R^{l+1}$. Fix a spherical cap
\[
 \mathcal C:=\{z\in\Sph^l:\ |z-q|<\tfrac12\}.
\]
On its closure
\begin{equation}\label{eq:u0}
z\cdot q=1-\frac{|z-q|^2}{2}\ge\frac78.
\end{equation}
Therefore we can define the following smooth angular functions on $\overline{\mathcal C}$
\begin{equation}\label{eq:angles}
\vartheta_j(z)=\arctan\frac{z\cdot e_j}{z\cdot q},
 \quad j=1,\ldots,l.
\end{equation}
For all $z,z'\in\overline{\mathcal C}$, we obtain 
\begin{equation}\label{eq:Lip}
 |\vartheta_j(z)-\vartheta_j(z')| \le \max_{\overline{\mathcal C} } |\nabla \vartheta_j| \cdot|z-z'| \le \tfrac{8}{7} |z-z'|.
\end{equation}
Indeed, the gradient of $\arctan(y/x)$ has norm $(x^2+y^2)^{-1/2}\le 8/7$ in the half-space $x\ge7/8$.

\medskip

\emph{Step 1:} We are going to prove that the entire annulus is mapped inside the fixed cap $\mathcal{C}$.
Suppose by contradiction this was not the case. Choosing $\tau<\varepsilon_4< \tfrac{1}{2}$, by \eqref{eq:outer} we deduce that $ u(\partial B_b) \subset \mathcal C$, hence by continuity there must be a smallest
radius $s_*\in[a,b)$, with
\[
 u(\partial B_s)\subset\overline{\mathcal C}
 \quad \forall s_*\le s\le b,\qquad
 |u(s_*\omega_*)-q|=\tfrac{1}{2}
\]
for some $\omega_*\in\Sph^{n-1}$. At the point $z_*=u(s_*\omega_*)$ by construction we obtain
\[
 z_*\cdot q=\frac{7}{8},\qquad
 \sum_{j=1}^{l} (z_*\cdot e_j)^2
 =|z_*-(z_*\cdot q) q|^2=1-\tfrac{49}{64}=\tfrac{15}{64}.
\]
Therefore, for some $j_*$, we must have
\begin{equation}\label{eq:largeangle}
\frac{|z_*\cdot e_{j_*}|}{z_*\cdot q} \ge \tfrac{\sqrt{15}}{7 \sqrt{l}} \Rightarrow |\vartheta_{j_*}(z_*)|
 \ge \arctan\left(\tfrac{\sqrt{15}}{7 \sqrt{l}}\right)
 =:c_l>0.
\end{equation}
From Lemma~\ref{lem:angle}, the angle function $\vartheta_{j_*}\circ u$  satisfies on
$A(s_*,b)$ both the assumptions of Lemma~\ref{lem:overlap}, hence the images of $\vartheta_{j_*}\circ u$ restricted to $\partial B_{s_*}$ and to
$\partial B_b$ must overlap. By \eqref{eq:Lip} and the definition of
$\mu$, the image of $\vartheta_{j_*} \circ u$ restricted to $\partial B_{s_*}$ has length at most $\tfrac{8}{7} \mu$ and contains
$\vartheta_{j_*}(z_*)$; hence every point of it has absolute
value at least $c_l-\tfrac{8}{7} \mu$. On the outer sphere $\partial B_b$,
\eqref{eq:outer} and \eqref{eq:Lip} show
$|\vartheta_{j_*}(u)|\le \tfrac{8}{7} \tau$ because $\vartheta_{j_*}(q)=0$.
Therefore, choosing $\varepsilon_4$ small enough so that $\mu+\tau<\tfrac{7}{8} c_l$, these two images cannot overlap, a contradiction. In summmary, for $\mu+\tau<\tfrac{7}{8} c_l$ we have shown so far that
\begin{equation}\label{eq:stay}
 u(A(a,b))\subset \mathcal C.
\end{equation}
\emph{Step 2:} From Step 1 we infer the following uniform angular bound on any sphere.
Fix $s\in[a,b]$ and $j\in\{1,\ldots,l\}$. Lemmas~\ref{lem:angle}
and \ref{lem:overlap}, applied on $A(s,b)$, show that the images of
$\vartheta_j(u)$ restricted to $\partial B_s$ and $\partial B_b$ intersect. The
outer sphere is mapped to $[-\tfrac{8}{7}\tau,\tfrac{8}{7}\tau]$, whereas the image of the inner sphere has
length at most $\tfrac{8}{7}\mu$. Consequently, for all $j=1,...,l$ and $s \in [a,b]$ we have
\begin{equation}\label{eq:boundangles}
 \sup_{\partial B_s}|\vartheta_j(u)|\le \tfrac{8}{7}(\tau+\mu).
\end{equation}

\emph{Step 3:} We exploit the angular bounds from Step 2 to bound the oscillation.
For $z\in\overline{\mathcal C}$, put $t_j=\tan\vartheta_j(z)$.
Then
\[
 z=\frac{q+\sum_{j=1}^l t_j e_j}
 {\sqrt{1+\sum_{j=1}^l t_j^2}}.
\]
All the angle functions $\vartheta_j$ have absolute value at most
$\arctan(4/7)<\pi/4$ on the cap; on that interval $|\tan\vartheta_j|\le2|\vartheta_j|$.
It follows that
\begin{align*}
 |z-q|&=\left|\tfrac{q+\sum_j t_je_j}{\sqrt{1+|t|^2}}-q\right|
 \le\tfrac{|t|}{\sqrt{1+|t|^2}}
       +\left(1-\tfrac1{\sqrt{1+|t|^2}}\right)\le 2|t| \le4\Bigl(\sum_{j=1}^l \vartheta_j(z)^2\Bigr)^{1/2}.
\end{align*}
Combining with \eqref{eq:boundangles}, for every $x\in A(a,b)$,
\begin{equation}\label{eq:qbound}
 |u(x)-q|\le \tfrac{32}{7}\sqrt l\,(\mu+\tau).
\end{equation}
Hence
$\osc_{A(a,b)}u\le10\sqrt l\,(\mu+\tau)$, which concludes the proof by choosing $C_{11}:= 20 \sqrt{l}$.
\end{proof}

\begin{proof}[Proof of Theorem \ref{th.sphericaldiameter}]
Set $C:=\max\{\pi,C_{11} \}$. Consider the two complementary cases: if
\[
C \sup_{a\le r\le b}\operatorname{osc}_{\partial B_r}u\ge\varepsilon_4,
\]
then the desired estimate follows immediately from the bound
\[
\operatorname{osc}_{A(a,b)} u \le\operatorname{diam}_N(N)
\le \tfrac{C \operatorname{diam} N}{\varepsilon_4} \,\sup_{a\le r\le b}\operatorname{osc}_{\partial B_r}u,
\]
which leads to the conclusion by choosing $C_1:=\tfrac{C\operatorname{diam}N}{\varepsilon_4}$.
\smallskip

Otherwise, it must be
\[
C \sup_{a\le r\le b}\operatorname{osc}_{\partial B_r}u<\varepsilon_4,
\]
and we can appeal directly to Proposition \ref{prop.smallsphericaldiameter} to bound the oscillation of $u$ on the whole annulus $A(a,b)$. Integrating the bubbling gradient norm bound along great circles, we obtain the last assertion in Theorem \ref{th.sphericaldiameter} with constant $C_2:=\pi^2 C_1/2$.
\end{proof}

\begin{corollary}[No-neck property in the spherical case]
Consider sequences of radii $0<a_k<b_k$, and a sequence $(u_k)$ of $C^1$ solutions to \eqref{eq.ELsystemrescaled} targeted in the round sphere $\Sph^l$, with parameters $n\le p_k \le P_0$, $\delta_k,\, \sigma_k \in [0,1]$, and each defined on a neighbourhood of the corresponding closed ball $\bar{B}_{b_k}$. If $\|\nabla u_k\|_{\mathfrak{B}(A(a_k,b_k))} \longrightarrow 0$,
then
$\diam_{\Sph^l}u_k(A(a_k,b_k))\to0$.
\end{corollary}
\begin{proof}
Both $\mu_k$ and $\tau_k$ are at most $\pi\|\nabla u_k\|_{\mathfrak{B}(A(a_k,b_k))}$ by
\eqref{eq:gammaosc}, so for sufficiently large $k$, $\mu_k+\tau_k<\varepsilon_4$, we can apply \eqref{eq.rescaleddiameterspherical} to deduce that
\[
\diam_{\Sph^l} u_k(A(a_k,b_k))
 \le \tfrac{\pi}{2} C_1 \mu_k
 \le \tfrac{\pi^2}{2} C_1 \|\nabla u_k\|_{\mathfrak{B}(A(a_k,b_k))}\longrightarrow0.\qedhere
\]
\end{proof}

\section{The homogeneous case}\label{sec:homogeneous}
In this Section we are going to prove Theorem~\ref{th.homogeneousdiameter}. More precisely, we are going to prove for any $C^1$ solution $u$ to the rescaled system \eqref{eq.ELsystemrescaled} on a neighbourhood of $\overline{B_b}$, the estimate
\begin{equation}\label{eq.rescaleddiameterhomogeneous}
 \operatorname{diam}_N u(A(a,b))\leq C(n,P,N) \Phi \big( \gamma,b^{p-n} E_{p,\delta}^{(\sigma)}(u;A(a,b)) \big). 
\end{equation}
Throughout this section,
$N=G/H$ is a fixed closed homogeneous target, with associated Lie algebra $\mathfrak{g}$, and the parameters are fixed (and dropped from the notation) in the intervals $ p\in [n,P_0]$, $\delta,\, \sigma \in [0,1]$. Here $P_0=P$ is the arbitrary upper bound in Theorem~\ref{th.homogeneousdiameter}. Constants will depend only on the target $N$, its fixed isometric embedding into some $\R^L$,
$n$, and $P_0$, unless otherwise stated. The proof applies for $n\ge 2$.

\subsection{Caccioppoli estimate under small image}
By closedness of $N$ we can choose $\rho_0=\rho_0(N)>0$ small enough so that for all $q\in N$ and $\rho<\rho_0$, the function
$F_q(z)=\frac12d_N(z,q)^2$ is smooth on $B_{2\rho}^N(q)$ and
$\Hess_NF_q\ge c h$ there, with $c>0$ uniform.
By possibly shrinking $\rho_0$ further, we can ensure
that minimizing geodesics between points of $\overline{B_\rho^N(q)}$
remain inside $B_{2\rho}^N(q)$. Letting $X_j$ and $Y_j$ be Helein's fields associated to $N$ recalled in Section \ref{sec:preliminaries}, we define local projecting functions $c_{j,q}:=dF_q(Y_j)$. These play a role similar to the angular functions in the spherical case treated before, but account for the possible non-integrability of Helein's vector fields. Shrinking even further $\rho_0$ we can assume that the $c_{j,q}$'s have uniformly (in $q$) bounded gradients on $\overline{B_\rho^N(q)}$,
hence there exists a constant
$C_{12}$ such that
\[
 |c_{j,q}(z)-c_{j,q}(z')|\le C_{12} d_N(z,z'),
 \quad  \forall z,\, z'\in\overline{B_\rho^N(q)}.
\]
Possibly choosing $\rho_0$ even smaller ensures the existence of $C_{13}$ uniform in $q\in N$ and $\rho<\rho_0$ so that
\[
 |z-z'|\le d_N(z,z')\le C_{13}|z-z'|,
 \quad \forall z,\, z'\in\overline{B_\rho^N(q)}.
\]

\begin{lemma}[Oscillation-weighted Caccioppoli estimate]\label{lem:cacc}
Fix a point $q\in N$, $\rho<\rho_0$ and suppose $u(\overline{A(a,b)})\subset\overline{B_\rho^N(q)}$ for a solution $u$ of \eqref{eq.ELsystemrescaled} defined on a neighbourhood of $\bar{B_b}$. Define for every radius $s\in[a,b]$ the spherical average $[c_{j,q}](s):=[c_{j,q}]_{\partial B_s}$.
Then for every radial cutoff function $\eta\in C_c^1((a,b))$, and a constant $C_{14}=C_{14}(n,N,P_0)$
\begin{equation}\label{eq:cacc}
 \int_A\eta^2 \mathfrak{e}
 \le C_{14}\int_A|\eta'(|x|)|^2 w \sum_{j=1}^\ell |c_{j,q}(u)-[c_{j,q}](|x|)|^2.
\end{equation}
\end{lemma}
\begin{proof}
Let us test the conservation laws $\Div J_j=0$ with $\eta^2 c_{j,q}(u)$ and sum over $j$, using
Lemma~\ref{lem:cancel} to obtain
\begin{align*}
&\int_A\eta^2 w\sum_\alpha\Hess_N F_q(\partial_\alpha u,\partial_\alpha u)
=\int_A\eta^2\sum_jJ_j\cdot\nabla(c_{j,q}(u))=\int_{\partial A} \eta^2\sum_j J_j\cdot c_{j,q}(u) \nu \\
&-2\int_a^b\eta\eta'\sum_j
       \int_{\partial B_s}c_{j,q}(u)J_j\cdot\nu\dd S\dd s=-2\int_a^b\eta\eta'\sum_j
       \int_{\partial B_s}c_{j,q}(u)J_j\cdot\nu\dd S\dd s.
\end{align*}
For each sphere considered in the formula above, we can subtract the constant spherical average $[c_{j,q}](s)=[c_{j,q}]_{\partial B_s}$ from $c_{j,q}(u)$ due to the flux identity, obtaining for each $s \in [a,b]$,
\begin{align*}
 \int_{\partial B_s}c_{j,q}(u)J_j\cdot\nu
 &=\int_{\partial B_s}[c_{j,q}(u)-[c_{j,q}](s) \ ]J_j\cdot\nu.
\end{align*}
Moreover, from Lemma~\ref{lem:cancel} we know
\[
 |J_j\cdot\nu|
 =w|\langle\partial_s u,X_j(u)\rangle|
 \le w\|X_j\|_{L^\infty(N)}|\partial_s u| \le C w |\nabla u|.
\]
Consequently
\begin{align*}
 c\int_A\eta^2 w|\nabla u|^2 &\le -2\int_a^b\eta\eta'\sum_j
       \int_{\partial B_s} [c_{j,q}(u)-[c_{j,q}](s) \ ] J_j\cdot\nu\dd S\dd s.
 \\
 &\le C\int_A|\eta\eta' w|\partial_s u| \Big( \sum_j |c_{j,q}(u)-[c_{j,q}](s) |^2 \Big)^{1/2}
 \\
 &\le\tfrac{c}{2} \int_A \eta^2 w|\nabla u|^2+C'\int_a^b |\eta'|^2 \sum_j \int_{\partial B_s} |c_{j,q}(u)-[c_{j,q}](s)|^2 w \dd S\dd s.
\end{align*}
Absorbing the first term, and recalling the definition of $\mathfrak{e}$, we conclude the proof of \eqref{eq:cacc}. The cutoffs may be taken Lipschitz with zero trace by standard approximation.
\end{proof}

\begin{lemma}\label{lem:morrey}
Fix a point $q\in N$, $\rho<\rho_0$, and assume $u(\overline{A(a,b)})\subset\overline{B_\rho^N(q)}$, for a solution $u$ of \eqref{eq.ELsystemrescaled} defined on a neighbourhood of $\bar{B}_b$, we have for all $s \in [a,b]$ and all $j$
\begin{equation}\label{eq:morreyweight}
\int_{\partial B_s}w |c_{j,q}(u)-[c_{j,q}](|x|)|^2 \dd S
 \le C_{15} s^2\int_{\partial B_s}\mathfrak{e}\dd S,
\end{equation}
where $C_{15}=C_{15}(n,N,P_0)$ is independent of $p,\, \delta,\, \sigma,\, s$.
\end{lemma}
\begin{proof}
For integrability exponents $d=n$ or $d=p$, Holder's inequality and spherical Poincar\'e's inequality on the $(n-1)$-sphere $\partial B_s$, give
\[
 \int_{\partial B_s} |\nabla u|^{d-2} |c_{j,q}(u)-[c_{j,q}](|x|)|^2 \dd S
 \le \| \nabla u \|^{d-2} _{d,\partial B_s} \|c_{j,q}(u)-[c_{j,q}] \|^{2} _{d,\partial B_s} \le C s^2 \int_{\partial B_s} |\nabla u|^{d}.
\]
We explicitely remark that the constant is independent of $p$ since $d$ does not approach the domain dimension $n-1$.
On the other hand, by spherical Poincar\'e's inequality we also obtain
\[
 \int_{\partial B_s} |c_{j,q}(u)-[c_{j,q}](|x|)|^2 \dd S
 \le C s^2 \int_{\partial B_s} |\nabla u|^{2}.
\]
Multiply the latter by the constant $\sigma^{\frac{p-n}{n} } \delta^{\frac{n-2}{2} }$ or by $\delta^{\frac{p-2}{2} }$, and sum them to arrive, once combined with \eqref{eq.elementary3}, at \eqref{eq:morreyweight}:
\begin{align*}
&\int_{\partial B_s}w |c_{j,q}(u)-[c_{j,q}](|x|)|^2 \dd S \le C \int_{\partial B_s} \Big[\sigma^{\frac{p-n}{n} } \delta^{\frac{n-2}{2} }+\delta^{\frac{p-2}{2} } +\sigma^{\frac{p-n}{n} } |\nabla u|^{n-2}+|\nabla u|^{p-2} \Big]\cdot\\
&\cdot |c_{j,q}(u)-[c_{j,q}](|x|)|^2 \dd S \le C s^2\int_{\partial B_s}w |\nabla u|^{2} \dd S = C s^2\int_{\partial B_s}\mathfrak{e}\dd S. \qedhere
\end{align*}
\end{proof}
Combining Lemmas~\ref{lem:cacc} and \ref{lem:morrey}, after integration in $s$, we obtain the following Caccioppoli inequality.
\begin{lemma}[Caccioppoli estimate for the energy density]\label{lem:full}
Fix a point $q\in N$, $\rho<\rho_0$, and assume $u(\overline{A(a,b)})\subset\overline{B_\rho^N(q)}$ for a solution $u$ of \eqref{eq.ELsystemrescaled} defined on a neighbourhood of $\bar{B}_b$. Then there exists a constant $C_{16}=C_{16}(n,N,P_0)$ such that for every
radial zero-boundary cutoff $\eta$ as in Lemma \ref{lem:cacc}, we have
\begin{equation}\label{eq:full}
 \int_A\eta^2 \mathfrak{e}\le C_{16}\int_A |x|^2|\eta'|^2 \mathfrak{e}.
\end{equation}
\end{lemma}

\subsection{Diameter estimate under small image}
\label{sec:shelldef}
Next we are going to prove the diameter estimate expressed in Theorem \ref{th.homogeneousdiameter} under smallness assumption on the image of the annuli through the map.

Let us consider once again a smooth solution of \eqref{eq.ELsystemrescaled} defined on a neighbourhood of $\overline B_b$ and assume $u(A(a,b))\subset B_\rho^N(q)$ for some $\rho<\rho_0$ fixed in the previous Subsection.

Set for all $j \in \mathbb N$
\begin{equation}\label{eq:shellradii}
 L=\log_2(b/a),\qquad
 a_j=2^j a,\qquad b_j= 2^{-j} b.
\end{equation}
Thus $a_0=a$, $b_0=b$, the radii $a_j$ increase, and the radii $b_j$
decrease. We also define the associated annulus
\begin{equation}\label{eq:Ajexplicit}
 A_j:=A(a_j,b_j)=\{x:a_j<|x|<b_j\}.
\end{equation}
This is nonempty exactly when $2j<L$. Thus the nonempty annuli are $A_0,\ldots,A_K$, where
\begin{equation}\label{eq:Kshell}
 K:=\max\{0,\lceil L/2\rceil-1\}.
\end{equation}
The smallest nonempty annulus is
\begin{equation}\label{eq:middleannulus}
 A_K:=A(a_K,b_K),\quad \text{and}\ \ \ \log_2(b_K/a_K)\in(0,2].
\end{equation}
For each $j=0,\ldots,K-1$, the difference set between two consecutive annuli $A_j$ and $A_{j+1}$ can be naturally decomposed into the union of two further annuli:
\begin{align}
 E_j^-&=A(a_j,a_{j+1})
       =\{x:2^j a<|x|< 2^{j+1} a\},\label{eq:innershell}\\
 E_j^+&=A(b_{j+1},b_j)
       =\{x:2^{-(j+1)}b<|x|<2^{-j} b\}.\label{eq:outershell}
\end{align}
Notice that for all $j=0,...,K-1$, the two annuli just defined are disjoint, they both lie in $A_j$, and
\begin{equation}\label{eq:onepartition}
 A_j=E_j^-\ \dot\cup\ A_{j+1}\ \dot\cup\ E_j^+
 \quad\text{up to their boundary spheres}.
\end{equation}
Iterating this relation gives the full partition
\begin{equation}\label{eq:fullpartition}
 A(a,b)=
 \left(\mathop{\dot\bigcup}_{j=0}^{K-1}E_j^-\right)
 \dot\cup A_K\dot\cup
 \left(\mathop{\dot\bigcup}_{j=0}^{K-1}E_j^+\right)
 \quad\text{up to boundary spheres}.
\end{equation}
Since boundary spheres
have $n$-dimensional Lebesgue measure zero, they do not contribute to
any of integrals we will consider below. We denote
\begin{equation}\label{eq:Mjexplicit}
 M_j:=\int_{A_j}\mathfrak{e}(x)\dd x
 =\int_{a_j}^{b_j}\int_{\partial B_r}\mathfrak{e}\dd S\dd r,
 \qquad M_0=M.
\end{equation}
For $0\le j<K$ the identity \eqref{eq:onepartition} gives
\begin{equation}\label{eq:energypartition}
 M_j-M_{j+1}
 =\int_{a_j}^{a_{j+1}}\int_{\partial B_r}\mathfrak{e}\dd S\dd r
  +\int_{b_{j+1}}^{b_j}\int_{\partial B_r}\mathfrak{e}\dd S\dd r.
\end{equation}
Let us now choose a radial Lipschitz cutoff function on $A_j$ defined as
\begin{equation}\label{eq:etajshell}
 \eta_j(r)=\eta_j(|x|)=
 \begin{cases}
 \log_2(r/a_j),&a_j\le r< a_{j+1},\\
 1,&a_{j+1}\le r\le b_{j+1},\\
 \log_2(b_j/r),&b_{j+1}< r\le b_j.
 \end{cases}
\end{equation}
Clearly, we have $r^2|\eta_j'|^2=(\log(2))^{-2}$ on $E_j^-\cup E_j^+$ and $\eta_j'=0$ on $A_{j+1}$.

Apply \eqref{eq:full} on $A_j$ with chosen cutoff $\eta_j$ to obtain, since $\eta_j=1$ on $A_{j+1}$, that
\begin{align}
 M_{j+1}
 &\le\int_{a_j}^{b_j}\eta_j(r)^2  \int_{\partial B_r}\mathfrak{e}\dd S\dd r \le C\int_{a_j}^{b_j}r^2|\eta_j'(r)|^2 \int_{\partial B_r}\mathfrak{e}\dd S\dd r\notag\\
 &=C\left( \int_{a_j}^{a_{j+1}}\int_{\partial B_r}\mathfrak{e}\dd S\dd r +\int_{b_{j+1}}^{b_j}\int_{\partial B_r}\mathfrak{e}\dd S\dd r\right)=:C_*(M_j-M_{j+1}).\label{eq:explicititeration}
\end{align}
Rearranging we get
\[
 M_{j+1}\le\theta M_j,
 \quad \text{where } \ \theta:=\tfrac{C_*}{1+C_*}\in(0,1),
\]
The constant $\theta$ does not depend on $K$, $a$, or $b$. Iterating
\begin{equation}\label{eq:decay}
M_j\le\theta^jM\qquad(0\le j\le K).
\end{equation}

In the next Proposition we show how to pass from dyadic annuli to the whole annulus $A(a,b)$, still assuming small image.
\begin{proposition}[Small-image estimate]\label{prop:small}
In the situation described above, there exists a constant $C_{17}=C_{17}(n,N,P_0)$ such that, if $u(\overline{A(a,b)})\subset\overline{B_\rho^N(q)}$, then
\begin{equation}
\diam_N u(A(a,b))\le C_{17}\Phi(\|\nabla u\|_{\mathfrak{B}(A(a,b))},b^{p-n} E_{p,\delta}^{(\sigma)}(u;A(a,b))).
\end{equation}

\end{proposition}
\begin{proof}
Considering $N$ embedded isometrically in $\R^L$, we can define
\[
 m(r):=\frac1{|\Sph^{n-1}|}\int_{\Sph^{n-1}}u(r\omega)\dd\omega.
\]
This mean may not lie in $N$. Differentiating the definition of the mean $m(r)$, we get
\[
 m'(r)=\frac1{|\Sph^{n-1}|}\int_{\Sph^{n-1}}\partial_r u(r\omega)\dd\omega,
\]
and hence using H\"older 's inequality
\[
 |m'(r)|\le
 \left(\frac1{|\Sph^{n-1}|}\int_{\Sph^{n-1}}
|\partial_r u(r\omega)|^p \dd\omega\right)^{1/p}\le|\Sph^{n-1}|^{-1/p}r^{-(n-1)/p}
       \left(\int_{\partial B_r}|\nabla u|^p\dd S\right)^{1/p}.
\]
Suppose first $p>n$. Integrating in $r$ from $s$ to $t$ and using once more H\"older's inequality yields
\begin{equation}\label{eq:mean}
 \int_s^t|m'(r)|\dd r
 \le C\left(\int_{A(s,t)}|\nabla u|^p\right)^{1/p}\left(\tfrac{p-1}{p-n} t^{\frac{p-n}{p-1} }- \tfrac{p-1}{p-n} s^{\frac{p-n}{p-1} } \right)^{(p-1)/p}.
\end{equation}

Let us set $\gamma:=\|\nabla u\|_{\mathfrak{B}(A(a,b))}$, so that we know
\[
|\nabla u(r\omega)|\le\frac\gamma r
 \quad \forall a\le r\le b,\ \omega\in\Sph^{n-1}.
\]
Therefore, for every $j=0,\ldots,K-1$, we get
\begin{align}
 \int_{E_j^-}|\nabla u|^p\dd x
&=\int_{a_j}^{a_{j+1}}r^{n-1} \int_{\Sph^{n-1}}|\nabla u(r\omega)|^p\dd\omega\dd r\notag\le\omega_{n-1}\gamma^p\int_{a_j}^{a_{j+1}}r^{n-1}r^{-p}\dd r\\
 &=\omega_{n-1}\gamma^p (2^j a)^{n-p} (1-2^{(n-p)}) (p-n)^{-1}
 \le \tfrac{1-2^{(n-p)} }{p-n} \omega_{n-1}\gamma^p (2^j a)^{n-p}.\label{eq:Qminus}
\end{align}
Similarly, we obtain
\begin{align}
\int_{E_j^+}|\nabla u|^p\dd x
 &\le\omega_{n-1}\gamma^p\int_{b_{j+1}}^{b_j}r^{n-1-p}\dd r
 \le \tfrac{2^{p-n}-1 }{p-n} \omega_{n-1}\gamma^p (2^{-j} b)^{n-p}.\label{eq:Qplus}
\end{align}
Moreover, since $|\nabla u|^p\le \mathfrak{e}$ and
$E_j^\pm\subset A_j$, we must have
\begin{align}
\int_{E_j^\pm}|\nabla u|^p \dd x \le \int_{E_j^\pm}\mathfrak{e}\dd x&\le\int_{A_j}\mathfrak{e}\dd x
=M_j\le\theta^j M.\label{eq:Qdecay}
\end{align}
Combining these inequalities we deduce:
\begin{equation}\label{eq:Qminimum}
\int_{E_j^-}|\nabla u|^p\dd x\le C \min\{  \tfrac{1-2^{(n-p)} }{p-n} \gamma^p (2^j a)^{n-p},\theta^j M\},
\end{equation} 
and similarly for the integral over $E_j^+$.
Notice that
\[
\lim_{p\rightarrow n} \tfrac{p-1}{p-n} (2^{\frac{p-n}{p-1} }-1) =\log(2), \quad \lim_{p\rightarrow n} \tfrac{1-2^{(n-p)} }{p-n}=\log(2),
\]
so these quantities remain uniformly bounded for $p$ close enough to $n$. Combining \eqref{eq:mean} with choices $(s,t)=(a_j,a_{j+1})$ and $(s,t)=(b_{j+1},b_j)$, together with \eqref{eq:Qminimum} and $a_j \le b_j \le b$,  gives
\begin{align}
\int_{a_j}^{a_{j+1}}|m'(r)|\dd r &\le C (\int_{E_j^-}|\nabla u|^p\dd x)^{1/p} (2^j a)^{\frac{p-n}{p} }  \left( \tfrac{p-1}{p-n} (2^{\frac{p-n}{p-1} }-1) \right)^{(p-1)/p}
    \notag  \\
&\le C_n\min\{\gamma \Big( \tfrac{1-2^{(n-p)} }{p-n}\Big)^{1/p},(2^j a)^{\frac{p-n}{p} } \theta^{j/p}M^{1/p}\}   \left( \tfrac{p-1}{p-n} (2^{\frac{p-n}{p-1} }-1) \right)^{(p-1)/p} \notag \\
&\le C_n\min\{\gamma,\theta^{j/p} b^{\frac{p-n}{p} } M^{1/p}\},\notag\\
 \int^{b_j}_{b_{j+1}}|m'(r)|\dd r&\le C_n\min\{\gamma,\theta^{j/p} b^{\frac{p-n}{p} } M^{1/p}\}.\label{eq:Dexplicit}
\end{align}
Consider now the middle annulus $A(a_K,b_K)$ and recall that $\log_2(b_K/a_K)\in(0,2]$. 
Similarly to what we did above, we can estimate the energy on this annulus in two ways
\begin{align}
 \int_{A_K}|\nabla u|^p\dd x
 &\le\omega_{n-1}\gamma^p\int_{a_K}^{b_K} r^{n-1-p}\dd r
   \le 4 \omega_{n-1}\gamma^p \tfrac{1-2^{(n-p)} }{p-n}  a^{n-p},\notag\\
 \int_{A_K}|\nabla u|^p\dd x&\le M_K\le\theta^K M.\label{eq:Qmiddle}
\end{align}
Since $|m'(r)|\le\gamma/r$ and $b_K/a_K\le4$, the variation on the
middle interval is at most $\gamma\log 4$. For the other bound, use
\eqref{eq:mean} and \eqref{eq:Qmiddle} with
$\int_{a_K}^{b_K} r^{(p-n)/(p-1)}\,\dd r/r
 \le b^{(p-n)/(p-1)}\log 4$. This gives
\[
 \int_{a_K}^{b_K}|m'(r)|\,\dd r
 \le C_n\min\{\gamma,\theta^{K/p}b^{(p-n)/p}M^{1/p}\}.
\]
In the case $p=n$, inequality \eqref{eq:mean} becomes
\begin{equation}\label{eq:mean2}
 \int_s^t|m'(r)|\dd r
 \le C\left(\int_{A(s,t)}|\nabla u|^n\right)^{1/n}\big(\log(t/s)\big)^{(n-1)/n}.
\end{equation}
Similarly, the following inequality substitutes \eqref{eq:Qminus}:
\begin{align*}
 \int_{E_j^-}|\nabla u|^n\dd x \le  \omega_{n-1}\gamma^p \log\left( \tfrac{a_{j+1}}{a_{j} } \right)=\log(2)\omega_{n-1}\gamma^p.\label{eq:Qminus2}
\end{align*}
Combining these inequalities we get
\[
\int_{a_j}^{a_{j+1}}|m'(r)|\dd r\le C_n\min\{\gamma,\theta^{j/n} M^{1/n}\}, \quad \int^{b_j}_{b_{j+1}}|m'(r)|\dd r \le C_n\min\{\gamma,\theta^{j/n} M^{1/n}\}.
\]
On the middle annulus, we also obtain the bound
\begin{align*}
\int_{a_K}^{b_K}|m'(r)|\dd r
 &\le\omega_{n-1}^{-1/n}\Big(\int_{A_K}|\nabla u|^p\dd x \Big)^{1/n}   \bigl(\log(b_K/a_K)\bigr)^{(n-1)/n} \\
 &\le C_n\min\{\gamma,\theta^{K/n} M^{1/n}\}.
\end{align*}
The final part of the proof works for all $p \in [n,P_0]$. Summing over all dyadic annuli implies the inequality
\begin{equation}\label{eq:Dpartition}
\begin{aligned}
 \int_a^b|m'(r)|\dd r
 &=\sum_{j=0}^{K-1}\int_{a_j}^{a_{j+1}}|m'(r)|\dd r
   +\int_{a_K}^{b_K}|m'(r)|\dd r
   +\sum_{j=0}^{K-1}\int_{b_{j+1}}^{b_j}|m'(r)|\dd r\notag\\
 &\le 2C_n\sum_{j=0}^{K-1}
             \min\{\gamma,\theta^{j/p} b^{\frac{p-n}{p} } M^{1/p}\}
       +2C_n\min\{\gamma,\theta^{K/p} b^{\frac{p-n}{p} } M^{1/p}\}\\
&\le2C_n\sum_{j=0}^{\infty}
             \min\{\gamma,\theta^{j/p} b^{\frac{p-n}{p} } M^{1/p}\} \\
             &\le C\gamma\bigl[1+\log_+( b^{\frac{p-n}{p} } M^{1/p}/\gamma)\bigr]
 =C\Phi(\gamma,b^{p-n} M).
\end{aligned}
\end{equation}
In the last step we used Lemma \ref{lem:series} with $\lambda=\theta^{1/p}\le \theta^{1/P_0}<1$ and $A= b^{\frac{p-n}{p} } M^{1/p}$. Let us explicitly remark that the number $K$, and therefore the modulus $\log(b/a)$, no longer
appears in the estimate.

\medskip
Recall that for any $r$ and $\omega \in S^{n-1}$,
\[
 |u(r\omega)-m(r)|
 \le\frac{1}{|\Sph^{n-1}|}\int_{\Sph^{n-1}}|u(r\omega)-u(r\omega')|\dd\omega'
 \le\sigma_N(r)\le\pi\gamma.
\]
Finally, given two points $x=r\omega$ and $y=s\omega'$ in the annulus, we can estimate
\begin{align*}
 \tfrac{1}{C_{13} } d_N(u(x),u(y)) &\le |u(x)-u(y)|
 \le|u(x)-m(r)|+|m(r)-m(s)|+|m(s)-u(y)|\\
 &\le\pi\gamma+\int_{\min\{r,s\}}^{\max\{r,s\}}|m'(t)|\dd t
   +\pi\gamma\le 2\pi\gamma+C\Phi(\gamma,b^{p-n} M)    \\
   &\le C\Phi(\gamma,b^{p-n} M)\le C\Phi(\|\nabla u\|_{\mathfrak{B}(A(a,b))},b^{p-n} E_{p,\delta}^{(\sigma)}(u;A(a,b))),
\end{align*}
concluding the proof.
\end{proof}

We are now ready to prove Theorem \ref{th.homogeneousdiameter}, mimicking the first exit radius argument already used in the proof of Theorem \ref{th.sphericaldiameter}. 
\begin{proof}[Proof of Theorem~\ref{th.homogeneousdiameter} - for general $\sigma$]
In order to show \eqref{eq.rescaleddiameterhomogeneous}, let us set $\gamma:=\|\nabla u\|_{\mathfrak{B}(A(a,b))}$. The case $\gamma=0$ is immediate as the map is constant, so we can assume $\gamma>0$ without loss of generality. Fix $\rho=\rho_0/2$. Applying  Proposition \ref{prop:small} and Lemma \ref{lem:comparison} to smaller annuli of the form $A(s,b)$, for $s \in [a,b)$, we know that whenever $u(A(s,b))$ is contained in a target ball of radius $\rho$, we can also estimate
\[
\operatorname{diam}_N u(A(s,b))\le C_{17} \Phi\big(\gamma_{A(s,b)},b^{p-n}E^{(\sigma)}_{p,\delta}(u;A(s,b))\big)\le C_{17}  \Phi\big(\gamma,b^{p-n}E^{(\sigma)}_{p,\delta}(u;A(a,b))\big).
\]
In the last step we used the containment $A(s,b) \subseteq A(a,b)$, and the monotonicity of $\Phi$.
Set $C:=\max\{\pi,C_{17} \}$. Consider the two complementary cases: if
\[
C \Phi\big(\gamma,b^{p-n}E^{(\sigma)}_{p,\delta}(u;A(a,b))\big)\ge\rho,
\]
then the desired estimate follows immediately from the bound
\[
\operatorname{diam}_N u(A)\le\operatorname{diam}_N(N)
\le \tfrac{C\operatorname{diam} N}{\rho} \,\Phi\big(\gamma,b^{p-n}E^{(\sigma)}_{p,\delta}(u;A(a,b))\big),
\]
which leads to the choice  $C_0=\max\{C_{17},C\operatorname{diam}(N)/\rho\}$.
\smallskip

Otherwise, we know
\[
C \Phi\big(\gamma,b^{p-n}E^{(\sigma)}_{p,\delta}(u;A(a,b))\big)<\rho.
\]
Fix a point $q\in u(\partial B_b)$ and consider the continuous function for $a\le s\le b$
\[
d_q(s):=\max_{\omega\in\Sph^{n-1}}d_N\big(u(s\omega),q\big).
\]
By \eqref{eq:gammaosc}, we see that $ d_q(b) \le\pi \gamma\le C \Phi\big(\gamma,b^{p-n}E^{(\sigma)}_{p,\delta}(u;A(a,b))\big)< \rho$. Suppose that $u(A(a,b))$ is not fully contained in the ball $B_{\rho}^N(q)$. By continuity of $d_q$, there exists a biggest radius $s_*<b$ at which $ d_q(s_*)=\rho$. In particular, this means that $u(A(s_*,b))\subset B_{\rho}^N(q)$, and we can apply the small image estimate from Proposition \ref{prop:small} to deduce 
\[
\operatorname{diam}_N u(A(s_*,b))\le C_{17}  \Phi\big(\gamma,b^{p-n}E^{(\sigma)}_{p,\delta}(u;A(a,b))\big)<\rho.
\]
By continuity, the same diameter estimate holds for the image of the closed annulus $\overline{A(s_*,b)
}$. This image, however, contains both $q$ from the image of the outer sphere $\partial B_b$, and a point at distance exactly $\rho$ from $q$, in the image of the inner sphere $\partial B_{s_*}$, hence cannot have diameter strictly smaller than $ \rho$. Therefore, we must have the containment $u(A(a,b))\subset B_{\rho}^N(q)$ and we conclude applying again Proposition \ref{prop:small} to the full annulus $A(a,b)$.
\end{proof}
As a Corollary we obtain the no-neck property along a sequence of solutions to \eqref{eq.ELsystemrescaled} assuming infinitesimal bubbling gradients. 
\begin{corollary}[No-neck for compact homogeneous targets]\label{cor:hom}
Consider sequences of radii  $0<a_k<b_k$, and a sequence $(u_k)$ of smooth solutions to \eqref{eq.ELsystemrescaled} with values in a homogeneous target $(N,h)$, with parameters $n\le p_k\le P_0$, $\delta_k,\, \sigma_k \in [0,1]$, and each defined on a neighbourhood of the corresponding closed ball $\bar{B}_{b_k}$. If
\[
 B_0:=\max\{ \sup_k b_k,\,1\} <\infty, \quad  E_0:=\sup_k E_{p_k,\delta_k}^{(\sigma_k)}(u_k;A(a_k,b_k))<\infty,\quad
\|\nabla u_k\|_{\mathfrak{B}(A(a_k,b_k))}\longrightarrow 0,
\]
then $\diam_N u_k(A(a_k,b_k))\to0$.
\end{corollary}
\begin{proof}
From \eqref{eq.rescaleddiameterhomogeneous} and the monotonicity properties of $\Phi$ we deduce
\begin{align*}
 \diam_N u_k(A(a_k,b_k))
 &\le C_0 \Phi_{p_k}\big(\|\nabla u_k\|_{\mathfrak{B}(A(a_k,b_k))},b_k^{p_k-n}E^{(\sigma_k)}_{p_k,\delta_k}(u_k;A(a_k,b_k))\big) \\
 &\le C_0 \Phi_{p_k}\big(\|\nabla u_k\|_{\mathfrak{B}(A(a_k,b_k))},B_0^{ P_0  -n}E_0\big)
 \longrightarrow0.\qedhere
\end{align*}
\end{proof}

\section{Bubbling with vanishing gradients}
\label{sec:bubbling}
In this Section, we are going to formalize the bubble extraction along a sequence of solutions by picking points with high norm of the gradients, and renormalizing to unit gradient, rather than through the use of maximal concentration functions as done in \cite{DML}. Throughout this Section, 
we consider arbitrary closed Riemannian domains $(M,g)$ and targets $(N,h)$, and regular solutions
$u_k:M\rightarrow N$ of \eqref{eq.ELsystem}, with $p_k\ge n$,
$0\le\delta_k\le1$, $(p_k,\delta_k)\rightarrow(n,0)$, and verifying the uniform $n$-energy bound
\begin{equation}\label{eq:global-bound-direct}
 D_n(u_k;M)\le\Lambda.
\end{equation}
We may assume $p_k<n+1$ and, for $n\ge3$, $p_k<P_0$ as in
Theorem~\ref{th.epsilon}. In order to simplify the notation, when passing
to a convergent subsequence in some H\"older space by Arzel\'a-Ascoli's theorem, we are not going to relabel neither the subsequence nor the decreased H\"older exponent. We remark that no entropy condition is assumed at this stage.

\subsection{Bubbling set up}\label{sub:bubblingsetup}
\noindent
For $n\ge3$, under \eqref{eq.smallnenergy}, estimate \eqref{eq.c1alpha} also holds for the  regular solutions considered here
when $p=n$ or $\delta=0$, with $0<\sigma\le1$. Indeed, the estimates of
Lemmas~\ref{lemma.correction} and~\ref{lemma.higherintegrability} still apply.
The  $C^1$-regularity implies that $\|\nabla v\|_{p+\nu}$ is finite in
\eqref{eq.hodgeestimate}, and \eqref{eq.exponents} holds also at $p=n$.
Thus \eqref{eq.holder} gives balls of fixed uniformly rescaled radius on which
$u$ takes values in $B_\rho^N(q)$ for any fixed small $\rho$.

On such a ball, consider a competitor $v$ valued in $N$ with the same trace as $u$, and put $z:=v-u$. Testing
\eqref{eq.ELsystemrescaled} with $|z|^2(u-q)$ and  carrying on routine calculations, we obtain
\[
 \int w_{p,\delta}^{(\sigma)} |\nabla u|^2 |z|^2\le C\rho^2\int w_{p,\delta}^{(\sigma)} |\nabla z|^2.
\]
The Taylor remainder of $Z\mapsto f_{p,\delta}^{(\sigma)}(|Z|^2)$ at $\nabla u$
is bounded below by $c(w_{p,\delta}^{(\sigma)}|\nabla z|^2+|\nabla z|^p)$ for the increment $\nabla z$.
Indeed, the convexity in $|Z|^2$ ensures the quadratic bound,  and for the other term we integrate the
Hessian bound $D^2_Z f_{p,\delta}^{(\sigma)}(|Z|^2)\ge |Z|^{p-2} Id$ along the segment.
By the equation and $|z^\perp_{u}|\le C|z|^2$, the linear term is bounded
in absolute value by $C\int w_{p,\delta}^{(\sigma)}|\nabla u|^2|z|^2$. Hence for small $\rho$,
$E_{p,\delta}^{(\sigma)}(v)-E_{p,\delta}^{(\sigma)}(u)\ge c\int|\nabla z|^p$.

Take minimizers $v_j$ with trace $u$ for $E_j=E_{p_j,\delta_j}^{(\sigma)}$,
where $n<p_j<P_0$, $0<\delta_j\le1$ and $(p_j,\delta_j)\searrow(p,\delta)$.
Then
\[
 E_{p,\delta}^{(\sigma)}(v_j)\le E_j(v_j)+o(1)\le E_j(u)+o(1)\longrightarrow E_{p,\delta}^{(\sigma)}(u).
\]
Indeed, the energy densities converge uniformly for small gradients $|Z|\le1$ and their radial
derivatives are ordered for $|Z|\ge1$. Thus $v_j\to u$ strongly in $W^{1,p}$.
Therefore, the minimizers satisfy the same strict
smallness condition on this ball for large $j$. Applying Theorem~\ref{th.epsilon}
and passing to the limit we get the estimate on smaller balls. A covering gives
\eqref{eq.c1alpha}, with a uniform constant.

For $n=2$ we recall the direct argument of Sacks-Uhlenbeck \cite{sac}. After rescaling, the base
of the power in the energy is $\sigma+\delta+|\nabla u|^2$.
For $p>2$ and $\sigma>0$ the regular solutions are smooth by local
elliptic regularity. At $p=2$ the equation is the harmonic map
equation. Dividing the equation by the weight we get, in normal coordinates, and or a suitable constant $C$
\[
 |\Delta_g u|\le C|\nabla u|^2+C(p-2)|\nabla^2 u|.
\]
If $|\nabla u|\le2$ on the unit ball, we can apply the interior $W^{2,4}$-estimate
to a cutoff times $u$ to bound the $C^{1,1/2}$-norm of $u$ on the concentric ball of half radius uniformly: indeed, the term with two derivatives of $u$ is absorbed for $p-2$ small, and the cutoff errors are bounded.
If $\max_{B_1}(1-|x|)|\nabla u(x)|\ge2$, we rescale about a point realizing this maximum by the reciprocal of the gradient there. The new gradient
is $1$ at the origin and at most $2$ on the unit ball. From the preceding
estimate, we obtain a fixed positive lower bound for $D_2$, a contradiction
for small energy. Dilating even further, we deduce the required bound
on the H\"older semi-norm. The argument is uniform in the rescaled
parameters and in the local metrics used below.

\subsection{Energy estimates on geodesic balls}
In order to keep the notation short, we suppress $k$ and the subscripts $\cdot_{p,\delta}$ in this subsection. Moreover, let us denote $E(r):=E(u;B_r)$ the energy of a ball, as a function of the radius, while its center remains fixed. All the balls below have radius less than a domain threshold $r_*(M,g)\le1$.

\begin{lemma}[Pohozaev type identity]\label{lem:dilation}
Let $\nabla_T u$ denote the tangential gradient of the solution $u$ on a geodesic sphere. Then
\begin{equation}\label{eq:radial-balance}
 (p-1)r \tfrac{d E(r)}{dr} -(p-n) E(r)
 =r\int_{\partial B_r}w|\nabla_Tu|^2\dd S_g+H(r)-r\tfrac{d H}{dr}(r)
     +\mathcal{O}\big(r^2 E(r)\big),
\end{equation}
where $H(r):=\int_{B_r}(\mathfrak e-p f)\dd\mu_g$ satisfies
\begin{equation}\label{eq.Hbound}
 |H(r)|+\int_0^r|\tfrac{d H}{ds}(s)|\dd s\le Cr.
\end{equation}
The constants are independent of the parameters $p, \, \delta$.
\end{lemma}
\begin{proof}
Combining the inequality \eqref{eq.elementary4} with the triangular inequality and $p<n+1$, we obtain for $t=|\nabla u|$, via the mean value theorem
\[
|pf-\mathfrak e|\le |pf-t^p|+|\mathfrak e-t^p|
 \le C(1+t^{p-2})\le C(1+t^{n-1}).
\]
Together with H\"older's inequality, coarea formula and \eqref{eq:global-bound-direct} we deduce \eqref{eq.Hbound}.

Since the solution $u$ is regular, it is classical to see that the tensor
$T:=f\, g-w\, u^*h$ satisfies a conservation law: for any smooth, compactly supported vector field $X$, we have
\[
 \int\langle T,\nabla X\rangle\dd\mu_g=0.
\]
To see this, let $\Phi_t$ be the flow generated by $X$.
By convexity of the functional, the energy difference between
$u\circ\Phi_t$ and $u$ can be estimated as follows
\[
E(u\circ\Phi_t)-E(u)\ge \int\langle w A_u(\nabla u,\nabla u),u\circ\Phi_t-u\rangle\dd\mu_g=\int\langle w A_u(\nabla u,\nabla u),t d u(X)+\mathfrak{o}(t)\rangle\dd\mu_g=\mathfrak{o}(t).
\]
In the last step we used the orthogonality between $du(X)$ and $A_u$. 
Dividing by $t$ and taking the limit from both sides we obtain the claimed stationarity.

Take $X=\eta_\epsilon r\partial_r$, where $\eta_\epsilon$ is a family of radial cutoff functions approaching the indicator
of $B_r$, for instance, let us take $\eta_\epsilon=1$ on $B_r$, and going linearly to $0$ on the annulus $A(r,r+\epsilon)$. Stationarity implies
\begin{align*}
     \int_{B_r } \langle T,\nabla (r \partial_r)\rangle\dd\mu_g & \leftarrow \int_{B_{r+\epsilon} } \eta_\epsilon(|x|) \langle T,\nabla (r \partial_r)\rangle\dd\mu_g=-\int_{B_{r+\epsilon} } \eta_\epsilon'(|x|) T(\partial_r,r \partial_r)\dd\mu_g\\
 &=\tfrac{1}{\epsilon} \int_r^{r+\epsilon} s \int_{\partial B_s} (f-w |\partial_s u|^2) \dd S_g \ \dd s \rightarrow r \int_{\partial B_r} (f-w |\partial_r u|^2) \dd S_g .
\end{align*}
In order to explicit the limit on the left hand side above, we notice that in polar coordinates around the center of the ball we have $\nabla(r\partial_r)=\mathrm{Id}+\mathcal{O}(r^2)$ and
$|T|\le C (f+\mathfrak{e} )\le C f$ from Lemma \ref{lem:comparison}, so we deduce
\[
\int_{B_r } \langle T,\nabla (r \partial_r)\rangle\dd\mu_g=\int_{B_r } \langle f\, \mathrm{Id}-w\, u^*h,\mathrm{Id}+\mathcal{O}(r^2)\rangle\dd\mu_g=\int_{B_r}(nf -\mathfrak e)\dd\mu_g+\mathcal{O}\big(r^2 E(r)\big),
\]
which combined with the above identity gives
\begin{equation}\label{eq:stress5}
 r\int_{\partial B_r}(w|\partial_r u|^2-f)\dd S_g
 =\int_{B_r}(\mathfrak e-nf)\dd\mu_g+\mathcal{O}\big(r^2 E(r)\big).
\end{equation}
From this identity, we get
\eqref{eq:radial-balance} by splitting $\mathfrak e$ into its radial and tangential parts and using the coarea formula:
\begin{align*}
 &\int_{B_r}(\mathfrak e-p f+(p-n)f)\dd\mu_g+\mathcal{O}\big(r^2 E(r)\big) =r\int_{\partial B_r}(w|\partial_r u|^2-f)\dd S_g
=r\int_{\partial B_r}(\mathfrak{e}-w|\nabla_T u|^2-f)\dd S_g\\
&=r\int_{\partial B_r}(\mathfrak{e}-p f -w|\nabla_T u|^2+(p-1) f)\dd S_g =r(p-1) \tfrac{d}{dr} E(r) +r\tfrac{d}{dr} H(r) -r\int_{\partial B_r}w|\nabla_T u|^2\dd S_g\\
&\iff (p-1)r \tfrac{d E(r)}{dr} -(p-n) E(r)
 =r\int_{\partial B_r}w|\nabla_Tu|^2\dd S_g+H(r)-r\tfrac{d H}{dr}(r)
     +\mathcal{O}\big(r^2 E(r)\big).\qedhere
\end{align*}
\end{proof}

\begin{proposition}\label{prop:auto-energy}
Under the assumptions of this section, for all sufficiently large $k$,
we have
\begin{equation}\label{eq:auto-energy}
 (1+\|\nabla u_k\|_\infty)^{p_k-n}
       + E_{p_k,\delta_k}(u_k;M)\le C .
\end{equation}
\end{proposition}
\begin{proof}
From \eqref{eq:global-bound-direct} and the elementary bound $|\nabla u|^p\le
(1+Q)^{p-n}|\nabla u|^n$ with $Q:=\max_M|\nabla u|$, it suffices to bound
the first term.
Without loss of generality we may suppose $p>n$ (which can be considered small by the convergence of the parameters). Otherwise, if $p=n$, the power applied to the uniform norm of the gradient is $0$, so the first summand is $1$. The second summand becomes $E_{n,\delta}$ which can be bounded in terms of $\Lambda$ as follows: by mean value theorem we get the pointwise inequality
\[
|(\delta+s)^{n/2}-\delta^{n/2}|\le\tfrac{n}{2}(\delta+s)^{(n-2)/2}s\le n 2^{(n-2)/2}(1+s^{n/2}),
\]
which, once chosen $s:=|\nabla u|^2$, yields the desired bound on $E_{n,\delta}$ through integration:
\[
E_{n,\delta}(u)\le n 2^{(n-2)/2}(Vol(M)+\Lambda).
\]
Put $\beta:=p-n>0$. If $Q\le4^{3/\beta}$, then $(1+Q)^\beta\le 2^\beta 4^3$. We may therefore assume $Q>4^{3/\beta}$.
In the following, we are going to consider balls centered at a maximum point of the gradient $\nabla u$, with radius $r<r_*(M,g)$. Rescaling by $Q^{-1}$, we obtain a map whose gradient has norm one at the origin and at most one everywhere. On a
fixed sufficiently small ball the estimate of Section~5.1 gives a uniform
H\"older bound for its gradient, since the $n$-energy on a ball
of radius $s$ is at most $C s^n$. Thus the norm of the gradient of the rescaled map cannot drop too fast, and we get $|\nabla u|\ge Q/2$
on $B_{c/Q}$ after rescaling back for a uniform constant $c$. This combined with $p f\ge|\nabla u|^p$ lets us conclude
\[
E(r)\ge \tfrac1p\big(\tfrac Q2\big)^p\operatorname{Vol}_g(B_{c/Q})\ge c_1 Q^{p-n}\quad\text{for }r\ge c Q^{-1}.
\]
Between $4^{-2/\beta}$ and $4^{-1/\beta}$ we can fit $\lfloor 1/\beta\rfloor$ disjoint annuli of the form $A(r/2,2r)$. On one of these annuli the $n$-energy is at most $\Lambda/\lfloor 1/\beta\rfloor\le 2\Lambda\beta$ for $k$ large enough. On its sub-annulus $A(3r/4,3r/2)$, the small energy estimate yields
$|\nabla u|\le C/r$. Since $r\ge 4^{-2/\beta}$ implies $r^{n-p}\le 4^2$, we obtain
{\small \[ 
\int_{A(3r/4,3r/2)}\mathfrak e\dd\mu_g
 \le C\int_{A(3r/4,3r/2)}(1+|\nabla u|^p)\dd\mu_g
 \le C r^n+C r^{n-p} \int_{A(3r/4,3r/2)}|\nabla u|^n \dd\mu_g\le C(r^n+\beta).
\]
}
By coarea formula, we can choose $t\in (3r/4,3r/2)$  with
$t\int_{\partial B_t}\mathfrak e\dd S_g\le C(p-n)$. Equations
\eqref{eq.Hbound} and \eqref{eq:stress5} imply
$(p-n) E(t)\le C(p-n)+Ct+Ct^2E(t)$. Since $t\le2e^{-1/(p-n)}\le p-n$, then $C t^2 =\mathfrak{o}(p-n)\le (p-n)/2$, and hence we can rearrange to get $E(t)\le C$. From what we said above, this gives a bound on $Q^{p-n}$ as required.
\end{proof}

\begin{lemma}[Bound on the angular energy]\label{lem:angular5}
On $A=A(a,b)$ set $\gamma:=\|\nabla u\|_{\mathfrak{B},A}$. Then
\begin{equation}\label{eq:angular5}
 \int_A w|\nabla_T u|^2\dd\mu_g
 \le C\big((\gamma+b^2)E_{p,\delta}(u;A)
       +a \tfrac{d}{d r}E(a)+b  \tfrac{d}{d r}E(b)\big).
\end{equation}
In particular, for $\gamma$ and $b$ sufficiently small,
\begin{equation}\label{eq:ends5}
 E(b)-E(a)\le C\big(a  \tfrac{d}{d r}E(a)+b  \tfrac{d}{d r}E(b)+(p-n)\log(b/a)+b\big).
\end{equation}
\end{lemma}
\begin{proof}
First of all, we consider the case of a Euclidean annulus. Let us denote by $[u](r):=[u]_{\partial B_r}$ the Euclidean spherical average of $u$ on the round sphere $\partial B_r$. By definition of the bubbling gradient norm, we have
$|u-[u]|\le C\gamma$ on $A$. Put $X=\dd u$, $Y=[u]'(r)\otimes\dd r$ and write $w_Z=w(|Z|^2)$, $P(Z)=w_Z Z$. Testing the equation on
$A$ with $u-[u](|x|)$, we obtain
\[
\int_A P(X):(X-Y)\dd x=\int_A w A_u(\nabla u,\nabla u)\cdot (u-[u](|x|))\dd x+\Big[ \int_{\partial B_r} w \partial_r u \cdot (u-[u](|x|)) \dd S_g\Big]_a^b.
\]
We claim that the boundary terms at $r=a,\, b$ can be bounded by
\[
 \int_{\partial B_r}w|\partial_r u||u-[u]|\dd S_g
 \le C r\int_{\partial B_r}\mathfrak e\dd S_g\le Cr\tfrac{d}{dr} E(r).
\]
Indeed, this follows
from H\"older and the spherical Poincar\'e inequality in $L^d$, for each power $d=2,n,p$ appearing in \eqref{eq.elementary3}.

Since $[u]'(r)$ is the spherical average of $\partial_r u$, the integral of $P(Y):(X-Y)$ on each sphere vanishes. Moreover,
\[
 2(P(X)-P(Y)):(X-Y)
 =(w_X+w_Y)|X-Y|^2+(w_X-w_Y)(|X|^2-|Y|^2).
\]
By the monotonicity of $w$ and the fact that $Y$ is radial, we obtain
\[
 \int_A P(X):(X-Y)\dd x
 =\int_A (P(X)-P(Y)):(X-Y)\dd x
 \ge \tfrac12\int_A w_X|\nabla_Tu|^2\dd x.
\]
Finally, the term involving the second fundamental form, can be easily bounded:
\[
|\int_A w A_u(\nabla u,\nabla u)\cdot (u-[u](|x|))|\le C \gamma \int_A \mathfrak{e}.
\]
Combining all these estimates we obtain \eqref{eq:angular5} for Euclidean annuli:
\[
\int_A w(|\nabla u|^2) |\nabla_T u|^2 \le C \gamma E_{p,\delta}(A)+Ca\tfrac{d}{dr} E(a)+Cb\tfrac{d}{dr} E(b).
\]
Let us now turn to the case of an annulus inside a normal neighbourhood in a manifold $(M,g)$. We keep subtracting the round average in the angular variable $\omega$. The boundary estimate follows as before, since $\dd S_g=r^{n-1}(1+\mathcal O(r^2))\dd\omega$ and the spherical Poincar\'e constants are uniform after rescaling. The estimate for the second fundamental form is unchanged. The only error arises when subtracting $P(Y)$. Its pairing with $X-Y$ still has zero integral with respect to $\dd\omega$, so
\[
 \left|\int_A P(Y):(X-Y)\dd\mu_g\right|
 \le C b^2\int_A w_Y|Y|(|X|+|Y|)\dd\mu_g
 \le C b^2 E_{p,\delta}(u;A).
\]
In the last step we used \eqref{eq.elementary3}, Young's inequality and Jensen's inequality for the round average of $\partial_r u$ with exponents $2,n,p$, followed by Lemma~\ref{lem:comparison}. This implies \eqref{eq:angular5}.

Integrating \eqref{eq:radial-balance} multiplied by $r^{-1}$, and using \eqref{eq.Hbound} and
\eqref{eq:auto-energy}, we get
\begin{equation}\label{eq:integrated5}
 \int_a^b |(p-1)r\tfrac{d}{dr}E(r)-(p-n)E(r)|\,\frac{\dd r}r
 \le\int_A w|\nabla_T u|^2\dd\mu_g+C b.
\end{equation}
Combining with \eqref{eq:angular5} we obtain
\begin{align*}
    &(p-1)(E(b)-E(a))\le \int_A w|\nabla_T u|^2\dd\mu_g+C b+ C(p-n) \log\big(\tfrac{b}{a}\big)\\
    \le& C (\gamma +b^2) E_{p,\delta}(A)+Ca\tfrac{d}{dr} E(a)+Cb\tfrac{d}{dr} E(b)+C b+ C(p-n) \log\big(\tfrac{b}{a}\big),
\end{align*}
and for $\gamma$ and $b$ sufficiently small, we can absorb the first term $E_{p,\delta}(A)=E(b)-E(a)$ to the left hand side and conclude the proof of \eqref{eq:ends5}.
\end{proof}

\subsection{Tree construction}
Increasing $\Lambda$ if necessary, we have both energy bounds by
Proposition~\ref{prop:auto-energy}.
For a rescaled solution of the form $v_k(y)=u_k(\exp_{x_k}(\rho_ky))$, $0<\rho_k\le1$,
denoting by $g_k$ the Riemannian metric with coefficients $g(\rho_ky)$ in normal
coordinates, we get
\begin{equation}\label{eq:scaling-exact}
 E^{(\rho_k^n)}_{p_k,\rho_k^2\delta_k}(v_k;\Omega,g_k)
 =\rho_k^{p_k-n}
 E_{p_k,\delta_k}(u_k;\exp_{x_k}(\rho_k\Omega))\le\Lambda,
\end{equation}
and also, using firstly the scaling invariance of the $D_n$-energy, and then elementary inequality \eqref{eq:growth}, the bounds
\begin{equation}\label{eq:n-bound-direct}
 \int_M|\dd u_k|_g^n\dd V_g\le n\Lambda,\qquad
 \int|\dd v_k|_{g_k}^n\dd V_{g_k}\le n\Lambda.
\end{equation}
Under these uniform bounds, the argument in \cite[Section 4.1]{DML}, based on weak compactness of the energy measures, Lemma \ref{lem:bubblegap} and the removability of the singularity theorems from \cite{DF,sac}, gives the following compactness Lemma.
\begin{lemma}
\label{lem:arbitrary-scale} After possibly extracting a subsequence, the maps $u_k$ converge in $C^{1,\alpha}$ on compact subsets of $M \setminus \Sigma_0$, where $\Sigma_0\subset M$ is a finite set of points, to an $n$-harmonic map $u_\infty:M \rightarrow N$ called the \textit{base map}. For any sequence of points $x_k \in M$ and scales $\rho_k \rightarrow 0$, the following holds:
setting $v_k(y)=u_k(\exp_{x_k}(\rho_k y))$, a subsequence of $v_k$ converges in $C^{1,\alpha}$ on compact
subsets of $\R^n\setminus\Sigma_1$ for a finite set $\Sigma_1 \subset\R^n$, to an $n$-harmonic map $\omega:\R^n \rightarrow N$.
This map has finite $D_n$-energy and extends to a regular
$n$-harmonic map defined on $\Sph^n$.
\end{lemma}
We will refer to points belonging in the sets $\Sigma_0$ or $\Sigma_1$ as the \textit{exceptional points}; these are exactly those points where there is no $C^{1,\alpha}$-convergence.
 The maps $\omega$ obtained this way may also be constant in this generality. However, in the next Lemma, we are going to describe a selection procedure in order to obtain non-trivial $\omega$'s, the so-called bubbles.

\begin{lemma}[Bubble selection]\label{lem:point-selection}
Suppose that the gradients of some rescalings $v_k$ are unbounded  on a fixed ball $B(x_0,R)$, and that $B(x_0,2 R)$ is compactly contained in the coordinate domain. Then there exist further rescaling parameters, such that the associated rescaled maps converge (up to subsequences) to a non-constant $C^{1,\alpha}$-regular $n$-harmonic map $\omega:S^n \rightarrow N$. We will call this map a \textit{bubble}.
\end{lemma}
\begin{proof}
In order to simplify the argument, we are going to focus the attention on a Euclidean ball  $B:=B(x_0,R)$. Consider the centered ball of twice the radius  $D:=B(x_0,2 R) \supset B$.
Let $z_k$ maximize on $D$ the function
\[
 y \longmapsto d(y,\partial D)|\nabla v_k(y)|,
\]
and set
\[
Q_k=|\nabla v_k(z_k)|,\qquad
 d_k=d(z_k,\partial D),\qquad \lambda_k=Q_k^{-1}.
 \]
The maximum tends to infinity because by assumption the gradients are
unbounded on the compactly contained ball $B \subset \subset D$. In particular, both $Q_k\to\infty$
and $d_k Q_k\to\infty$. For $|y-z_k|\le d_k/2$, maximality gives
\[
 (d_k/2)|\nabla v_k(y)|\le d(y,\partial D)|\nabla v_k(y)|\le d_k Q_k \ \Longrightarrow \ |\nabla v_k(y)|\le 2 Q_k.
\]
Define rescaled maps $V_k(\xi)=v_k(z_k+\lambda_k\xi)$. They satisfy
\begin{equation}\label{eq:normalized-peak}
 |\nabla V_k(0)|=1,\qquad |\nabla V_k|\le 2
 \quad\hbox{on }B_{d_k Q_k/2}(0),\qquad d_k Q_k/2\to\infty.
\end{equation}
They are still solutions to a system analogous to \eqref{eq.ELsystemrescaled} with respect to new parameters tending to zero.
As discussed before, we obtain $C^{1,\alpha}$-precompactness on
every compact subset of $\R^n$. The limit $\omega$ has $|\nabla \omega(0)|=1$, so it is non-constant. By \eqref{eq:n-bound-direct} and exhaustion, $D_n(\omega;\R^n)<\infty$.  After inversion, the removability of singularity theorem allows us to extend $\omega$ to a regular map on the whole $\Sph^n$.
\end{proof}
\begin{remark}\label{rem.caseb}
The normalization in \eqref{eq:normalized-peak} is the essential difference from the concentration function approach developed in \cite{DML}; fixing
an amount of the original supercritical energy on a certain scale as done in \cite{DML}, does
not by itself guarantee a non-constant limit, because of the factor
$\rho_k^{p_k-n}$ in \eqref{eq:scaling-exact}.
\end{remark}
As customary in the setting of energy identities, two different rescalings, obtained through parameters $\rho_{i,k}$ and $\rho_{j,k}$ and points $x_{i,k}$ and $x_{j,k}$ both converging to the same point $x_\infty$, are
compared using the following quantity
\[
D_k(i,j)=\frac{\rho_{i,k}}{\rho_{j,k}}
       +\frac{\rho_{j,k}}{\rho_{i,k}}
       +\frac{d_g(x_{i,k},x_{j,k})}{\rho_{i,k}+\rho_{j,k}}.
\]
For any finite collection of rescalings, choose a common subsequence on which each such
quantity is either bounded or tends to infinity. In the bounded case
the two rescalings are called equivalent; in the other case they are
inequivalent. The limits of equivalent rescalings differ only by translations, rotations,
and dilations. Thus they represent the same bubble up to these changes.
\begin{lemma}\label{lem:finite-profiles}
Every finite family of pairwise inequivalent rescalings (with non-constant limit maps) extracted from
$(u_k)$ has cardinality at most $4\Lambda/\varepsilon_3$, where $\varepsilon_3$ is the constant in Lemma \ref{lem:bubblegap}.
In particular, there is a finite family of maximal cardinality.
\end{lemma}
\begin{proof}
Fix a sequence $v_k$ of rescalings in a finite inequivalent family (indicized by $j=1,...,J$), say associated to points $x_{1,k}$ and parameters $\rho_{1,k}$. Rescale through the parameters $\rho_{1,k}$ and remove small balls from $\R^n$ around each of the exceptional points of $v_k$ and also around any limit point of the sequence $(x_{j,k}-x_{1,k})/\rho_{1,k}$, for those $j$
for which $\rho_{j,k}\in  \mathfrak{o}(\rho_{1,k})$. Furthermore, we remove the complementary to a really large (independent of $k$) ball in $\R^n$. This way we have removed finitely many balls from the
$C^{1,\alpha}$-regular and finite $D_n$-energy bubble $\omega_1$ associated to the sequence $v_k$, hence we can arrange the radii of the balls to be so small that $\omega_1$ has $D_n$-energy at least $\varepsilon_3/2$ on their complement.

Moreover, the same procedure produces for all $j=1,...,J$ compact sets, which are disjoint  for large $k$, since the family consists of inequivalent rescalings. We are allowed to choose balls for each $j=1,...,J$, since we have only finitely many exceptional or limit points to remove.

The $C^{1,\alpha}$-convergence on the compact sets just constructed implies
that for large
$k$, the $D_n$ energy accumulated there is at least $\varepsilon_3/4$ . Summing over all the disjoint compact sets and using the upper $D_n$-energy bound \eqref{eq:n-bound-direct}
proves the cardinality bound claimed. Choose the largest cardinality attained on any subsequence of $(u_k)$
and pass to a subsequence realizing it. Such a maximum exists by the
cardinality bound just proved. The selected components remain pairwise
inequivalent on every further subsequence, so no additional inequivalent
profile can occur there.
\end{proof}
Associated to a maximal family of independent rescalings there is a natural rooted tree structure $T$ that we now recall. Its root is $M$, while every other
vertex is a copy of $\Sph^n=\R^n\cup\{\infty\}$.
For a non-root vertex $\textbf{a}$, we denote by $\pi(\textbf{a})$ its uniquely determined parent vertex, and let $q_{\textbf{a}}$ be its attachment
point on the parent vertex. Distinct children of a vertex $\textbf{a}$ are attached at different points in $\textbf{a}$, and at $\infty$ in their own component. We say that $\textbf{a}'$ is an \textit{ancestor} of $\textbf{a}$ if $\textbf{a}'$ belongs to the (finite) list \[
\Pi(\textbf{a}):=\left\{ \overbrace{\pi\circ \dots \circ \pi}^{k-times} (a) \mid k \in \mathbb{N}^+\right\};
\]
equivalently, we will say that $\textbf{a}$ is a \textit{descendant} of $\textbf{a}'$.  Denote the map on a non-root vertex $\textbf{a} \in T$ by $\omega_{\textbf{a}}$. A vertex with associated map constant is called a \textit{ghost vertex}. Ghost vertices are needed to keep the attachment points of different bubbles separate. For
example, two child $\textbf{a},\textbf{a'} \in T$ of the same vertex $\pi(\textbf{a})=\pi(\textbf{a'})$, with associated sequences of points $x_k$ and $x_k'$, whose distance is $d_k$, and satisfying
$\rho_{\textbf{a},k}+\rho_{\textbf{a'},k}=o(d_k)$, while $d_k=o(\rho_{\pi(\textbf{a}),k})$, require
such an intermediate ghost component at scale $d_k$, in order to separate their attachment points. This is an example of two bubbles colliding into each other.
\medskip

Each non-root vertex $\textbf{a} \in T$ has associated sequences of points $x_{\textbf{a},k}$ and of scaling factors
$\rho_{\textbf{a},k}\to0$; the root scaling factor sequence is constant sequence $\rho_{0,k}\equiv 1$. For any edge between a parent and a child we have $\rho_{\textbf{a},k}/\rho_{\pi(\textbf{a}),k}\to0$. The sequence of points associated to a vertex $x_{\textbf{a},k}$ tend to $q_{\textbf{a}}$ in the parent vertex $\Sph^n_{\pi(\textbf{a})}$ (or $M$ if $\textbf{a}$ is a child of the root). On each compact subset of a vertex $\textbf{a}$ away
from its attachment points, the corresponding rescaled sequence of maps converges in $C^{1,\alpha}$ to $\omega_{\textbf{a}}$. Such a choice of compact subset is called a \textit{body} associated to the vertex $\textbf{a}$.

For any fixed large $R$ and small $\eta$, the domain manifold $M$
is covered by vertex bodies (on which we have $C^{1,\alpha}$-convergence of the corresponding rescaled sequence) and pairwise disjoint edge annuli between them
\begin{equation}\label{eq:tree-annulus}
 A_{\textbf{a},k}(R,\eta)=A(x_{\textbf{a},k};R\rho_{\textbf{a},k},\eta\rho_{\pi(\textbf{a}),k}).
\end{equation}
Fixed factors
in the two radii can be absorbed into $R$ and $\eta$ without affecting the convergence structure.

We denote by $B_{\mathbf a,k}$ the \textit{body of the vertex $\textbf{a}$}, defined as the compact set bounded by the inner
sphere of the neck annulus to the parent and the outer spheres of the necks
to its children; the body of the root vertex $M$, consists of $M$ with balls removed around around any of its child attachment points.
By definition, we set $\rho_{0,k}\equiv 1$ for all $k$ at the root.
\begin{lemma}[Tree structure]\label{lem:tree-extraction}
Any maximal family as in Lemma~\ref{lem:finite-profiles}, together with
the base map, determines a tree structure as described above. Only finitely many ghost vertices need be inserted. On every fixed body in any component, there is $C^{1,\alpha}$-convergence of the corresponding rescaled and translated sequence of maps.
\end{lemma}
\begin{proof}
Throughout the proof we will extract finitely many times subsequences without explictly remarking it. Consider a maximal family as in Lemma~\ref{lem:finite-profiles}; hence, there are only
finitely many centers and scales sequences. First of all, we gather the centers sequences by their (finite) limit
points on $M$. Given such a family $I$, define its cluster scale as
\[
 s_{I,k}=\max_{j\in I}\rho_{j,k}
          +\max_{j,j'\in I}d_g(x_{j,k},x_{j',k}).
\]
This tends to zero. If for some $j_0 \in I$ we have $\rho_{j_0,k}\sim s_{I,k}$, use its rescaling sequence to get the component attached at the common limit point (so we identify the component $\textbf{a} \in T$ from the sequences relative to the index $j_0 \in I$). There cannot be two such indices in 
$I$: their distance is $O(s_{I,k})$, so they would be equivalent.
If for no $j\in I$ we have $\rho_{j,k}\sim s_{I,k}$, then rescale with $s_{I,k}$, centering the blow up at one arbitrary sequence of centers $x_{j_0,k}$. After this rescaling, all the elements of $I$ still have vanishing scales sequences, but at least two of their (rescaled) centers sequences have distinct limit points, since otherwise
the distance term in the definition of $s_{I,k}$ would be $o(s_{I,k})$ as well, a clear contradiction. In this case, we will see that the associated vertex $\textbf{a}$ to the index $j_0$ is a ghost vertex.

In either case, gather the remaining elements (those in $I \setminus \left\{ j_0\right\}$ in the first case, all those in $I$ in the second) by the limit points of their rescaled sequence of centers and iterate this process. Its cluster scale is $o(s_{I,k})$,
since both its individual scales and its pairwise separations are
$o(s_{I,k})$. At every step, we assign a vertex to either a previously unassigned
bubble (and associated sequences), or to a (ghost) vertex, and in the latter case we split a finite set of indices into at least two non-empty smaller sets. Thus the iteration stops after finitely many
steps. There are at most $J-1$ ghost vertices within a tree with $J$ bubble vertices. By construction, we have for any $\textbf{a} \in T$ the following two required properties: $\rho_{\textbf{a},k}/\rho_{\pi(\textbf{a}),k} \to 0$ along edges; two children of $\textbf{a}$ have distinct attachment points in the component of $\textbf{a}$.

Consider one of the vertices assigned in the second case of our construction. By Lemma~\ref{lem:arbitrary-scale}, we can get an associated limit map. If this map was not constant, we would have obtained a new inequivalent rescaling sequence, since its
scales sequences is strictly between those of its ancestors and its descendants, and at the same time other limit points in the same component are distinct. This is in contradiction with the maximality of Lemma~\ref{lem:finite-profiles}, hence each vertex as in the second alternative is indeed ghost vertex.
\medskip

 For the last assertion, observe that around any other point where there is no $C^{1,\alpha}$-convergence (in a certain component), the gradients must be unbounded, so we can produce a new inequivalent bubble by the theory developed in this Section, contradicting the maximality.
\end{proof}

\subsection{Vanishing of bubbling neck gradients}
\begin{proposition}\label{prop:direct-necks}
In the situation described above, the bubbling gradient on each edge annulus is infinitesimal, in the sense that the following limit holds
\begin{equation}\label{eq:tree-gradient}
\lim_{\eta\searrow0}\lim_{R\to\infty}\limsup_{k\to\infty} \|\nabla u_k \|_{\mathfrak{B}(A_{\textbf{a},k}(R,\eta))}=\lim_{\eta\searrow0}\lim_{R\to\infty}\limsup_{k\to\infty}
 \sup_{A_{\textbf{a},k}(R,\eta)} d(x,x_{\textbf{a},k})|\nabla u_k(x)|=0.
\end{equation}
\end{proposition}
\begin{proof}
Suppose otherwise. The finiteness of the tree structure described above lets us fix one edge from a child $\textbf{a} \in T$ to its parent $\pi(\textbf{a})\in T$ on which the limit condition does not hold. Choose $R_j\to\infty$, $\eta_j\searrow0$,
and a diagonal subsequence with points $y_{j} \in A_{\textbf{a},k_j}(R_j,\eta_j)$ such that, for some $\varepsilon>0$,
\begin{equation}\label{eq:bad-peak-direct}
 t_j|\nabla u_j(y_j)|\ge\varepsilon,\quad
 t_j=d(y_j,x_{\textbf{a},j}),\quad
 \tfrac{\rho_{\textbf{a},j}}{t_j}\to0,\quad
 \tfrac{t_j}{\rho_{\pi(\textbf{a}),j}}\to0.
\end{equation}
Now rescale through factors $t_j$ at the points $x_{\textbf{a},j}$: after possibly extracting a subsequence,
the selected points $y_j$ tend to a point $y_*$ on
the unit sphere in $\R^n$, as well as we have $C^{1,\alpha}$-convergence (far from finitely many exceptional points) to an $n$-harmonic map defined on $S^n$ by Lemma~\ref{lem:arbitrary-scale}. On this edge all descendants of $\mathbf a$ have centers at distance $O(\rho_{\mathbf a,j})$ from $x_{\mathbf a,j}$. A different branch separates at the scale of its first common ancestor, at least of order $\rho_{\pi(\mathbf a),j}$. Thus a profile at scale $t_j$ is inequivalent to every existing vertex. A profile at scale $o(t_j)$ with center at distance comparable to $t_j$ from $x_{\mathbf a,j}$ is also separated from every descendant of $\mathbf a$.

We have two cases: if gradients are uniformly bounded on a neighborhood of $y_*$, we can use the local $C^{1,\alpha}$-compactness proved above to get $C^{1,\alpha}$-convergence around $y_*$; then the limit map has gradient
at least $\varepsilon$ at $y_*$ by \eqref{eq:bad-peak-direct}, so it is a non-constant $n$-harmonic sphere (a bubble) produced along the sequence $t_k$, which is  by \eqref{eq:bad-peak-direct} inequivalent to any of those already present in the tree $T$. This contradicts the maximality of the tree $T$.

Otherwise, on a further subsequence there is a fixed ball around
$y_*$, with closure separated from the origin $x_{\textbf{a},j}$, on which the gradients are
unbounded on a compact sub-ball. Apply Lemma~\ref{lem:point-selection}
inside a slightly larger ball still separated from the origin to get a non-constant map on the sphere (a bubble) centered at points with distance comparable
to $t_j$ from $x_{\textbf{a},j}$, and a sequence of scaling factors which is $o(t_j)$, producing therefore a ghost component and another inequivalent bubble, contradicting once again the maximality.
\end{proof}

\subsection{The energy along the necks}
First of all, we claim that the energy scale factors $\rho_{\textbf{a},k}^{n-p_k}$ are bounded. Indeed, on a non-constant component,
$\rho_{\mathbf a,k}\|\nabla u_k\|_\infty$ must be bounded below uniformly since its limit is non-constant. Using \eqref{eq:auto-energy} we get $c<\rho_{\mathbf a,k}^{p_k-n} \|\nabla u_k\|_\infty^{p_k-n} \le C \rho_{\mathbf a,k}^{p_k-n}$, and hence prove the claim in this case. For a ghost component, we consider a non-constant descendant. Its scale is smaller, so its energy scale factor is at least that of the ghost component, since $n-p_k\le0$. Passing to a subsequence we may therefore set
\begin{equation}\label{eq.lambdadefinition}
 \lambda_{\mathbf a}:=\lim_k \rho_{\mathbf a,k}^{\,n-p_k}\in[1,\infty),
 \qquad \lambda_0:=1 .
\end{equation}
These factors are non-decreasing along a branch starting at the root.

In order to keep track of the size of the gradient as well as the point at
which the energy concentrates, it is convenient to define
\[
 z_k:=(p_k-n)\log \Big(\max \{ |\nabla u_k|,1\} \Big),\qquad
 \ell_{\mathbf a}:=\log\lambda_{\mathbf a}.
\]
By \eqref{eq:auto-energy} the $z_k$
are uniformly bounded. Let $x_{\mathbf a}$ be the limit in $M$ of
the centers of the rescaling at the vertex $\mathbf a$.

\begin{theorem}[Energy distribution]\label{th:weak5}
Under the assumptions of this section, along the tree subsequence, for
every continuous function $\varphi:[0,\infty)\rightarrow \R$ we have the following weak convergence
of measures on $M$,
{\small \begin{equation}\label{eq:distribution} \varphi(z_k)\tfrac{|\nabla u_k|^n}{n}\dd\mu_g
 \ \rightharpoonup\ 
 \varphi(0)\tfrac{|\nabla u_\infty|^n}{n}\dd\mu_g\\
 +\sum_{\mathbf a\ne0}D_n(\omega_{\mathbf a})\delta_{x_{\mathbf a}}
 \left(\varphi(\ell_{\mathbf a})+
 \tfrac1{n-1}\int_0^{\ell_{\mathbf a}}
 e^{\frac{n}{n-1} (\ell_{\mathbf a}-s)}\varphi(s)\dd s\right).
\end{equation}}
In particular,
\begin{align}
 \lim_k E_{p_k,\delta_k}(u_k)
 &=D_n(u_\infty)+\sum_{\mathbf a\ne0}
    \lambda_{\mathbf a}^{\,n/(n-1)}D_n(\omega_{\mathbf a}),\label{eq:weak-approx5}\\
 \lim_k D_n(u_k)
 &=D_n(u_\infty)+\sum_{\mathbf a\ne0}
    \frac{n-1+\lambda_{\mathbf a}^{\,n/(n-1)}}{n}
        D_n(\omega_{\mathbf a}).\label{eq:weak-dir5}
\end{align}
If $M$ is oriented, then for every smooth $n$-form $\Omega$ on $N$,
\begin{equation}\label{eq:forms5}
 \lim_k\int_M u_k^*\Omega
 =\int_M u_\infty^*\Omega+\sum_{\mathbf a\ne0}
          \int_{\Sph^n}\omega_{\mathbf a}^*\Omega ,
\end{equation}
where we choose oriented normal coordinates on $M$ and orient each
sphere by its $\R^n$ chart.
\end{theorem}

\begin{proof}
We write $\mathfrak{o}(1)$ for errors tending to zero in the order of limits in
\eqref{eq:tree-gradient}. By uniform approximation on a fixed compact
interval we may suppose that $\varphi$ is Lipschitz. Set $\beta_k:=p_k-n$.
At the root set $\omega_0=u_\infty$, $\lambda_0=1$ and $\ell_0=0$. By local $C^1$-convergence, $z_k\to0$ uniformly on compact sets away from the attachment points.
At a non-root vertex $\mathbf a$, take $y$ away from the attachment points and write $y_k=\exp_{x_{\mathbf a,k}}(\rho_{\mathbf a,k}y)$ and $v_k(y)=u_k(y_k)$. If $\dd\omega_{\mathbf a}(y)\ne0$, then $|\nabla u_k|(y_k)\ge1$ for large $k$, since $\rho_{\mathbf a,k}\to0$. Thus
\[
 z_k(y_k)=-\beta_k\log\rho_{\mathbf a,k}+\beta_k\log|\nabla v_k|_{g_k}(y)\longrightarrow\ell_{\mathbf a}.
\]
Where $\dd\omega_{\mathbf a}=0$, the rescaled $n$-energy density tends to zero and $\varphi(z_k)$ stays bounded.
Hence, by local $C^1$-convergence, dominated convergence on each truncated body and \eqref{eq:scaling-exact},
\begin{equation}\label{eq:bodylimits}
 \int_{B_{\mathbf a,k}}\varphi(z_k)\frac{|\nabla u_k|^n}{n}\dd\mu_g
 =\varphi(\ell_{\mathbf a})D_n(\omega_{\mathbf a})+\mathfrak{o}(1),\qquad
 E_k(u_k;B_{\mathbf a,k})=\lambda_{\mathbf a}D_n(\omega_{\mathbf a})+\mathfrak{o}(1),
\end{equation}
where $E_k$ denotes the approximating energy. Fix an edge and denote by $a,\, b$ the radii in \eqref{eq:tree-annulus} (notice that they are both $\mathfrak{o}(1)$ in the ordered limit), by $\gamma_k:=\sup_{A(a,b)}r|\nabla u_k|$ the bubbling gradient norm on the annulus (still a $\mathfrak{o}(1)$)
and by $E(r)$ for the approximating energy in the ball about the child
center. At either of the radii $r=a,\, b$ we have
\[
 r \tfrac{d}{dr} E(r)\le C r\int_{\partial B_r} (1+|\nabla u_k|^{p_k})\dd S_g \le C(r^n+r^{-\beta_k}\gamma_k^{p_k})=\mathfrak{o}(1),
\]
by \eqref{eq:tree-gradient} and \eqref{eq.lambdadefinition}. From
\eqref{eq:angular5} and \eqref{eq:integrated5} we infer
\begin{equation}\label{eq:ode5}
\begin{aligned}
0\le &\int_{A(a,b)} w|\nabla_T u_k|^2\dd\mu_g+
 \int_a^b |(p_k-1)r \tfrac{d}{dr} E(r)-\beta_k E(r)|\,\frac{\dd r}r\le C(\gamma_k+b^2) (E(b)-E(a))\\
 &+C\big(a \tfrac{d}{dr} E(a)+ b \tfrac{d}{dr} E(b)\big)+C b=\mathfrak{o}(1).
\end{aligned}
\end{equation}

We claim that
\begin{equation}\label{eq:moment5}
\int_{A(a,b)}\varphi(z_k)\tfrac{|\nabla u_k|^n}{n}\dd\mu_g
=\int_a^b\varphi \big(\beta_k\log(1/r) \big)r^{\beta_k} \tfrac{d}{dr} E(r)\dd r+\mathfrak{o}(1).
\end{equation}
Indeed, where $0<r|\nabla u_k|\le\gamma_k\le1$, we have two simple inequalities
\begin{align*}
0&\le \beta_k\log(1/r)-z_k= \beta_k[\log(1/r)- \log(\max \{|\nabla u_k|,1\})]\le\beta_k|\log \big(r|\nabla u_k| \big)|,\\
0&\le \big(r|\nabla u_k| \big)^n-\big(r|\nabla u_k| \big)^{p_k}\le\beta_k \big(r|\nabla u_k| \big)^n|\log \big(r|\nabla u_k| \big)|\le\tfrac{\beta_k}{e} \big(r|\nabla u_k| \big)^{n-1}. 
\end{align*}
Therefore, combining with the Lipschitz continuity and boundedness of $\varphi$, we deduce
\begin{align*}
&|\varphi(z_k) \big(r|\nabla u_k| \big)^n-\varphi(\beta_k\log(1/r)) \big(r|\nabla u_k| \big)^{p_k}|\le \big(r|\nabla u_k| \big)^n|\varphi(z_k) -\varphi(\beta_k\log(1/r))|\\
&+\big|\varphi(\beta_k\log(1/r))\big| |\big(r|\nabla u_k| \big)^n-\big(r|\nabla u_k| \big)^{p_k}| 
\le C_\varphi\beta_k\gamma_k^{n-1},
\end{align*}
and this inequality is valid also where $|\nabla u_k|=0$.
Dividing by $nr^n$ and integrating over $A(a,b)$, we get an error bounded by
$C_\varphi\gamma_k^{n-1}\beta_k\log(b/a)=\mathfrak{o}(1)$ by \eqref{eq.lambdadefinition}. Moreover, since $p_k<n+1$, \eqref{eq.elementary4} and \eqref{eq:global-bound-direct} give, for every measurable $U\subset M$,
\[
 \int_U\big|p_k f-|\nabla u_k|^{p_k}\big|\dd\mu_g
 \le C\int_U(1+|\nabla u_k|^{n-1})\dd\mu_g
 \le C\big(|U|+|U|^{1/n}\big).
\]
Taking $U=B_b$, we can therefore replace $|\nabla u_k|^{p_k}$ by $p_k f$ with an error of order $b$, since $r^{\beta_k}\le1$ and $\varphi$ is bounded on the relevant interval. Now \eqref{eq:moment5} follows by coarea and \eqref{eq:auto-energy}, as $p_k/n=1+\mathcal O(\beta_k)$.
\medskip

We now want to rewrite \eqref{eq:moment5} as in the statement. Let
\[
 B(s):=\tfrac1{n-1}\int_0^s e^{\frac{n}{n-1}(s-t)}\varphi(t)\dd t
 \Longrightarrow (n-1)B'-nB=\varphi \text{ and } B(0)=0.
\]
Differentiating $r^{\beta_k} B(\beta_k \log(1/r))E(r)$ and using \eqref{eq:ode5} and the ODE for $B$, we obtain
\begin{align}
&[r^{\beta_k} B(\beta_k \log(1/r))E(r)]_a^b
 =\int_a^b r^{\beta_k} B(\beta_k \log(1/r)) \tfrac{d}{dr} E(r)
+r^{\beta_k}\Big[B(\beta_k \log(1/r)) \notag\\
&-\big(\tfrac{d}{dr} B\big)(\beta_k \log(1/r))\Big]\tfrac{\beta_k E(r)}r \dd r=\int_a^b r^{\beta_k} \Big[p_k B(\beta_k \log(1/r))\label{eq:transport5}\\
&-(p_k-1)\big(\tfrac{d}{dr} B\big) (\beta_k \log(1/r))\Big] \tfrac{d}{dr} E(r)\dd r+\mathfrak{o}(1)=\int_a^b r^{\beta_k} \Big[-\varphi(\beta_k \log(1/r) )\notag \\
&+\beta_k \big(B-\tfrac{d}{dr} B\big) (\beta_k \log(1/r))\Big] \tfrac{d}{dr} E(r)\dd r+\mathfrak{o}(1)
 =-\int_a^b r^{\beta_k}\varphi(\beta_k \log(1/r) ) \tfrac{d}{dr} E(r)\dd r+\mathfrak{o}(1).\notag
\end{align}
Notice that in the last inequality we have also estimated
\[
|\int_a^b r^{\beta_k} \beta_k \big(B-\tfrac{d}{dr} B\big) (\beta_k \log(1/r)) \cdot \tfrac{d}{dr} E(r)\dd r| \le C(B) \beta_k \int_a^b \tfrac{d}{dr} E(r)\dd r \le C (n,\varphi) \beta_k E(b)=\mathfrak{o}(1).
\]

Consider the left hand side of the identity above. At the inner radius $a$, the factor $r^{\beta_k} B(\beta_k \log(1/r))$ tends to $\lambda_{\mathbf a}^{-1}B(\ell_{\mathbf a})$, while at the outer radius $b$, it tends to the corresponding multiplier for
the parent $\lambda_{\pi(\mathbf a)}^{-1}B(\ell_{\pi(\mathbf a)})$. For the root $M$, this factor is zero. Summing the identity above over all edges, we obtain
\[
 -\sum_{\rm edges}[r^{\beta_k} B(\beta_k \log(1/r))E(r)]_a^b
 =\sum_{\mathbf a\ne0}\lambda_{\mathbf a}^{-1}
 B(\ell_{\mathbf a})E_{k}(B_{\mathbf a,k})+\mathfrak{o}(1)
 =\sum_{\mathbf a\ne0}B(\ell_{\mathbf a})D_n(\omega_{\mathbf a})+\mathfrak{o}(1).
\]
This summation works separately at each concentration point $x$, hence testing against a function $\psi \in C(M)$ multiplies the corresponding contribution by $\psi(x)$ up to an error of order $\mathfrak{o}(1)$. Together with
\eqref{eq:bodylimits} and \eqref{eq:moment5}, we get \eqref{eq:distribution} for Lipschitz functions $\varphi$, and by approximation also for continuous $\varphi$, since we need to approximate uniformly $\varphi$ on the common bounded range of $z_k$ (bounded by \eqref{eq:auto-energy} ) and the uniform $n$-energy bound \eqref{eq:global-bound-direct}.
\medskip

Taking $\varphi=1$, and the total masses gives \eqref{eq:weak-dir5}. Now choose $\varphi(s)=e^s$. Clearly,
$e^{z_k}|\nabla u_k|^n$ and $|\nabla u_k|^{p_k}$ differ by at most
$C\beta_k$ where $|\nabla u_k|\le1$ and they agree elsewhere.
Moreover, $p_k f-|\nabla u_k|^{p_k}\to0$ a.e.\ off the concentration
points and is uniformly integrable by the estimate on measurable sets $U$ in the proof of \eqref{eq:moment5}. This gives
\eqref{eq:weak-approx5}.

Finally, to prove \eqref{eq:forms5}, we first notice that $|\nabla_T u_k|^n\le w|\nabla_T u_k|^2+C$ since
$w\ge|\nabla u_k|^{p_k-2}$ and $p_k\ge n$; moreover, in polar coordinates we have $|u_k^*\Omega|\le C_\Omega|\nabla u_k||\nabla_T u_k|^{n-1}$. Combining these inequalities with \eqref{eq:ode5} and H\"older's inequality, we show that each neck
contributes $\mathfrak{o}(1)$ to the integral of the form, proving \eqref{eq:forms5}.
\end{proof}

\begin{remark}
For $n=2$, $p_k=2\alpha_k$ and $\delta_k=0$, \eqref{eq:weak-approx5} recovers the weak energy
identity of Li and Wang~\cite[Theorem~1.1]{liw0} up to normalization. Martino, Mazowiecka and Rodiac~\cite[Theorem~1.3]{MMR} obtained
a related identity for $p_k$-harmonic maps with free boundary on a sphere as
$p_k\to n$.
\end{remark}

\begin{corollary}\label{cor:entropy-exact}
The limit of the entropy quantity on the left hand side of \eqref{eq.entropy} is
{\small 
\begin{equation}\label{eq:entropy-exact}
 (p_k-n)\int
 \log\big(1+(\delta_k+|\nabla u_k|^2)^{\frac{n}{2} }\big) \big(1+(\delta_k+|\nabla u_k|^2)^{\frac{n}{2} }\big)^{\frac{p_k}{n} }d\mu_g\rightarrow n^2(n-1)\sum_{\mathbf a\ne0}
  \big(\lambda_{\mathbf a}^{\frac{n}{n-1} }-\lambda_{\mathbf a}\big)
  D_n(\omega_{\mathbf a}).
\end{equation}
}
Thus, up to the factor $n^2(n-1)$, the entropy measures precisely
the limiting approximating energy on the necks.
\end{corollary}
\begin{proof}
We suppress the index $\cdot_k$. For all $t \ge 0$ we define $G(t):=1+(\delta+t^2)^{\frac{n}{2} }$. With $\log^+0:=0$, we have
\[
 0\le \log G(t)-n\log^+t\le\log(1+2^{n/2}),
\]
as is seen by considering $0\le t\le1$ and $t>1$ separately,
and for $p\le n+1$ we have
\[
|G^{p/n}-t^{p}|= \big(1+(\delta+t^2)^{\frac{n}{2} } \big)^{\frac{2}{n} \frac{p}{2} }-(t^2)^{\frac{p}{2} }\le (t^2+2)^{\frac{p}{2} }-(t^2)^{\frac{p}{2} }\le p(t^2+2)^{\frac{p-2}{2} } \le C(1+t^{n-1}).
\]
From these inequalities, we deduce
\begin{align*}
&|G^{p/n}\log G-n (\log^+t )t^p|
\le G^{p/n}|\log G-n\log^+t|
+n|G^{p/n}-t^p|\log^+t\\
&\le C G^{p/n}+C(1+t^{n-1})\log^+t \le C(1+t^p),
\end{align*}
hence, computing these functions at $t:=|\nabla u|$, multiplying by $(p-n)$ and integrating, we get
\[
\int(p-n) G^{p/n}(|\nabla u|)\log G(|\nabla u|)=\int(p-n) n \log^+(|\nabla u|) |\nabla u|^{p}+\mathcal{O}(p-n).
\]
Here we used the uniform bound \eqref{eq:auto-energy} and $t^p\le pf_{p,\delta}(t^2)$. Notice that the left hand side of the latter is exactly the entropy. Therefore, we can compute the entropy limit by applying \eqref{eq:distribution} with the choice $\varphi(s)=s e^s$. The coefficient in front of the energy of the bubbles is
\[
 \ell e^\ell+\tfrac1{n-1}\int_0^\ell s e^s e^{\frac{n}{n-1}(\ell-s)}\dd s
 =(n-1)(e^{\frac{n}{n-1}\ell}-e^\ell).
\]
This proves \eqref{eq:entropy-exact}. The last assertion follows by subtracting \eqref{eq:bodylimits}
from \eqref{eq:weak-approx5}.
\end{proof}

\begin{corollary}\label{cor:normalization5}
If either of the limits \eqref{eq:weak-approx5} and \eqref{eq:weak-dir5} is equal $D_n(u_\infty)+\sum_{\mathbf a\ne0}D_n(\omega_{\mathbf a})$, then they both are. These energy identities are satisfied if and only if $\lambda_{\mathbf a}=1$ for all vertices $\textbf{a}$, if and only if the null entropy condition \eqref{eq.entropy} is satisfied, or equivalently
\begin{equation}\label{eq:max-entropy5}
 (p_k-n)\log(1+\|\nabla u_k\|_\infty)\longrightarrow0 .
\end{equation}
\end{corollary}
\begin{proof}
We combine the equations \eqref{eq:weak-approx5} and \eqref{eq:weak-dir5} to show the first two assertions: indeed, once all the non-constant vertices have corresponding $\lambda$'s equal to $1$, this holds also at any ghost vertex, since all $\lambda_{\mathbf a}$ are at least
one, and each ghost vertex has energy scale factors $\rho_{k,\textbf{a}}$ at least as large as that of one of its non-constant descendants, so elevating by the negative power $n-p_k$ and taking the limit we obtain $\lambda_{\mathbf a}=1$ there. From what we have just obtained and
\eqref{eq:entropy-exact}, it is easy to see that an energy identity is equivalent to \eqref{eq.entropy}.

Finally, in order to prove \eqref{eq:max-entropy5}, we set $Q:=\|\nabla u_k\|_\infty$
and $G:=1+(\delta_k+|\nabla u_k|^2)^{n/2}$. We claim that
\begin{equation}\label{eq:peak-log}
 c\log(1+Q)-C\le\int_M G^{p_k/n}\log G\dd\mu_g
 \le C(1+\log(1+Q)).
\end{equation}
The upper bound follows by \eqref{eq:auto-energy} and the pointwise bound $\log G\le C+n\log(1+Q)$. For the lower bound we may assume that $Q$ is large. We rescale at a maximum point of the gradient by $Q^{-1}$. The rescaled gradient is at most one, so
on a sufficiently small ball of fixed radius we can apply the estimates of Section~5.1.
The H\"older estimate on the gradient, once rescaled back, gives $|\nabla u_k|\ge Q/2$ on a ball of radius
$c/Q$. This ball contributes at least
$c Q^{p_k-n}\log Q$ to the middle integral in \eqref{eq:peak-log}. Multiplying \eqref{eq:peak-log}
by $p_k-n$ and taking the limit, we prove the equivalence of \eqref{eq:max-entropy5} and
\eqref{eq.entropy}.
\end{proof}

\subsection{Exact neck length}
Li and Wang~\cite{liw0} distinguished the two scale conditions for surfaces. On $A(r,1)$, the oscillation and Lorentz estimates of Da Lio and Rivi\`ere~\cite[Theorem~1.2 and Lemma~4.2]{dal} involve $\sqrt{p-2}\log(1/r)$ and $(p-2)\log(1/r)$, respectively. Our criterion applies to each neck separately, even when other necks carry energy.

\begin{proposition}\label{prop:rate5}
For an edge from $\mathbf a$ to its parent $\pi(\mathbf{a})$, set
$L_k:=\log(\rho_{\pi(\mathbf a),k}/\rho_{\mathbf a,k})$.
The following conditions are equivalent.
\begin{enumerate}
\item the diameter of the image of the neck tends to zero in the ordered limit as in
\eqref{eq:tree-gradient},
\item the Lorentz $L^{n,1}$-norm of the gradient on the neck tends to zero in the ordered limit as in
\eqref{eq:tree-gradient},
\item $(p_k-n)L_k^n\to0$.
\end{enumerate}
\end{proposition}
\begin{proof}
In order to shorten the notation, let us write $A:=A(a,b)=A(x_{\textbf{a},k};R\rho_{\textbf{a},k}, \eta \rho_{\pi(\textbf{a}),k})$ for the edge neck and $L:=\log(b/a)=L_k+\log(\eta/R)$ for its logarithmic length. Firstly, towards proving $3. \Rightarrow2.$, suppose that $(p_k-n) L_k^n\to0$. Then
by \eqref{eq:ends5}, $(p_k-1)(E(b)-E(a))\le C(p_k-n) L+\mathfrak{o}(1)$,
so the neck energy tends to zero.

To estimate the Lorentz norm of the gradient, take $x\in A$ and write $r=d_g(x,x_{\mathbf a,k})$. Suppose that $2^j a\le r\le 2^{-j}b$ for some integer $j\ge1$.
For $1\le i\le j$ define the dyadic annular energies $F_i$ by $F_i:=E_{p_k,\delta_k}(u_k;A(x_{\mathbf a,k};2^{-i}r,2^i r))$. Fix $1\le i<j$. For $2^{-i-1}r\le s\le 2^{-i}r$ and $2^{i}r\le t\le 2^{i+1}r$, we have the inclusions
$A(2^{-i}r,2^{i}r)\subset A(s,t)\subset A(a,b)$. Hence, we can apply \eqref{eq:ends5} to get the bound
\[
 F_i\le E(t)-E(s)
 \le C\bigl(s \tfrac{d E}{dr}(s)+t\tfrac{d E}{dr}(t)+(p_k-n)\log(t/s)+t\bigr).
\]
Notice that the left hand side is independent of $s$ and $t$. Therefore, we can average the two derivatives on the right hand side in the above inequality respectively in $s$ and $t$ through the probability measures $\frac{ds}{s\log 2}$ and $\frac{dt}{t\log 2}$
on the corresponding intervals, to obtain
\[
 \tfrac{1}{\log 2}\Big(
 \int_{2^{-i-1}r}^{2^{-i}r} \tfrac{d E}{dr}(s)\dd s+
 \int_{2^{i}r}^{2^{i+1}r} \tfrac{d E}{dr}(t)\dd t\Big)
 =\tfrac{F_{i+1}-F_i}{\log 2}.
\]
On the other hand, in the corresponding intervals we can bound $t/s\le 2^{2i+2}$ and $t\le 2^{i+1}r$, so we arrive at
\[
 F_i\le C(F_{i+1}-F_i)+C\bigl((i+1)(p_k-n)+2^{i+1}r\bigr).
\]

\noindent Iterating this inequality and using $r\le 2^{-j}b$, we get, for some $0<\theta<1$ and $\max\{\theta,1/2\}<\xi<1$,
{\small
\[
 F_1\le\theta^{j-1} E_{p_k,\delta_k}(u_k;A)
+C(p_k-n)\sum_{i=1}^{j-1} (i+1) \theta^i+C b \xi^{j} \sum_{i=1}^{j-1} \big(\tfrac{\theta}{\xi}\big)^{i-1}\le \theta^{j-1}E_{p_k,\delta_k}(u_k;A)
+C(p_k-n)+C b \xi^{j}  .
\]
}
Next we are going to bound the Lorentz norm of the gradient by $F_1$. Consider the balls $B:=B_{r/8}(x) \subset 2B:=B_{r/4}(x) \subset A$; from the containment and integration along paths, we deduce that the oscillation of $u_k$ on $2 B$ is at most
$C\gamma$, where $\gamma:=\|\nabla u_k\|_{\mathfrak{B},A}$. We use normal coordinates at $x$, so that $B$ and $2B$ are Euclidean balls and the metric and volume element are uniformly comparable to the Euclidean ones. For each Euclidean ball $D$ of radius $r_D$ with $2D\subset 2B$, we test the system \eqref{eq.ELsystem} with the function
$\chi^{p_k}(u_k-[u_k]_{2D})$, where $\chi$ is a smooth cut-off function, compactly supported in $2D$, equal to $1$ on $D$, with
$|\nabla\chi|\le C/r_D$.
We get
\[
\int_{2D}\chi^p w |\nabla u|^2
\le C\gamma\int_{2D}\chi^p w|\nabla u|^2
+p\int_{2D}\chi^{p-1}w |\nabla u|\,|u-[u]_{2D}|\,|\nabla\chi|.
\]
In view of Proposition \ref{prop:direct-necks}, we can assume $C\gamma<1/2$ and absorb the first term on the right hand side in the left hand side. Combining with a standard $\epsilon$-weighted Young's inequality and
\eqref{eq.elementary3} (with $\sigma=1$) we arrive at
\begin{align*}
&\int_{2D}\chi^p w |\nabla u|^2
\le C\int_{2D}\chi^{p-1} (\delta^{(n-2)/2}+\delta^{(p-2)/2}+|\nabla u|^{n-2}+|\nabla u|^{p-2}) |\nabla u|\,|u-[u]_{2D}|\,|\nabla\chi|\\
&\le C\int_{2D}\epsilon \chi^{p} (\delta^{(n-2)/2}|\nabla u|^2+\delta^{(p-2)/2}|\nabla u|^2+|\nabla u|^{n}+|\nabla u|^{p}) \\
&+C_\epsilon \int_{2D} (\chi^{p-2} |u-[u]_{2D}|^2|\nabla\chi|^2+\chi^{p-n} |u-[u]_{2D}|^n|\nabla\chi|^n+|u-[u]_{2D}|^p|\nabla\chi|^p).
\end{align*}
We can absorb the first term on the right hand side after using again \eqref{eq.elementary3} and choosing $\epsilon$ small enough; moreover, we can apply once again Young's inequality on the second term together with $\chi \le 1$ to deduce
\[
\int_{2D}\chi^p w |\nabla u|^2
\le C\int_{2D} \big(1+ |u-[u]_{2D}|^p|\nabla\chi|^p\big).
\]
Since $p<n+1<3n=(3n/4)^*$, the Sobolev--Poincar\'e and H\"older inequalities give
\begin{align*}
 \frac1{|D|}\int_D(1+|\nabla u|^p)
 &\le C\bigg(1+\frac1{|2D|}\int_{2D}\left|\frac{u-[u]_{2D}}{r_D}\right|^p\bigg)\\
 &\le C\bigg(1+\Big(\frac1{|2D|}\int_{2D}|\nabla u|^{3n/4}\Big)^{4p/(3n)}\bigg)\\
 &\le C\Big(\frac1{|2D|}\int_{2D}(1+|\nabla u|^p)^{3/4}\Big)^{4/3}.
\end{align*}
This reverse H\"older inequality holds for all $2D\subset 2B$, also with Euclidean averages after changing $C$. We apply \cite[Theorem~3.1 and Remark~3.2]{gia} on $2B$ to $(1+|\nabla u|^p)^{3/4}$ with exponents $1$ and $4/3$ and zero inhomogeneous term. After rescaling to the unit ball the constants are uniform. Thus, for some $\zeta>0$,
\[
 \Big(\frac1{|B|}\int_B(1+|\nabla u|^p)^{1+\zeta}\Big)^{1/(1+\zeta)}
 \le \frac C{|2B|}\int_{2B}(1+|\nabla u|^p).
\]
The embedding of $L^{n(1+\zeta)}$ in the Lorentz space $L^{n,1}$ on the unit ball,
followed by scaling, gives
\[
 \|\nabla u\|_{L^{n,1}(B)}
 \le Cr\Big(\frac1{|B|}\int_B (1+|\nabla u|^p)^{1+\zeta}\Big)^{1/(n(1+\zeta))}
 \le C(F_1+r^n)^{\frac{1}{n} }.
\]
Here we used $2B\subset A(r/2,2r)$ and $|\nabla u|^p\le pf$. Combining the estimate for $F_1$ with $r^n\le b^n2^{-nj}\le b\,\xi^j$, we get
\begin{align*}
&\|\nabla u\|_{L^{n,1}(B)}
 \le C(F_1+r^n)^{\frac{1}{n} } \le  C(\theta^{j-1}E_{p_k,\delta_k}(u_k;A)
+(p_k-n)+ b \xi^{j} )^{\frac{1}{n} }\\
&\le C(\theta^{\frac{j-1}{n} }E^{\frac{1}{n} }_{p_k,\delta_k}(u_k;A)
+(p_k-n)^{\frac{1}{n} }+ b^{\frac{1}{n} }  \xi^{\frac{j}{n} } )
\end{align*}
To sum these estimates, set
\[
 m(r):=\min\{\log_2(r/a),\log_2(b/r)\},\qquad J:=\lfloor L/(2\log 2)\rfloor .
\]
For $1\le j\le J$, the set where $j\le m(r)<j+1$ lies in the union of the two regions $2^ja\le r\le 2^{j+1}a$ and $2^{-j-1}b\le r\le 2^{-j}b$. By scaling, a uniformly bounded number of balls $B_{r/8}(x)$ with centres in the set suffices to cover it. Applying the estimate above with this $j$ and summing, we bound the $L^{n,1}$-norm on $\{m\ge1\}$ by
\[
C E_{p_k,\delta_k}(u_k;A)^{1/n}\sum_{j=1}^{J}\theta^{(j-1)/n}
+C J(p_k-n)^{1/n}
+C b^{1/n}\sum_{j=1}^{J}\xi^{j/n}.
\]
Both geometric sums are bounded independently of $J$, and $J\le C L$. On the two remaining annuli, where $m(r)<1$, the bound $|\nabla u|\le\gamma/r$ gives an $L^{n,1}$-norm at most $C\gamma$ by scaling. Altogether we arrive at
\[
 \|\nabla u_k\|_{L^{n,1}(A)}
 \le C\big(\gamma+ (E(b)-E(a))^{\frac{1}{n} }
+ b^{1/n}+(1+L)(p_k-n)^{\frac{1}{n} }\big)=\mathfrak{o}(1).
\]
This concludes the proof of $3.\Rightarrow2.$.
\medskip

For $2.\Rightarrow 1.$ we average the lengths of the images of the radial segments. By H\"older's inequality in Lorentz spaces this average is at most
\[
 C\int_A r^{1-n}|\nabla u_k|\dd\mu_g\le C\|\nabla u_k\|_{L^{n,1}(A)},
\]
since $r^{1-n}$ is uniformly bounded in $L^{n/(n-1),\infty}(A)$. Choose a segment whose image has at most this length. Any two points in $A$ can be joined using part of this segment and two spherical arcs whose images have total length at most $C\gamma$. This proves the implication.
\medskip

Finally, towards proving $1.\Rightarrow 3.$, let us assume that the diameter $d$ of the image is small. A non-constant
component at $\mathbf a$ or at some of its descendants, contains a body of positive limiting energy. In the coordinates of the vertex $\textbf{a}$, this body is contained in the inner ball $B_a$ for all $R$ and $k$
sufficiently large. Hence $E(s)\ge c>0$ for $s\ge a$, by \eqref{eq:scaling-exact}.
Put $s_1=ae^{L/3}$ and $s_2=ae^{2L/3}$. Integrating
\eqref{eq:radial-balance} against $\dd r/r$ from $s_1$ to $s_2$, dropping the positive term involving $\nabla_T u$ and using \eqref{eq.Hbound}, we get
\[
 c(p_k-n)L\le C(E(s_2)-E(s_1))+Cs_2 .
\]
Choose a cut-off function $\chi(r):=\eta(L^{-1}\log(r/a))$ equal to $1$ on $A(s_1,s_2)$, supported
between $S_1:=ae^{L/6}$ and $S_2:=ae^{5L/6}$, with $|\chi'|(r)\le C/(rL)$.
For a fixed point in the small image $z\in u_k(A)$, we test the system \eqref{eq.ELsystem} with $\chi^{p_k}(u_k-z)$, and absorb the non-linearity including $A_u$ since $d$ is small. As in $3.\Rightarrow2.$, Young's inequality and \eqref{eq.elementary3} give
\[
 E(s_2)-E(s_1)
 \le C\sum_{q\in\{2,n,p_k\}}d^q\int_{A(S_1,S_2)}|\nabla\chi|^q\dd\mu_g .
\]
For $q=n$ the integral is bounded by $CL^{1-n}$, which also takes care of the quadratic term when $n=2$. For $n>2$ the quadratic term is bounded by $Cd^2 L^{-2}S_2^{n-2}$, where $S_2=b e^{-L/6}$. Finally, $r^{n-p_k}\le a^{n-p_k}$ on the annulus, so
\[
 E(s_2)-E(s_1)\le C e^{-cL}+C d^nL^{1-n}+C a^{n-p_k}d^{p_k}L^{1-p_k}
 \le C e^{-cL}+C d^nL^{1-n}.
\]
Notice that we have also used the bound on the energy scale factors to ensure that $a^{n-p_k}\le C$, as well as the bound $L\ge1$. Since $s_2\le b e^{-L/3}$, we obtain
$(p_k-n) L^n\le C d^n+\mathfrak{o}_k(1)$ for fixed $R,\,\eta$, which together with $L/L_k\to1$, finishes the proof of $1.\Rightarrow 3.$ and of Proposition \ref{prop:rate5}.
\end{proof}

\begin{proof}[Proof of Theorem~\ref{th:scales-intro}]
Combining Lemma~\ref{lem:tree-extraction}, Theorem~\ref{th:weak5} and
Corollary~\ref{cor:normalization5} we obtain the convergence to a bubble tree along with both
formulas \eqref{eq:original-identity}, \eqref{eq:critical-identity} and the entropy criterion for the energy identities. We deduce the last assertion by applying
Proposition~\ref{prop:rate5} on every edge.
\end{proof}

\subsection{Selection of critical maps at min-max level}
\begin{corollary}[Energy identity for general targets]\label{cor.generaltarget}
The entropy condition \eqref{eq.entropy} gives
\eqref{eq:original-identity} and \eqref{eq:critical-identity} for every
closed target. For the smooth pointed families and paths with fixed smooth endpoints
in Section~\ref{sec:minmax}, suppose that the prescribed maps have
$D_n$-energy strictly below the limiting width $c$. For any sequence
$\delta_j\downarrow0$, $\delta_j>0$, after discarding finitely many terms one can choose $p_j\downarrow n$,
$p_j>n$, and critical maps at the corresponding widths satisfying
\eqref{eq.entropy}.
\end{corollary}
\begin{proof}
The first assertion comes from Corollary~\ref{cor:normalization5}. For the second, 
we adapt the argument in \cite{DML} based on Struwe's monotonicity trick (see \cite{Struwe}), giving further details on how to fix the prescribed maps.

Denote by $c_{p,\delta}$ the width of $E_{p,\delta}$ so that
$c\le c_{p,\delta}$.
Notice that for fixed $p>n$ a continuous family in $W^{1,p}$ can be
approximated uniformly in the Sobolev norm by smooth families: indeed, taking a smooth
partition of unity on the parameter space, we use local density of smooth functions valued in $\R^K$ remaining inside a tubular neighbourhood of $N$ by
Morrey's embedding, so we can project back to $N$. The same approximation strategy can be applied to a homotopy, if needed, also fixing a tubular neighbourhood of smooth prescribed maps. This
identifies the homotopy classes with smooth ones for all $p>n$. Testing on a fixed smooth near-minimizing
family now gives $c_{p,\delta}\to c$ as $(p,\delta)\to(n,0)$.

Fix $\delta>0$ small and let
\[
 J_{p,\delta}(v):=\int_M(1+(\delta+|\nabla v|^2)^{\frac{n}{2} })^{\frac{p}{n}}\dd\mu_g,
 \qquad
 b(p,\delta):=p c_{p,\delta}+\operatorname{Vol}_g(M)(1+\delta^{\frac{n}{2} })^{\frac{p}{n} }.
\]
Thus $b$ is the width for $J$. It is nondecreasing in $p$, since
$W^{1,p+h}\subset W^{1,p}$ preserves the class for $h>0$.
In the following we adapt the method in \cite{DML} to select the min-max sequence of the statement.

Choose $\eta>0$ so that all prescribed maps have $n$-energy below $c-3\eta$, hence also $E_{p,\delta}$-energy below $c-2\eta$ for parameters sufficiently close to
$(n,0)$. At a differentiability point $p$ of $b(\cdot,\delta)$ take
a family with maximum $J_{p+h,\delta}$ at most $b(p+h,\delta)+h^2$.
As in \cite{DML}, we can deform it in $W^{1,p}$ for time $\sqrt h$ by a descending locally
Lipschitz pseudo-gradient vector field $X_h$ of $W^{1,p}$-norm at most one, cut-off to be zero on
$\{ E_{p,\delta}\le c-2\eta\}$, verifying
\[
 dJ_{p,\delta}[X_h]\le-\tfrac12\|dJ_{p,\delta}\|
 \quad\text{if } E_{p,\delta}\ge c-\eta,\quad
\|dJ_{p,\delta}\|\ge\sqrt h .
\]
The deformation gives a homotopy fixing the prescribed maps, so the deformed family is admissible. Choose $v_h$ in the original family so that its trajectory ends at a value of $J_{p,\delta}$ at least $b(p,\delta)$. Its total loss is at most
$b(p+h,\delta)+h^2-b(p,\delta)=O(h)$, and it stays above the width.
Hence it contains a point $w_h$ with $\|dJ_{p,\delta}(w_h)\|=O(\sqrt h)$
and $J_{p,\delta}(w_h)=b(p,\delta)+O(h)$. By Palais--Smale these points
converge along a subsequence to a critical map $u$ at the width $b(p,\delta)$.
Since the speed is at most one, $\|v_h-w_h\|_{W^{1,p}}\le\sqrt h$. Hence $v_h\to u$ strongly in $W^{1,p}$ as well. By convexity of $s\mapsto J_{s,\delta}(v_h)$ we have
\[
 \partial_p J_{p,\delta}(v_h)\le
 \tfrac{J_{p+h,\delta}(v_h)-J_{p,\delta}(v_h)}h
 \le\partial_p b(p,\delta)+\mathfrak{o}(1).
\]
Passing to a further subsequence we have $\nabla v_h\to\nabla u$ a.e. Since the differentiated integrand is nonnegative, Fatou's lemma gives $\partial_p J_{p,\delta}(u)\le\partial_p b(p,\delta)$ at every such differentiability point $p$. As explained in \cite{DML}, the monotonicity of $b(\cdot,\delta)$ in $p$ makes its derivative integrable. Thus for each $\delta_j$
we can take $p_j$ arbitrarily close to $n$ with
$(p_j-n)\partial_p b(p_j,\delta_j)<1/j$. After expliciting $\partial_p J_{p,\delta}$, we conclude the proof of \eqref{eq.entropy}.
\end{proof}

\begin{corollary}[Finite slope of the width]\label{cor:slope}
For the families in Corollary~\ref{cor.generaltarget}, suppose that
the prescribed maps have energy strictly below $c$ and
\[
 \liminf_{t\searrow0}\tfrac{c_{n+t,0}-c}{t}<\infty .
\]
Then there is a regular $n$-harmonic map $u:M\to N$ with $D_n(u)=c$, arising as $C^{1,\alpha}$-limit of critical maps at the approximating widths.
\end{corollary}
\begin{proof}
Choose $t_j\searrow0$ with $c_{n+t_j,0}\le c+Ct_j$.
For fixed $t>0$, we can use the monotonicity in the parameter $\delta$ and a comparison on a smooth near-minimizing family, to show that $c_{n+t,\delta}\to c_{n+t,0}$ as $\delta\to0$.
Let us choose $\delta_j>0$ tending to zero with $c_{n+t_j,\delta_j}\le
c+(C+1)t_j$. Combining the assumed slope upper bound at $n+t_j$ with $c_{n+t_j/2,\delta_j}\ge c$ we deduce that the increase of
$b(\cdot,\delta_j)$ on $[n+t_j/2,n+t_j]$ is at most $C' t_j$.
At some differentiability point $p_j$ in that interval we have therefore
$\partial_p b(p_j,\delta_j)\le 3 C'$. At these differentiability points, the proof of Corollary~\ref{cor.generaltarget} gives critical maps $u_j$ at the corresponding widths with
\[
 \partial_p J_{p_j,\delta_j}(u_j)\le \partial_p b(p_j,\delta_j)\le 3C'.
\]
The integral in \eqref{eq:peak-log} equals $n\,\partial_p J_{p_j,\delta_j}(u_j)$, so we obtain a uniform bound on $\|\nabla u_j\|_\infty$. We can therefore apply the estimates of Subsection~\ref{sub:bubblingsetup} on a finite cover of $M$ by sufficiently small balls and obtain
$C^{1,\alpha}$-convergence along a subsequence, concluding the proof.
\end{proof}
In order to obtain stronger compactness results, for example in $C^{1,\alpha}$, we need to exclude the bubbling phenomenon. Let us recall \eqref{eq.threshold}:
\begin{equation*}
 \mathcal E_*^{(n)}(N,h)=\inf\{D_n(\omega):
 \omega:\Sph^n\to N\text{ is $C^{1,\alpha}$-regular, non-constant, and }n\text{-harmonic}\},
\end{equation*}
where the infimum of the empty set is $+\infty$.
Lemma~\ref{lem:bubblegap},
gives for all targets $N$ a constant $\varepsilon_3$ such that $\mathcal E_*^{(n)}(N,h) \ge \varepsilon_3>0$.

\begin{corollary}[Energy thresholds]\label{cor:threshold}
Under the hypotheses of Corollary~\ref{cor.generaltarget}, choose a subsequence with energy limit $c$ and base map $u_\infty$. If
\begin{equation}\label{eq:defect-threshold}
 c-D_n(u_\infty)<\mathcal E_*^{(n)}(N,h),
\end{equation}
then there are no non-constant bubbles and a further subsequence of $u_k$
converges to $u_\infty$ in $C^{1,\alpha}(M;N)$. In particular this holds if
$\limsup_k E_{p_k,\delta_k}(u_k)<\mathcal E_*^{(n)}(N,h)$. If
$\mathcal E_*^{(n)}(N,h)=+\infty$, there is no need to assume \eqref{eq:defect-threshold}.
\end{corollary}
\begin{proof}
Every bubble contributes at least $\mathcal E_*^{(n)}(N)$
to the energy identity, so this excludes the formation of bubbles under \eqref{eq:defect-threshold}. If
$\mathcal E_*^{(n)}(N)=+\infty$, no non-constant $n$-harmonic $n$-spheres can exist so we have $C^{1,\alpha}$-compactness directly.
\end{proof}

For compactness it suffices to bound the $n$-energies strictly below
the first bubble energy, even in the absence of an entropy bound.
\begin{proposition}[Compactness without entropy under bubble energy]\label{prop.compactnessbelow}
 Under the hypothesis of this Section, assume that the $n$-energiers of the regular solutions $u_k$ satisfy
\begin{equation}
\limsup_{k \rightarrow +\infty}   D_n(u_k;M) < \mathcal{E}_*^{(n)}(N,h).
\end{equation}
Then a subsequence of $u_k$ converges in $C^{1,\alpha}$, to an $n$-harmonic map $u_\infty:M \longrightarrow N$.
\end{proposition}
\begin{proof}

By \eqref{eq:weak-dir5} each non-constant component contributes
at least $\mathcal E_*^{(n)}(N,h)$ to the $n$-energy, since $\lambda_{\mathbf a}\ge1$.
Hence there are no bubbles. Lemma~\ref{lem:point-selection} excludes
unbounded gradients, and the local regularity estimates from Theorem \ref{th.epsilon} imply the claimed compactness.
\end{proof}

For harmonic maps from stratified $2$-spheres, Chen and Li~\cite[Theorem~1.1]{ChenLi} proved a corresponding finiteness result.
\begin{corollary}[Finiteness of homotopy classes]\label{cor:classes}
For any $(M^n,g)$, $(N,h)$, $n\ge2$, and any $\Lambda<\infty$,
only finitely many free homotopy classes of maps from $M$ to $N$ contain
a regular $n$-harmonic map of $n$-energy at most $\Lambda$.
\end{corollary}
\begin{proof}
Consider a sequence $(u_k)$ of regular $n$-harmonic maps from $M$ to $N$. From Theorem \ref{th:scales-intro} we can extract a subsequence converging to a bubble tree and satisfying the no-neck property, since $p_k-n\equiv 0$ implies \eqref{eq:intro-length}. We are going to show in several steps that, after possibly taking a further subsequence, the
free homotopy class determined by $u_k$ is eventually constant.

Firstly, we claim that at every attachment point, the maps associated to the corresponding parent and child vertices have the same limiting value. Let us denote the child map by $\omega_{\textbf{a}}$, the parent map by $\omega_{\pi(\textbf{a})}$, and the attachment point in the parent component by $q$. In the rescaled parent coordinates, the outer boundary of the neck is the sphere $\partial B_\eta$, which approaches $q$. In the rescaled child coordinates, the inner boundary of the neck is the sphere $\partial B_R$, which approaches the point $\infty$. For fixed $\eta$ and $R$, from the local regular convergence on the bodies, we get that the images of $u_k$ of these two boundaries converge uniformly to those of the corresponding limiting maps $\omega_{\textbf{a}}$ and $\omega_{\pi(\textbf{a})}$. Now in the limits $R\rightarrow+\infty$ and $\eta \searrow0$, these two boundary images converge to $\omega_{\textbf{a}}(\infty)$ and $\omega_{\pi(\textbf{a})}(q)$, respectively. The distance between these two points is bounded by the diameter of the image of the neck up to an error $\mathfrak{o}(1)$, hence we get $\omega_{\textbf{a}}(\infty)=\omega_{\pi(\textbf{a})}(q)=:z$ as claimed.

Next, we are going to glue the limiting maps to obtain a map homotopic to $u_k$. By continuity, we know that $\omega_{\pi(\textbf{a})}$ is uniformly close to $z$ near $q$, and $\omega_{\textbf{a}}$ is uniformly close to $z$ outside a large ball in $\R^n$. Using normal coordinates in the target centered at $z\in N$, we can cut-off radially both maps so that the parent map hat $\omega_{\pi(\textbf{a})}$ is constantly equal to $z$ near $q$, and the child map $\omega_{\textbf{a}}$ is constantly equal to $z$ near infinity. These local cut-off maps can be constructed arbitrarily close in $C^0$ to the original maps $u_k$. Working from the root upwards the entire tree, we modify this way each parent map near the attachment point, and glue it to the modified child map inside the neck, where they are constant and equal to $z$. This construction allows us to define global continuous maps $v_k$. On the bodies, $v_k$ is close to $u_k$ by local uniform convergence. On the neck, we know $v_k \equiv z$, and its image through $u_k$ must be close to $z$, because the image of one boundary point is close to $z$ and, at the same time, the image of the  neck has small diameter. In particular, for all sufficiently large $k$ we get
\[
\sup_{x\in M}d_N\bigl(u_k(x),v_k(x)\bigr)<\operatorname{inj}(N).
\]
We can therefore join $u_k(x)$ to $v_k(x)$ by the unique short geodesic between them, obtaining a homotopy between $u_k$ and $v_k$, as claimed.

To see independence of $k$, let us focus on a fixed parent component $\pi(\textbf{a})\in T$. For each of its child, the gluing ball in the procedure above lies inside a neighborhood on which the modified parent map is constant. Within that constancy neighborhood, we can move the center of the ball to the attachment point and change its radius to a fixed small positive radius. Carrying the child map along with its gluing ball along this deformation, we obtain a homotopy because the deformation takes place inside the constancy region. Since distinct children have disjoint attachments points, we can choose their respective gluing balls, so that these deformations can be performed independently.

As before, we perform these homotopy from the root vertex upwards to define new maps $w_k$ homotopic $u_k$. At the root, we get a map $w$ from $M$ to $N$ such that
\[
u_k\simeq v_k\simeq w_k\simeq w\qquad\text{for all sufficiently large }k.
\]
Therefore, we have showed that the maps $u_k$'s determine a constant free homotopy class for all $k$ large enough.

Finally, if there were infinitely many distinct free homotopy classes as by the statement, we could pick a regular
$n$-harmonic representative $u_k$ of $n$-energy at most $\Lambda$ in each of them. Then we could apply Theorem~\ref{th:scales-intro}
with $p_k=n$, $\delta_k=0$ to deduce the no-neck property on a subsequence of them converging to a bubble tree, and obtain a
contradiction by what we have shown above.
\end{proof}

\section{Refined results for homogeneous targets}\label{sec:energy}

Throughout this Section we are going to assume that the target manifold $(N,h)$ is Riemannian homogeneous.
\subsection{A polynomial bound for the gradient}
\begin{proposition}\label{prop:scale-one}
There exists $P_2 \in (n,+\infty)$ depending only on $(M,g)$ and $(N,h)$ such that the following statement holds. For any $p\in(n,P_2]$ and $\delta\in [0,1]$, let $u$ be a regular critical point of
$E_{p,\delta}$ with $D_n(u)\le\Lambda$. Then there are $C,\, A<\infty$ depending only
on $(M,g)$, $(N,h)$ and $\Lambda$ such that
\begin{equation}\label{eq.polynomialsection6}
1+\|\nabla u\|_\infty\le C(p-n)^{-A}.  
\end{equation}
\end{proposition}
\begin{proof}
Set $Q:=\max_M|\nabla u|$. It suffices to consider large $Q$. Choose $P_2<n+1$ close enough to $n$ for the estimates in Section~5.1, including $n=2$ and $\delta=0$.
We center the balls at a maximum point $x_0$ of $|\nabla u|$. As in the proof of Proposition~\ref{prop:auto-energy}, rescaling by $Q^{-1}$ gives $|\nabla u|\ge Q/2$ on $B_{c/Q}$. Since $pf\ge|\nabla u|^p$, we get $E(Q^{-1})\ge cQ^{p-n}$. By \eqref{eq:stress5},
\[
 (p-n)E(t)=t\int_{\partial B_t}(w|\partial_r u|^2-f)\dd S_g-H(t)+\mathcal O(t^2 E(t)).
\]
Integrating against $\dd t/t$ from $Q^{-1}$ to $r_*/2$, we obtain by \eqref{eq.Hbound}, the coarea formula and Lemma~\ref{lem:comparison}
\[
 (p-n)Q^{p-n}\log(r_*Q/2)\le C(1+E_{p,\delta}(u;M))\le C Q^{p-n},
\]
where we used \eqref{eq:growth} and $D_n(u)\le\Lambda$. Thus $Q^{p-n}+E_{p,\delta}(u;M)\le C$.

Fix a small $\gamma>0$. Take $r_j=5^j/Q$, $j\ge0$, with $10r_j\le r_*$. By the estimates of Section~5.1 there exists $\varepsilon>0$, independent of $j,p,\delta$, such that
\[
 D_n(u;A(r_j/2,10r_j))<\varepsilon \quad\Longrightarrow\quad \|\nabla u\|_{\mathfrak B(A(r_j,5r_j))}\le\gamma.
\]
Indeed, after rescaling, we interpolate the uniform H\"older bound for the gradient on the smaller annulus with the $L^n$-bound $(n\varepsilon)^{1/n}$.
Since $20<5^2$, the enlarged annuli have multiplicity at most two. Thus at most $2\Lambda/\varepsilon$ indices fail the energy bound, leaving $\ell\ge c\log Q-C$ consecutive indices for which it holds. If $a$ is the first of these radii and $b=5^\ell a$, continuity gives the same gradient bound throughout $A(a,b)$.
By Theorems~\ref{th.homogeneousdiameter} and~\ref{thm:geodesic},
\[
 \diam_N u(A(a,b))\le C\Phi(\gamma,b^{p-n} E_{p,\delta}(u;A(a,b))).
\]
For homogeneous targets both proofs apply to $C^1$ solutions. Indeed, testing with $\zeta X_j(u)$ gives $\Div J_j=0$ weakly, and radial cut-offs yield \eqref{eq:gflux} on every sphere by continuity of $J_j$.
Since $b^{p-n} E_{p,\delta}(u;A(a,b))$ is uniformly bounded, we can choose $\gamma$ so small that Lemma~\ref{lem:full} applies.

Let $F_i$ be the integral of $\mathfrak e$ on $A_i:=A(5^ia,5^{-i}b)$.
We choose cut-off functions $\chi_i$ equal to one on $A_{i+1}$, zero at the boundary of $A_i$, and linear in $\log r$ in between. By \eqref{eq:gcutoff2}, we have $F_{i+1}\le C(F_i-F_{i+1})$.
Since $F_0\le C$, iteration gives $F_J\le C\theta^J$ for $J:=\lfloor\ell/3\rfloor$ and some
$\theta<1$. As $(\ell-2J)\log 5\ge\log 5$, averaging with respect to $\dd t/t$ gives $t\in(5^Ja,5^{-J}b)$ with $t\int_{\partial B_t}\mathfrak e\dd S_g\le C\theta^J$. Since
$Q^{-1}\le t\le 5^{-J}b$, the identity above and \eqref{eq.Hbound} give
\[
 c(p-n)\le (p-n) E(t)\le
 t\int_{\partial B_t}\mathfrak e\dd S_g+Ct+Ct^2 E(t) \le C(\theta^J+5^{-J}).
\]
Since $J\ge c\log Q-C$, this yields $p-n\le C Q^{-c}$, proving \eqref{eq.polynomialsection6}.
\end{proof}

\subsection{Proof of Theorem \ref{th.bubblinghomogeneous} and consequences}
\begin{proof}[Proof of Theorem~\ref{th.bubblinghomogeneous}]

For $p_k>n$, we can apply Proposition~\ref{prop:scale-one} to deduce the strong null-entropy condition expressed in
\eqref{eq:max-entropy5}. Whenever $p_k=n$, the same condition is satisfied automatically. Thus in both cases, we use Corollary~\ref{cor:normalization5} to show that the energy identities \eqref{eq.identities} hold. We obtain the polynomial bound \eqref{eq:poly-gradient} from Proposition~\ref{prop:scale-one}. It remains to check the no-neck property. On a non-constant component we must have
$\rho_{\mathbf a,k}\|\nabla u_k\|_\infty\ge c_{\mathbf a}>0$
for large $k$, so for $p_k>n$ the polynomial bound gives
\[
0\le (p_k-n)^{1/n}\log(1/\rho_{\mathbf a,k})\le (p_k-n)^{1/n} \log(\|\nabla u_k\|_\infty/c_{\textbf{a} } ) \le (p_k-n)^{1/n} \log(C (p_k-n)^{-A} ) \to0.
\]
For $p_k=n$ the left hand side in \eqref{eq:intro-length} is zero. Thus \eqref{eq:intro-length} holds along the whole sequence. From Theorem~\ref{th:scales-intro} we get the no-neck property, concluding the proof.
\end{proof}

\begin{corollary}[Compactness for homogeneous targets]
\label{cor:minmax}
For $N$  homogeneous, suppose that $p_k\searrow n$, $\delta_k\searrow0$, and that $u_k$ are  regular solutions to \eqref{eq.ELsystem} with respect to the parameters $(p_k,\delta_k)$, satisfying
\[
 E_{p_k,\delta_k}(u_k)=c_k,\qquad \sup_k c_k<\infty.
\]
After possibly passing to a subsequence, $c_k\to c$, and there are a base map $u_\infty$ and
finitely many bubbles $\omega_{\textbf{a}}$ verifying the energy identity
\begin{equation}\label{eq:minmax-limit}
c=D_n(u_\infty)+\sum_{\textbf{a}\ne0}D_n(\omega_{\textbf{a}}).
\end{equation}
The no-neck property holds along the sequence. Finally, under the bound \eqref{eq:defect-threshold} from Corollary \ref{cor:threshold} which we recall below
\[
c-D_n(u_\infty)<\mathcal{E}_*^{(n)}(N,h),
\]
there are no non-constant bubbles and a further subsequence of $u_k$ converges to $u_\infty$ in $C^{1,\alpha}$. If $\mathcal{E}_*^{(n)}(N,h)=+\infty$, all sequences $(u_k)$ of solutions to \eqref{eq.ELsystem} with uniformly bounded energy is compact in $C^{1,\alpha}$.
\end{corollary}

\section{Min-max constructions}\label{sec:minmax}
In this Section, we develop min-max construction for $n$-harmonic maps, building upon the theory so far developed, in particular Corollaries \ref{cor.generaltarget} and \ref{cor:threshold} and Proposition \ref{prop.compactnessbelow}. The min-max procedures set below the bubbling threshold rely on the regularity theory
and the topology of mapping spaces, while the calibrated min-max procedures, exceeding this threshold, use the energy identity to detect a non-minimizing maps in the bubble tree. For the highly symmetric
examples in Subsection \ref{sub.abovebubble}, some critical maps can also be written down explicitly (they correspond to totally geodesic embeddings); the point of the
min-max method is the permanence of non-minimizing $n$-harmonic maps under suitably perturbations of the target.

\subsection{Multi-parameter min-max procedures avoiding bubbling}
\label{sub:higherparameter}\label{sub:oneparameter}

In this subsection we consider min-max families with parameter space $\Sph^\ell$,
for $\ell\geq1$ and $n\geq3$. We give below an explicit one-parameter
construction for a round spherical target, which applies also when $n=2$.
For some $y_0\in N$, let $Y_0:=W^{1,p}_{y_0}(M,N)$ be the connected component
of the constant maps, based at the constant map with value $y_0$, and let
$\iota:N\to Y_0$ be the natural embedding, defined by
\[
 \iota(y)(x):=y,\qquad x\in M,\quad y\in N.
\]
For any fixed $\ell\geq1$, we consider a pointed homotopy class
$\gamma\in\pi_\ell(Y_0,y_0)$ such that
\begin{equation}\label{eq.topological}
 \gamma\notin\operatorname{Im}\bigl(\iota_*:\pi_\ell(N,y_0)
                  \longrightarrow\pi_\ell(Y_0,y_0)\bigr).
\end{equation}
The evaluation map at any fixed $x_0\in M$ satisfies
$\operatorname{ev}_{x_0}\circ\iota=\operatorname{id}_N$. Hence a non-zero
class in $\ker(\operatorname{ev}_{x_0})_*$ automatically satisfies
\eqref{eq.topological}. For general $N$ and $\ell$, merely requiring
$\gamma\neq0$ would allow a non-trivial pointed $\Sph^\ell$-family of
constant maps.

\begin{remark}\label{rem.contractibility}
Let us highlight the difference between \eqref{eq.topological} and the
topological condition on the pointed mapping space $\Omega(M,N)$ assumed
in \cite{DML,MMS}. Condition \eqref{eq.topological} detects non-trivial
higher homotopy of the component $\Omega_0(M,N)$ of the constant pointed
map, independently of the other components of $\Omega(M,N)$. In particular,
it implies the non-contractibility of $\Omega(M,N)$ assumed in \cite{DML}.
The converse, for some $\ell\geq1$, holds when $\Omega(M,N)$ is connected,
as one can see from the evaluation fibration with its constant-map section,
but can fail when $\Omega(M,N)$ is disconnected.
\end{remark}

\begin{proposition}[General min-max without bubbling]\label{prop.sphereminmax}
In the situation described above, suppose that a smooth pointed family
$\Phi:\Sph^\ell\times M^n\to N$ defines an $\Sph^\ell$-homotopy class
$\Gamma_p:=[\Phi]_p$ in $W^{1,p}(M;N)$ satisfying \eqref{eq.topological}, and
\[
 B:=\max_{t\in\Sph^\ell}D_n(\Phi_t)<E_*^{(n)}(N,h).
\]
Then for $n<p<P_0$ and $0<\delta\leq1$ the associated min-max levels
\[
 c_{p,\delta}:=\inf_{\Psi\in\Gamma_p}\max_{t\in\Sph^\ell}E_{p,\delta}(\Psi_t)
\]
are positive and attained by non-constant smooth critical maps in $Y_0$.
For every choice of sequences $p_j\searrow n$, $\delta_j\searrow0$ and of
corresponding min-max critical maps in $Y_0$, a subsequence converges in
$C^{1,\alpha}$ to a non-constant null-homotopic $n$-harmonic map
$u_\infty:M\to N$, with
\[
 0<D_n(u_\infty)=c_n(\gamma):=
 \inf_{\Psi\in\Gamma_\infty}\max_{t\in\Sph^\ell}D_n(\Psi_t)
 =\lim_{j\to\infty}c_{p_j,\delta_j}\leq B,
\]
where $\Gamma_\infty$ consists of the smooth pointed families smoothly
homotopic to $\Phi$.
\end{proposition}

\begin{proof}
For fixed $p>n$, Morrey's inequality and the $p$-growth of the energy give
\[
 \operatorname{osc}u\leq C_{M,g,p}\|\nabla u\|_{L^p}
 \leq C E_{p,\delta}(u)^{1/p},
\]
where the oscillation is taken in the ambient Euclidean space.
Thus, if a family $\Psi$ has sufficiently small maximal energy, each
$\Psi_t(M)$ is contained in a normal ball about $\Psi_t(x_0)$. The homotopy
\[
 H(s,t,x)=\exp_{\Psi_t(x_0)}
       \bigl((1-s)\exp_{\Psi_t(x_0)}^{-1}\Psi_t(x)\bigr)
\]
deforms $\Psi$ to the family of constant maps $t\mapsto\iota(\Psi_t(x_0))$.
It is continuous in $W^{1,p}$ and fixes the prescribed parameter basepoint.
This would contradict \eqref{eq.topological}, so $c_{p,\delta}>0$.
Applying the Palais--Smale theory as in \cite{DML} on $Y_0$, with the
deformations equal to the identity near zero energy, gives a smooth
critical map $u_{p,\delta}\in Y_0$ at the width. It is non-constant, and
Corollary~\ref{cor.gapsolutions} gives a uniform positive lower bound for
$D_n(u_{p,\delta})$.

As in the proof of Corollary~\ref{cor.generaltarget}, relative smoothing
of families and homotopies identifies their smooth representatives for
different $p>n$. Since $D_n\leq E_{p,\delta}$, we obtain
$c_n(\gamma)\leq c_{p,\delta}$. Conversely, given $\varepsilon>0$, choose a
smooth family $\Psi\in\Gamma_\infty$ such that
$\max_tD_n(\Psi_t)\leq c_n(\gamma)+\varepsilon$.
Its spatial gradients are uniformly bounded on $\Sph^\ell\times M$, so
uniform convergence of the densities on bounded gradient intervals gives
\[
 \limsup_{j\to\infty}c_{p_j,\delta_j}
 \leq\lim_{j\to\infty}\max_t E_{p_j,\delta_j}(\Psi_t)
 =\max_tD_n(\Psi_t)\leq c_n(\gamma)+\varepsilon .
\]
Letting $\varepsilon\searrow0$ gives convergence of the widths. Now
$\limsup_j D_n(u_{p_j,\delta_j})\leq c_n(\gamma)\leq B<E_*^{(n)}(N,h)$,
so Proposition~\ref{prop.compactnessbelow} gives subsequential
$C^{1,\alpha}$-convergence without bubbling. The limit is null-homotopic
by uniform convergence, and
$D_n(u_\infty)=\lim_j E_{p_j,\delta_j}(u_{p_j,\delta_j})=c_n(\gamma)>0$.
\end{proof}

\begin{remark}[An explicit loop for the round sphere]\label{prop:circle-minmax}
Let $n\geq2$, $k\geq1$, and let $q:M\to\Sph^k$ be smooth with
$q_*:\pi_k(M)\to\pi_k(\Sph^k)\cong\mathbb Z$ non-zero. For $\ell=1$ and
$N=\Sph^{k+1}$, the strict upper bound we need is simply
\begin{equation}\label{eq:circle-threshold}
 D_n(q)=\frac{1}{n}\int_M|\nabla q|_g^n\,\dd\mu_g
       <E_*^{(n)}(\Sph^{k+1},g_{\Sph^{k+1}}).
\end{equation}
Indeed, let $\mathsf N,\mathsf S$ be the north and south poles and choose
a smooth $\zeta:[0,1/2]\to[0,\pi]$, strictly increasing in the interior,
onto and flat at both endpoints. Identifying $\Sph^1$ with $[0,1]/{\sim}$, we
set
\[
 F(t,s)=(\sin\zeta(t)\,s,\cos\zeta(t)),\qquad
 (t,s)\in[0,1/2]\times\Sph^k .
\]
On $[1/2,1]$ let $F(t,\cdot)$ follow a smooth path of constant maps from
$\mathsf S$ back to $\mathsf N$, again flat at both endpoints.
Then $F:\Sph^1\times\Sph^k\to\Sph^{k+1}$ has degree one, after choosing
the orientation: indeed, a regular value not belonging to the path from $\mathsf S$ back to $\mathsf N$ must have a
single preimage in the first half. The family $\Phi_t(x)=F(t,q(x))$ is a
pointed loop based at $\mathsf N$. Choose a smooth $r:\Sph^k\to M$ with
$\deg(q\circ r)=a\neq0$. The restricted map
\[
(t,s)\longmapsto\Phi_t(r(s))
   =F\bigl(t,(q\circ r)(s)\bigr)
\]
has degree $a$. Moreover, a contraction of $\Phi$ in $W^{1,p}$ would give, by the
embedding into $C^0$, a homotopy of this map to a constant, in contradiction with its non-zero degree. Since $\pi_1(\Sph^{k+1})=0$, we have verified the topological condition \eqref{eq.topological}.

On the first half of the loop $|\nabla\Phi_t|_g=\sin\zeta(t)|\nabla q|_g$,
and on the return path $\nabla\Phi_t=0$. Since the density is increasing
and $\zeta(t)=\pi/2$ for some $t$, we have the exact upper bound
\begin{equation}\label{eq:circle-upper}
 c_{p,\delta}\leq\max_{t\in\Sph^1}E_{p,\delta}(\Phi_t)
 =\int_M f_{p,\delta}(|\nabla q|_g^2)\,\dd\mu_g
 \longrightarrow D_n(q)\qquad\text{as }(p,\delta)\to(n,0).
\end{equation}
In particular $B=\max_tD_n(\Phi_t)=D_n(q)$. Under
\eqref{eq:circle-threshold} the construction therefore gives
$0<D_n(u_\infty)=c_n(\gamma)\leq D_n(q)$, with the convergence stated in
Proposition~\ref{prop.sphereminmax}. For $n=2$ the same proof uses the
surface small-energy estimates recalled in Section~\ref{sec:bubbling}.
\end{remark}

\paragraph{Homotopically non-trivial domain manifolds.}
Let $\ell\geq2$. Suppose there are based maps $q:M\to\Sph^k$ and
$r:\Sph^k\to M$, taken smooth, and a class $\gamma\in\pi_{\ell+k}(N,y_0)$
such that
\begin{equation}
 \deg(q\circ r)=a\neq0,\qquad a\cdot\gamma\neq0.
\end{equation}
Represent $\gamma$ on the smash product
$\Sph^\ell\wedge\Sph^k=(\Sph^\ell\times\Sph^k)/
(\Sph^\ell\vee\Sph^k)\cong\Sph^{\ell+k}$. Its pullback gives a map
$F:\Sph^\ell\times\Sph^k\to N$, which can be chosen smooth and constant
on a neighborhood of the wedge. Set $\Phi(t,x)=F(t,q(x))$, so that
$\Phi(\cdot,x_0)=y_0$ at the basepoint of $M$.
Restricting along $r$ gives the class $a\cdot\gamma$ in
$\pi_\ell(\operatorname{Map}_*(\Sph^k,N),y_0)\cong\pi_{\ell+k}(N,y_0)$.
The evaluation fibration has a section given by the constant maps, so the
inclusion of the based fiber induces an injection on $\pi_\ell$.
The restriction thus remains non-zero in the free mapping space. A
contraction of $\Phi$ would restrict along $r$ to a contraction there.
Since $(\operatorname{ev}_{x_0})_*[\Phi]=0$, the family satisfies
\eqref{eq.topological}. This argument also applies for $\ell=1$.

Define $L_F:=\max_{(t,s)}\|\nabla_s F(t,s)\|$. By the chain rule,
\[
 |\nabla_x\Phi_t|\leq c_n L_F|\nabla q|,\qquad
 \max_t D_n(\Phi_t)\leq c_n L_F^n D_n(q),
\]
where $c_n$ denotes a dimensional constant. In order to apply
Proposition~\ref{prop.sphereminmax}, it therefore suffices that
\begin{equation}\label{eq.qbound}
 D_n(q)<(c_n L_F^n)^{-1}E_*^{(n)}(N,h).
\end{equation}

\begin{remark}
For $N=\Sph^{\ell+k}$ we can take $\gamma$ to be the degree-one generator
of $\pi_{\ell+k}(\Sph^{\ell+k})\cong\mathbb Z$, so that $a\cdot\gamma\neq0$
automatically. For $\ell=1$ the preceding explicit loop gives the sharper
bound \eqref{eq:circle-upper}. In general, $\pi_{\ell+k}(N)\neq0$ and
$q_*\neq0$ alone do not suffice. For example, take $\ell=3$, $k=1$,
$N=\Sph^3$, $M=\Sph^1\times\Sph^{n-1}$, and $q(z,y)=z^2$. The
degree-two map on the circle multiplies the generator of
$\pi_4(\Sph^3)\cong\mathbb Z/2$ by two, so the resulting family is
null-homotopic. Taking instead $M=\Sph^k$ and $q=r=\operatorname{id}$
gives $a=1$, and the condition on $\gamma$ reduces to finding
$0\neq\gamma\in\pi_{\ell+k}(N)$, as in \cite{DML}.
\end{remark}

\paragraph{Thin sphere products.}
Take $M=P^{k_1}\times Q^{k_2}\times\Sph^k$, where $n=k+k_1+k_2$,
$k,k_1\geq1$ and $k_2\geq0$, endowed with the metric
$g_\varepsilon=\varepsilon^2g_P+g_Q+g_{\Sph^k}$. The projection
$q=\pi_{\Sph^k}$ admits a section and satisfies
\[
 |\nabla q|_{g_\varepsilon}=\sqrt{k},\qquad
 D_n(q)=\frac{\alpha_k k^{n/2}}{n}\,\varepsilon^{k_1}
              \operatorname{Vol}_{g_P}(P)\operatorname{Vol}_{g_Q}(Q),
\]
where $\alpha_k=\operatorname{Vol}(\Sph^k)$. For $\varepsilon$ small,
\eqref{eq:circle-threshold} gives a non-constant null-homotopic
$n$-harmonic map from $M$ to $\Sph^{k+1}$. The same choice of
$\varepsilon$ works for every unit-volume factor $(Q,g_Q)$ of the given
dimension.

\paragraph{Small fiber bundles over the $k$-sphere.}
Let $F\hookrightarrow M\xrightarrow{q}\Sph^k$ be a smooth bundle,
$1\leq k<n$, with closed connected fiber of dimension $n-k$. Choose a
horizontal distribution, a smooth metric $g_V$ on the vertical bundle,
and put $g_\varepsilon=q^*g_{\Sph^k}+\varepsilon^2g_V$, extending $g_V$
by zero on the horizontal distribution. Then
\[
 |\nabla q|=\sqrt{k},\qquad
 \dd\mu_{g_\varepsilon}=\varepsilon^{n-k}\dd\mu_{g_1},\qquad
 D_n(q)=\frac{k^{n/2}}{n}\,\varepsilon^{n-k}\operatorname{Vol}_{g_1}(M).
\]
The homotopy exact sequence of the bundle (see \cite[Theorem~4.41]{hat})
gives
\[
 \pi_k(M)\xrightarrow{q_*}\pi_k(\Sph^k)\xrightarrow{\partial}\pi_{k-1}(F).
\]
For $k\geq2$, if $\pi_{k-1}(F)$ is finite, then $\ker\partial$ contains
a non-zero integer $a$. By exactness there is a based map $r:\Sph^k\to M$
with $\deg(q\circ r)=a$. For $k=1$, connectedness of the fiber gives
surjectivity of $q_*$, so we may take $a=1$. In particular, the explicit
spherical loop applies to all such bundles for sufficiently small fixed
$\varepsilon$.

More generally, suppose $a\in\operatorname{Im}q_*$ and there is a class
$\gamma\in\pi_{\ell+k}(N,y_0)$ with $a\cdot\gamma\neq0$. With the
smash-product representative above, we have
\[
 \max_tD_n(\Phi_t)\leq B_\varepsilon:=
 \frac{c_n L_F^n k^{n/2}}{n}\,\varepsilon^{n-k}\operatorname{Vol}_{g_1}(M).
\]
For $\varepsilon$ small enough, Proposition~\ref{prop.sphereminmax}
therefore gives a non-constant null-homotopic $n$-harmonic map from $M$ to $N$.

Finally, we can take the product of such a fiber bundle with any closed
unit-volume manifold $(Q,g_Q)$. For the product domain we construct
$d$-harmonic maps, where $d=\dim M+\dim Q$. A map lifted from $M$ has
$d$-energy $\operatorname{Vol}(Q)D_d(v;M)$, and the threshold is
$E_*^{(d)}(N,h)$. Thus for each fixed $d$ the same choice of $\varepsilon$
works for every unit-volume factor of dimension $d-\dim M$: the lifted
family has the same maximal $d$-energy, and restriction to
$M\times\{q_0\}$ recovers the original family. Every family $\Psi$ in the
product class is homotopic to the lifted family, so $q\mapsto\Psi_t(x,q)$
is null-homotopic for every $t\in\Sph^\ell$ and $x\in M$. The critical
map likewise has null-homotopic sections $q\mapsto u_\infty(x,q)$,
although it may be non-constant in $q$.

\paragraph{Stability under perturbations of the metric.}
If $(1-\eta)g\leq\widehat g\leq(1+\eta)g$ with $0<\eta<1$, then
\[
 D_n^{\widehat g}(q)\leq
 \left(\frac{1+\eta}{1-\eta}\right)^{n/2}D_n^g(q).
\]
Indeed, $|\nabla q|_{\widehat g}^2\leq(1-\eta)^{-1}|\nabla q|_g^2$
and $\dd\mu_{\widehat g}\leq(1+\eta)^{n/2}\dd\mu_g$. Therefore, either
strict inequality \eqref{eq:circle-threshold} or \eqref{eq.qbound}
persists for all sufficiently small $\eta$, if it holds for $g$.

\subsection{Calibrated min-max procedure above the first bubble energy}\label{sub.abovebubble}
In this Subsection, we describe a construction of non-minimizing $n$-harmonic maps through min-max problems exceeding the first bubbling threshold, relying on the energy identity. This construction allows bubbling, and there is no guarantee that the map constructed is not a bubble. However, all these examples are found in calibrated targets, where we can at least exclude their minimality.

\paragraph{Calibrated products}
\label{cm:two-wells}
Let $b_n:=n^{\frac{n-2}{2} } \alpha_n$ be the $n$-energy of the standard embedding of the round $n$-sphere. Consider the target $N:=\Sph^n \times \Sph^1$ endowed with the metric $h:=dt^2+f(t)^2g_{\Sph^n}$, where $t\in\R/(2\pi\mathbb{Z})$ and $f$ is smooth, satisfying
\begin{equation}\label{eq.twowell}
 f\ge1,\qquad f^{-1}(1)=\{0,\pi\},\qquad \max_{\Sph^1} f^n<2.
\end{equation}
For example, we may take
$f(t)=1+(2^{1/(2n)}-1)\sin^2(t)$.
Let $\pi:N\to\mathbb S^n$ be the projection on the first factor, and define
\begin{equation}\label{eq.calibration}
 \Omega:=\pi^*(d\mu_{g_{\mathbb S^n}}),
 \qquad d(u):=\deg(\pi\circ u).
\end{equation}
The $n$-form $\Omega$ is closed and has co-mass in the slice $t$ equal to $f^{-n}(t)\le1$.
The arithmetic-geometric mean inequality yields, for any map $u:M \longrightarrow N$, where the domain $M^n$ is a closed and oriented $n$-manifold, the following bounds
\begin{equation}\label{eq.degreebound}
|d(u)|\alpha_n=\left|\int_M u^*\Omega\right|
 \le n^{-n/2}\int_M|\nabla u|^n
 \Longrightarrow D_n(u)\ge |d(u)|b_n.
\end{equation}
For maps from $\Sph^n$, the integer $d$ classifies the homotopy
class, since $\pi_n(N)\simeq\mathbb Z$. Moreover,
\begin{equation}\label{eq.degreeinf}
\inf_{d(u)=d}D_n(u)=|d|b_n.
\end{equation}
Indeed, the reverse inequality of \eqref{eq.degreebound} is obtained by placing $|d|$ truncated and concentrated
conformal spheres, all of the same degree $\pm 1$, valued into the minimizing
slice $t=0$, in disjoint domain balls, with infinitesimal error due to the truncation, by the standard bubble insertion construction. Indeed, a degree-$\pm 1$ conformal map on a Euclidean
ball can be cut off near its boundary with arbitrarily small additional $n$-energy; placing $|d|$ such maps (choosing $\pm 1$ according to $sign(d)$) in pairwise disjoint balls
gives an admissible degree-$d$ sequence of maps whose $n$-energy is tending to $|d| b_n$. Every map minimizing in its homotopy class, if it exists, must have $n$-energy an integer multiple of $b_n$. 

By construction, the two maps $i_0(x)=(x,0)$ and $i_1(x)=(x,\pi)$ have energy $b_n$.
Let $\Gamma$ be the set of all smooth paths joining them, and set
\begin{equation}\label{eq.width} c:=\inf_{\Phi\in\Gamma}\max_{s\in[0,1]}D_n(\Phi_s).
\end{equation}
The next Lemma places the width \eqref{eq.width} strictly between two consecutive possible sums of minimal energies in connecting paths, and is the main reason why we consider this particular class of targets. Its proof relies on a calibration and barrier argument, see also \cite{HL}.
\begin{lemma}\label{lem.barrier}
There is $\eta>0$ such that
\begin{equation}\label{eq.widthbound}
 b_n+\eta\le c\le b_n\max f^n<2b_n.
\end{equation}
\end{lemma}
\begin{proof}
For a smooth degree $d(u)=1$ map $u:M \longrightarrow N$, let $T_u:=u_\#[M]$ be its associated push-forward current. This is an integral cycle and by arithmetic-geometric inequality we have
\begin{equation}\label{eq.currentestimate}
 T_u(\Omega)=\int_{u_\#[M]} \Omega=\int_M u^* \Omega=\alpha_n,\qquad
 \mathbf M(T_u)\le \int_M \sqrt{det(u^* h)} \le n^{1-n/2}D_n(u).
\end{equation}
If $D_n(u_j)\to b_n$, Federer-Fleming's compactness for integral currents from \cite{FF} gives a subsequence
converging weakly to an integral cycle $T$. By lower
semi-continuity of the mass
\[
\mathbf M(T)\le \liminf_j \mathbf M(T_{u_j}) \le \liminf_j n^{1-n/2} D_n(u_j)=n^{1-n/2} b_n=\alpha_n,
\]
while testing against $\Omega$ we obtain from the weak convergence
\[
T(\Omega)=\lim_j T_{u_j}(\Omega)=\alpha_n,
\]
hence we deduce that $T(\Omega)=\mathbf M(T)=\alpha_n$. Equality implies that $T$ is
calibrated by $\Omega$, hence supported on the two slices where $f=1$.
The constancy theorem gives
\[
 T=m_0[\mathbb S^n\times\{0\}]
    +m_1[\mathbb S^n\times\{\pi\}],
 \qquad m_0,m_1\in\mathbb Z.
\]
The calibration $T(\Omega)=\mathbf M(T)$ implies
\[
\alpha_n (m_0+m_1)=\alpha_n (|m_0|+|m_1|) \Longrightarrow \, (|m_0|-m_0)+(|m_1|-m_1)=0 \, \Longrightarrow \, m_0, \, m_1 \ge 0.
\]
Finally, $T(\Omega)=\alpha_n$ implies $m_0+m_1=1$. Therefore $T$ coincides with one of the two slices.
\smallskip

Choose a smooth function $\chi:\Sph^1\to\R$ with
$\chi(0)=0$, $\chi(\pi)=1$, and set
\[
Q(u):=\alpha_n^{-1}T_u(\chi\Omega).
\]
This functional is continuous along paths in $\Gamma$, since $W^{1,p}$-continuity implies uniform convergence of the images and $\mathbb L^1$-convergence of the Jacobians; moreover, $Q(i_0)=0$, $Q(i_1)=1$, hence along every such path of $\Gamma$, $Q$ crosses the value $\tfrac{1}{2}$. The preceding compactness
argument shows that the infimum of $D_n$ among degree $d(u)=1$ maps with value
$Q(u)=\tfrac{1}{2}$ is strictly greater than $b_n$, otherwise the limiting current
would have $Q(T) \in \left\{0,1 \right\}$ in contradiction with the weak continuity of $Q$.
\medskip

In order to prove the upper bound, it suffices to consider the path $\Phi_s(x)=(x,\pi s)$ for $s \in [0,1]$, since it has
$D_n(\Phi_s)=b_n f(\pi s)^n<2 b_n$, as required.
\end{proof}
For $p>n$ let $\Gamma'$ be the set of all $W^{1,p}$-continuous paths joining $i_0$ to $i_1$. As in the proof of Corollary~\ref{cor.generaltarget}, we can approximate each such path in $W^{1,p}$, uniformly in the parameter, by smooth paths with the same endpoints. Thus these classes give us the same width for $E_{p,\delta}$. We set
\begin{equation}\label{eq.widthpdelta} c_{p,\delta}:=\inf_{\Phi\in\Gamma'}\max_{s\in[0,1]}E_{p,\delta}(\Phi_s).
\end{equation}
\begin{proposition}\label{prop.nonminimizer}
There exists a non-constant, $C^{1,\alpha}$-regular, $n$-harmonic map $v:\Sph^n\to N$, where $N:=\Sph^n \times \R/(2 \pi \mathbb Z)$ is endowed with a metric $h$ of the form $h:=dt^2+f(t)^2 g_{\Sph^n}$, for a smooth function $f$ satisfying \eqref{eq.twowell},
which does not minimize $D_n$ in its homotopy class. It arises as base map or bubble limits of min-max critical maps for $E_{p,\delta}$ with limiting energy level
$c\in(b_n,2 b_n)$.
\end{proposition}
\begin{proof}
Define the widths $c$ and $c_{p,\delta}$ as done in \eqref{eq.width} and \eqref{eq.widthpdelta} respectively. Since
$E_{p,\delta}\ge D_n$, we have $c_{p,\delta}\ge c$. The same method used in Subsection \ref{sub:oneparameter} can be applied to show $c_{p,\delta}\to c$. The $E_{p,\delta}$-energies of $i_0$ and $i_1$ tend to $b_n<c$, so the relative mountain-pass geometry persists for parameters sufficiently close to $(n,0)$. From Corollary~\ref{cor.generaltarget} we obtain critical maps at the approximating widths satisfying \eqref{eq.entropy}. These maps have degree one. Indeed, the deformation in the proof of Corollary~\ref{cor.generaltarget} fixes the endpoints, and the degree is preserved under strong $W^{1,p}$-convergence since $p>n$.

By the energy identity, taking the limit, $c$ is the sum of the $D_n$-energies of the base and
the finitely many bubbles, all defined on $\Sph^n$. Applying \eqref{eq:forms5} to $\Omega$, we obtain
\begin{equation}\label{eq.degreeadditivity}
1=d(u_\infty)+\sum_{\mathbf a\ne0}d(\omega_{\mathbf a}).
\end{equation}
Here we used $T_u(\Omega)=\alpha_n d(u)$. Since $c<2|b_n|$ and every map of the tree with non-zero degree $d$ has $n$-energy at least $|d|b_n$, we infer that exactly one component has degree $1$ and all the others have degree zero.
If every non-constant map of the tree minimized in its homotopy class, \eqref{eq.degreeinf}
would imply $c\in b_n\mathbb N_0$, contradicting
\eqref{eq.widthbound}.
\end{proof}
\begin{proposition}[Non-symmetric calibrated perturbations]
\label{prop.calibrated-perturbation}
Let $h$ satisfy \eqref{eq.twowell}, and call $\Sigma_0:=\Sph^n\times\{0\}$ and
$\Sigma_1:=\Sph^n\times\{\pi\}$. Let $\widehat h$ be a smooth metric
on $N$ such that:
\begin{enumerate}
\item $\widehat h=h$ in a neighborhood of $\Sigma_0\cup\Sigma_1$;
\item the closed form $\Omega:=\pi^*\dd\mu_{\Sph^n}$ has
comass $|\Omega|_{\widehat h} \le 1$, with equality exactly on
$\Sigma_0\cup\Sigma_1$;
\item the coordinate path $i_s(x)=(x,\pi s)$, for $s \in [0,1]$, satisfies
$\max_{s\in [0,1]} D_n^{\widehat h}(i_s)<2b_n$.
\end{enumerate}
Then there exists a non-constant $n$-harmonic map
$(\Sph^n,g_{\Sph^n})\longrightarrow (N,\widehat h)$ that does not minimize the $n$-energy
in its homotopy class. In particular, the conclusion holds under
all sufficiently small smooth perturbations of $h$ supported in a
fixed compact subset of
$N\setminus(\Sigma_0\cup\Sigma_1)$.
\end{proposition}
\begin{proof}
Define the min-max width $c_{\widehat h}$ as in \eqref{eq.width}, using all smooth paths joining $i_0$ to $i_1$. For a metric $\widehat h$ as in the hypothesis, the two endpoint maps $i_0$ and $i_1$ given by the embeddings of $\Sph^n$ into $\Sigma_0$ and $\Sigma_1$ respectively, remain calibrated ($\mathbf M(T_{i_0})=T_{i_0}(\Omega)$ and $\mathbf M(T_{i_1})=T_{i_1}(\Omega)$) and have energy $b_n$.
The proof
of Lemma~\ref{lem.barrier}, relying upon calibration, current compactness and the strict upper bound for the coordinate path, can be exactly followed by our assumptions, so we infer $b_n<c_{\widehat h}<2b_n$. From
Corollary~\ref{cor.generaltarget}, we can always pick a sequence of critical maps realizing the associated approximating min-max problem satisfying the energy identity. This allows us to find a non-minimizing
$n$-harmonic map in the limit bubble tree exactly as we did in Proposition~\ref{prop.nonminimizer}. In order to prove the last assertion, notice that the comass measured via $h$ is uniformly less than
one on any such compact subset; conditions 1. and 2. therefore
persist under sufficiently small metric perturbations supported
there. Condition 3. is preserved under these perturbations by compactness of the parameter interval $[0,1]$.
\end{proof}
\begin{remark}
We cannot prove in general that the min-max width in Proposition~\ref{prop.nonminimizer} or
Proposition~\ref{prop.calibrated-perturbation} are realized by a single map, nor that the non-minimizing map found there has non-zero degree. For the warped-product metric, the embedding into a critical slice at a strict local  maximum of $f$ is already
an explicit non-minimizing $n$-harmonic map. The value of the
min-max construction in Proposition \ref{prop.nonminimizer} is therefore exactly that its method is stable
under the non-symmetric perturbations considered in Proposition \ref{prop.calibrated-perturbation}.
\end{remark}

For a general domain $M$, we obtain either a non-trivial $n$-harmonic map from $M$ or a bubble map.
\begin{proposition}\label{prop.generaldomain}
Let $(M^n,g)$ be a closed and oriented domain manifold, and let $N$ be as in Proposition \ref{prop.nonminimizer} or Proposition \ref{prop.calibrated-perturbation} above. Then there exists a non-constant, $C^{1,\alpha}$-regular
$n$-harmonic map which is not $D_n$-minimizing in its homotopy class, with domain $M$ or
$\Sph^n$.
\end{proposition}
\begin{proof}
We restrict our attention to maps $u=(u_1,u_2): M \longrightarrow \Sph^n \times \Sph^1$, with null-homotopic circle component $u_2$. Then, Hopf degree theorem identifies their homotopy classes with the degree of the first component
$[M,\mathbb S^n]\simeq\mathbb Z$.
The calibration of the target still ensures the lower bound \eqref{eq.degreeinf} amonst fixed degree maps, since the gluing procedure described above can be performed inside a small coordinate ball in $M$. 
\medskip

Write $i_s(y)=(y,\pi s)$ and let $\widehat h$ denote the target metric in
either case. We can construct smooth maps $v_j:M\to\Sph^n$ of degree one such that
\[
 \sup_{0\le s\le1}
 \left|D_n^{\widehat h}(i_s\circ v_j;M)-D_n^{\widehat h}(i_s;\Sph^n)\right|
 \longrightarrow0.
\]
Indeed, truncate first the inverse stereographic projection outside a large ball $B_L\subset\R^n$
to its value at infinity, using a target chart and a cutoff on
$B_{2L}\setminus B_L$. The gradients difference is of order $O(L^{-2})$.
The annulus and the omitted tail contribute $O(L^{-n})$, uniformly after
composition with $i_s$ since $\sup_s\|di_s\|_\infty<\infty$. We can insert this
degree-one map into an oriented ball of radius $r_j\downarrow0$, in normal coordinates there,
and extend it by its constant value. Conformal invariance under dilation
and the metric distortion in normal coordinates (of order $O(r_j^2)$) yield the claimed assertion for $L=L_j\to\infty$.
Since $(v_j)_\#[M]=[\Sph^n]$, the endpoint currents are the two
minimizing fibers. From the same current compactness argument of Lemma~\ref{lem.barrier}
therefore we deduce the same positive gap above $b_n$ on the separating constraint.
For large $j$ the endpoint energies lie below this barrier, and the path
$s\mapsto i_s\circ v_j$ has maximum energy strictly below $2b_n$.
\medskip

Consider now the associated approximating min-max problems for the energies $E_{p,\delta}$. These are realized by a sequence of maps converging to a bubble tree and satisfying the energy identity.
The circle component of the base map so obtained must still be null-homotopic. Indeed, any loop in the generators of $\pi_1(M)$ can be chosen not passing through the finite concentration set; this implies $C^{1,\alpha}$-regular convergence on it, and in particular its induced element of
$\pi_1(\mathbb S^1)$ must be the same. Thus if every component was minimizing in its own homotopy class, the width
would be in $b_n\mathbb N_0$, giving a contradiction. This concludes the proof.
\end{proof}
Finally, we can also consider small perturbations of the round metric in the domain as done in Subsection \ref{sub:oneparameter}.

\paragraph{Calibrated sphere bundles}
\begin{proposition}\label{prop.targetbundle}
Let $B$ be closed and aspherical, and consider the flat $\Sph^n$-bundle
\[
 \Sph^n \hookrightarrow N=(\widetilde B\times\mathbb S^n)/\pi_1(B)\overset{q}{\longrightarrow} B,
\]
with holonomy action
$\rho:\pi_1(B)\to SO(n+1)$. Equip $N$ with the metric
$h=q^*g_B+f(q)^2 g_{\Sph^n}$, associated to the flat horizontal
distribution and the round vertical metric, where $f:B \rightarrow \R$ is smooth, $f\ge1$,
$f^{-1}(1)=\{z_0,z_1\} \subset B$, and $\max_B f^n<2$. Then there exists
a non-constant, $C^{1,\alpha}$-regular
$n$-harmonic map $u$ from $\Sph^n$ into $N$, which does not minimize $D_n$ in its homotopy class.
\end{proposition}
\begin{proof}
The vertical round volume form on $\widetilde B\times\mathbb S^n$
is invariant under the deck action and descends to a closed form
$\Omega$ on $N$, of comass $f^{-n}$. As in the previous paragraph, the only integral cycles
with mass $\alpha_n$ and calibrated by $\Omega$ are those corresponding to the two minimizing
fibers at $z_0$ and $z_1$. Since $B$ is aspherical, we have
$\pi_n(N)\simeq\mathbb Z$, generated by a fiber, and the holonomy action $\rho$
preserves its orientation, so we can consider a degree map $d$, defined as before by
\[
d(u):=\tfrac{1}{\alpha_n} \int_{\Sph^n} u^* \Omega \in \mathbb Z.
\]
Since $\Omega$ is a calibration, by arithmetic-geometric inequality we obtain \eqref{eq.degreebound}. Gluing $|d|$-copies of degree $\pm 1$ concentrated $n$-spheres valued into a minimizing fiber, we get \eqref{eq.degreeinf}. Introduce the min-max width \eqref{eq.width}, where $\Gamma$ is the set of smooth paths connecting the standard isometric embedding of $\Sph^n$ in the fibers at $z_0$ to $z_1$. The energies at these endpoints is exactly $b_n$.
Transporting the fiber $\Sph^n$ along a base path from $z_0$ to $z_1$, and identifying with maps $\Phi_s : \Sph^n \rightarrow N$, we get the strict upper bound $c<2b_n$ by the assumption on $f$. In order to see that $c>b_n$, consider a smooth base function $\chi:B \rightarrow[0,1]$, such that $\chi^{-1}(0)=\{z_0\}$, $\chi^{-1}(1)=\{z_1\}$, and define a barrier function $Q$ as 
\[
Q(u):=\alpha_n^{-1} T_u(\chi \Omega).
\]
We can now follow the proof of
Proposition~\ref{prop.nonminimizer} to conclude.
\end{proof}

\paragraph{Infinitely many non-minimizing spheres in non-analytic targets}
\label{sub:infinite}
Li and Wang~\cite[Section~4]{liw1} constructed a metric on $\Sph^2\times(-1,1)$ for which the energies of harmonic spheres have an accumulation point. In our examples the energies approach the minimum in a fixed homotopy class from above. Theorem~\ref{thm:infinite-perturb} shows that this persists under certain non-symmetric perturbations of the target metric.
\begin{theorem}\label{thm:infinite-theorem}
For every $n\ge3$ there is a smooth metric $h_0$ on
$N=\Sph^n\times\Sph^1$ such that there are infinitely
many $C^{1,\alpha}$-regular, degree-one, $n$-harmonic maps
$v_j:(\Sph^n,g_{\Sph^n})\longrightarrow (N,h_0)$ with pairwise distinct energies
\begin{equation}\label{eq.infiniteenergies}
b_n<D_n(v_j)\longrightarrow b_n.
\end{equation}
These maps have distinct energies, and do not
minimize in their own homotopy classes.
\end{theorem}
\begin{proof}
Let $t_j:=2^{-j}$, $\ell_j:=t_j-t_{j+1}$, and
\[
 \psi(s)=
 \begin{cases}
 \exp(-1/[s(1-s)]),&0<s<1,\\
 0,&\text{otherwise}.
 \end{cases}
\]
Let $\zeta \in C^\infty(1,2\pi)$ be a smooth bump function, with $\zeta \in [0,2^{1/(n+1)}-1]$ and $\zeta >0$ in $(1,2\pi)$, flat at the endpoints. For $\lambda>0$ small enough, we set
\[
 f(t)=1+\lambda \sum_{j=0}^\infty e^{-1/\ell_j^2}
          \psi\bigl((t-t_{j+1})/\ell_j\bigr) \chi_{[t_{j+1},t_j]}(t) + \zeta(t).
\]
Define accordingly a metric of the form $h_0:=dt^2+f(t)^2 g_{\Sph^n}$, where $t\in\R/(2\pi\mathbb{Z})$. Then $f$ is smooth, not analytic, and satisfies for $\lambda$ small enough
\begin{equation}\label{eq.infinitewell}
 f^{-1}(1)=K:=\{0,t_0,t_1,\ldots\},
 \quad f>1\text{ on }\Sph^1\setminus K,
 \quad \max_{\Sph^1} f^n<2.
\end{equation}
Moreover, as $j \rightarrow \infty$ we get
\begin{equation}\label{eq.convergencemaxima}
\max_{[t_{j+1},t_j]}f^n\longrightarrow1.
\end{equation}
For each $j$, let $c_j$ be the width associated to paths between the two
degree-one minimizing slices at $t_j$ and $t_{j+1}$. We claim
\begin{equation}\label{eq.widthsinfinite}
 b_n<c_j\le b_n\max_{[t_{j+1},t_j]}f^n\longrightarrow b_n.
\end{equation}
The upper bound follows by the choice $s\longmapsto (x,s)$ and the properties of $f$. In order to prove the lower bound, consider a
sequence of degree-one maps with energy tending to $b_n$. From the calibration, we can again extract a weak integral current as weak limit $T$ of its associated push-forward currents, whose mass is $\alpha_n$. Its support lies in the
union of the slices over $K$. Each $t_j$ is isolated, hence we can restrict
to a small enough tubular neighborhood of the associated fiber, and apply the constancy Theorem there, to deduce that the restriction of $T$ is a
nonnegative integer multiple of that slice. Since the total mass of $T$ is $\alpha_n$, this multiplicity is at most one, for at most only one $j$, and zero for all the others. If the multiplicity is zero for all $j$, then $T$ must be supported on the slice at $t=0$, and we can apply the constancy Theorem there. Thus $T$ must coincide with one
minimizing slice.

Choose smooth functions $\chi_j$ on the circle $\Sph^1$ which is one at $t_j$ and zero at every other point of $K$. This is possible because
$t_j$ is isolated. The functional $Q_j(u):=\alpha_n^{-1}T_u(\chi_j\Omega)$ separates the slice $t_j$ from all the other minimizing slices.
Similarly to the argument used in Proposition \ref{prop.nonminimizer}, we can show that any sequence of degree one maps with $Q_j=\tfrac{1}{2}$ cannot have energy tending
to $b_n$, hence
every path considered crosses this constraint, giving $c_j>b_n+\eta_j$ for all $j$.

Fix $j$. The endpoint in the corresponding interval have energies $b_n<c_j$. By
Corollary~\ref{cor.generaltarget}, we can choose $(p_k,\delta_k)\to(n,0)$ and
critical maps at the corresponding widths satisfying
\eqref{eq.entropy}. Their approximating energies tend to $c_j$, and the energy identity gives
\begin{equation}\label{eq.decompositionj}
c_j:=D_n(u_{\infty,j})+\sum_{\mathbf a\ne0} D_n(\omega_{j,\textbf{a}}).
\end{equation}
As in \eqref{eq.degreeadditivity}, their degrees satisfy
\begin{equation}\label{eq.degreeadditivityj}
1=d(u_{\infty,j})+\sum_{\mathbf a\ne0} d(\omega_{j,\textbf{a}}).
\end{equation}
Since $\mathcal{E}^{(n)}_*(N,h)$ is a positive number, for all sufficiently large $j$, we have
\[
 c_j<b_n+\mathcal{E}^{(n)}_*(N,h).
\]
By \eqref{eq.degreeadditivityj}, at least one component has non-zero
degree, and hence $D_n$-energy at least $b_n$. Every additional
non-constant component would cost at least $\mathcal{E}^{(n)}_*(N,h)$, contradicting
\eqref{eq.decompositionj} and the latter inequality. Therefore there is exactly one non-constant map $v_j$, with degree one, and its energy is $c_j$.
Whether it is the base map or the sole bubble forming, its domain is
$\Sph^n$.

From equation~\eqref{eq.widthsinfinite} we see $D_n(v_j)>b_n$, so $v_j$ cannot be minimizing. The numbers $c_j>b_n$
converge to $b_n$, and therefore take infinitely many distinct
values, each of which associated to a map $v_j$, for which we deduce \eqref{eq.infiniteenergies}.
\end{proof}

\begin{remark}\label{eqinfinite.perturbation}
Since the $n$-energy is preserved by target isometries and by
conformal diffeomorphisms of the domain, the maps $v_j$ are pairwise inequivalent under these actions.
\end{remark}
In the warped-product metric considered above, each interior maximum of $f$ also supplies an explicit $n$-harmonic non-minimizing slice; thus the multiplicity result in this symmetric case does not require the min–max argument. However, once again, its proof is stable under perturbations of the metric that preserve all calibrated minimizing fibers and satisfy suitable conditions similar to those considered in Proposition \ref{prop.calibrated-perturbation}, as we shall now see.
\begin{theorem}[Non-symmetric infinite-well perturbation]\label{thm:infinite-perturb}
Assume that the metric $h_0$ defined in Theorem \ref{thm:infinite-theorem} has warping function $f$ verifying $\max f^n<2$. Let $h$ be any smooth metric on $N=\Sph^n\times\Sph^1$ such that
\begin{enumerate}
\item for every fiber $\Sph^n\times\{t_j\}$, $h=h_0$ on a neighborhood $U_j$ of it, and $h=h_0$ on $\Sph^n\times\{0\}$ (the neighbourhoods $U_j$ may degenerate as $j \rightarrow +\infty$);
\item the comass $|\Omega|_h\le 1$ everywhere, with equality exactly on $\Sph^n\times K$.
\end{enumerate}
Then there are infinitely many degree-one, non-minimizing $n$-harmonic maps $v_j:\Sph^n\longrightarrow (N,h)$ with pairwise distinct energy levels, satisfying $D_n(v_j)>b_n$ and $D_n(v_j)\longrightarrow b_n$.
\end{theorem}
\begin{proof}
Given such a metric $h$, we claim that any integral $n$-cycle $T$ calibrated by $\Omega$ and of mass $\alpha_n$ must be a single minimizing fiber. Indeed, the equality in the calibration occurs only over $K$, so $\operatorname{supp} T\subset\Sph^n\times K$. Since each $t_j$ is isolated in $K$, we may shrink $U_j$ so that it meets no other minimizing fiber. The constancy theorem then identifies $T$ on $U_j$ with an integer multiple of the corresponding (oriented) fiber $\Sph^n\times\{t_j\}$. The orientation makes every coefficient nonnegative, and since the total mass is exactly $\alpha_n$, at most one coefficient can be non-zero. If all the coefficients for the fibers over the $t_j$'s vanish, the support of $T$ must lie in the fiber at $0$; the constancy theorem gives the same conclusion there, proving the claim.
\smallskip

Choose for every $j$ smooth functions $\chi_j:\Sph^1\longrightarrow[0,1]$ with $\chi_j(t_j)=1$ and $\chi_j=0$ on $K\setminus\{t_j\}$; this is possible because any $t_j$ is isolated in $K$. Define an associated separating functional by
\[ Q_j(u):=\tfrac1{\alpha_n}\int_{\Sph^n} u^*(\chi_j\Omega).
\]
Similarly to what we did in Lemma \ref{lem.barrier}, in the following we use the separating functionals to show that the min-max width is strictly above the minimal fiber energy. Indeed, any sequence of degree-one maps $v_k$ with $D_n(v_k)\longrightarrow b_n$, has associated push-forward currents $T_{v_k}$ (sub-)converging to a limit, calibrated by $\Omega$ and of mass $\alpha_n$. Thus, for each fixed $j$, every subsequence has a further subsequence along which $Q_j(v_k)$ tends to $0$ or $1$. Hence $\operatorname{dist}(Q_j(v_k),\{0,1\})\to0$, and there is $\eta_j>0$ such that $Q_j(v)=1/2$ and $d(v)=1$ imply $D_n(v)\ge b_n+\eta_j$, exactly as in Lemma \ref{lem.barrier}. Along every path $\Phi\in \Gamma_j$, the class of all smooth paths joining $i_{t_j}$ and $i_{t_{j+1} }$, the continuity of $Q_j$ implies the existence of $s_j \in (t_{j+1},t_j)$ with $Q_j(\Phi(s_j))=1/2$. Hence the corresponding width satisfies $c_j\ge b_n+\eta_j$. On the other hand, for the coordinate slices $i_s(x)=(x,s)$, smoothness of $h$ and the equality $h=h_0$ at $s=0$ give $D_n^h(i_s)\to b_n$ as $s\to0$. Thus, for all sufficiently large $j$,
\[
b_n<c_j\le\max_{s\in [t_{j+1},t_j]}D_n^{h}(i_s)<2b_n,
 \qquad c_j\longrightarrow b_n.
\]
For each such $j$ select a sequence of associated min-max critical maps for the approximating energies $E_{p_k^j,\delta_k^j}$, verifying the entropy condition, and hence an associated maximal bubble tree satisfying the energy identity as by Corollary \ref{cor.generaltarget}. For all sufficiently large $j$, by convergence of the widths, we must have $c_j<b_n+\mathcal{E}_*^{(n)}(N,h)$. For any such $j$, the sum of the degrees of the bubble tree is one, so at least one non-constant map has non-zero degree and thus energy $\ge b_n$ by our discussion above; any additional non-constant map in the tree would cost at least $\mathcal{E}_*^{(n)}(N,h)>0$. Consequently exactly one map in each tree is non-constant, has degree one, and has energy $c_j>b_n$. In particular, it cannot be minimizing in its degree-one homotopy class, because it can be homotopied to a fiber over $K$, having strictly smaller energy $b_n$. Since $c_j>b_n$ and $c_j\to b_n$, we can pass to a subsequence with pairwise distinct energies.
\end{proof}

\subsection{Perturbative multiplicity on conformal ellipsoids}
We conclude with the proof of the existence of $n+3$ different $n$-harmonic spheres $\Sph^n$ targeted $\Sph^{n+1}$ endowed with suitable metrics, for $n \ge 3$, as expressed in Theorem \ref{th.multiplicity}. Throughout this subsection, we consider maps equivalent if they differ only by conformal diffeomorphisms of the domain and isometries of the target.

\begin{lemma}\label{lemma-separation}
Let $(N,h)$ be a closed Riemannian target and let $v_1,...,v_\ell:\Sph^n \longrightarrow N$ be non-constant, $n$-harmonic maps. Denote for any $j=1,...,\ell$ the associated energy by $d_j:=D_n(v_j)$, and set $d_- := \min_j d_j$ and $d_+ := \max_j d_j$. Consider a min-max problem for $D_n$ of maps in $W^{1,n}(\Sph^n;N)$, whose associated width $c$ satisfies
\begin{equation}\label{eq.widthseparation}
d_+ < c <2 d_-.
\end{equation}
Then any bubble tree satisfying
\[
c=\sum_{\textbf{a} \in T} D_n(\omega_{\textbf{a} }),
\]
contains a $n$-harmonic sphere $\Sph^n$ inequivalent to any of maps $v_j$.
\end{lemma}
\begin{proof}
If every non-constant maps associated to $T$ was equivalent to one of the family $v_1,...,v_\ell$, we would have only two possibilities: either there was only one (non-constant) map in the tree, $v_j$, and hence $c \le d_+$, or there were at least two such maps, $v_j$ and $v_{j'}$, and we would get $c \ge 2 d_-$, both in contradiction to \eqref{eq.widthseparation}.
\end{proof}
Notice that if the target is endowed with a different metric $\Tilde{h}$, such that $(1-\zeta) h \le \Tilde{h} \le (1+\zeta)h$, the min-max width associated to the same homotopy class but for this new metric satisfies
\begin{equation}\label{eq.equivalentwidth}
(1-\zeta)^{n/2} c(h) \le c(\Tilde{h}) \le (1+\zeta)^{n/2} c(h),
\end{equation}
hence \eqref{eq.widthseparation} persists as long as $\zeta$ is chosen small enough.
\begin{proposition}\label{prop.ellipsoid}
For all parameters $0 \le \lambda_0<\lambda_1 <...<\lambda_{n+1}$ there exists $\tau >0$ small enough such that the ellipsoid given by
\begin{equation}
\mathbb{E}_\tau := \left\{ x \in \R^{n+2} \mid \sum_{i=0}^{n+1} \tfrac{x_i^2}{(1+\tau \lambda_i)^2}=1 \right\},
\end{equation}
admits $n+2$ non-constant, $n$-harmonic embeddings $v_i^\tau$ of the round sphere $\Sph^n$. Moreover, their energies are all different and satisfy the expansion
\begin{equation}\label{eq.expansion}
d_i(\tau):= D_n(v^\tau_i):= b_n+\tau \tfrac{n b_n}{n+1} \Bigg( \sum_{j=0}^{n+1} \lambda_j -\lambda_i \Bigg) + \mathcal{O}(\tau^2).
\end{equation}
The same existence statement holds for any metric $h$ on $\Sph^{n+1}$ close enough in the $C^{3,\beta}$ topology to the metric $h_\tau$ induced by the embedding of $\mathbb E_\tau \subset \R^{n+2}$.
\end{proposition}
\begin{proof}
The ellipsoid defines an isometric embedding of $N=\Sph^{n+1}$ endowed with the inherited metric which we denote by $h_\tau$. We can identify $n+2$ totally geodesic hyperspheres, which we call coordinate spheres, given by the intersection $\Sigma_i:= \mathbb E_\tau \, \cap \left\{x_i=0 \right\}$. For $\tau$ small enough, the induced metrics on these spheres are close to the round metric on $\Sph^n$, and we can use the implicit function theorem (modulo conformality) at the identity map of $(\Sph^n,g_{\Sph^n})$ to parametrize the $\Sigma_i$'s via $n$-harmonic diffeomorphisms as detailed in the following.

Let $A_\tau:=diag(1+\tau \lambda_0,...,1+\tau \lambda_{n+1})=:Id+\tau \Lambda$ be the linear map sending the round sphere $\Sph^{n+1}$ in the ellipsoid $\mathbb E_\tau$. The induced metric on $\Sph^{n+1}$ is $h_\tau:=A_\tau^*( h_{\mathbb E_\tau})=g_{\Sph^{n+1} }+2 \tau \sum_j \lambda_j \dd y_j^2 +\mathcal{O}(\tau^2)$. For any $i=0,...,n+1$, the second variation of $D_n$ at the equatorial embedding $\iota_i:\Sph^n \longrightarrow (\Sph^{n+1},g_{\Sph^{n+1} })$ in the round sphere, is taken along variations $V \in \Gamma(\iota_i^* T\Sph^{n+1})$; they can be orthogonally decomposed as $V=(X,\xi)$, where $X \in \Gamma (T \Sph^n)$ is the tangential component, and $\xi: \Sph^n \rightarrow (T \Sph^n)^\perp$ is the orthogonal component, after choosing a global unit normal vector field along the equatorial $\Sph^n$. The second variation splits orthogonally. Indeed, by the invariance of $D_n$ by the reflection along the equatorial sphere, which acts on the variations by $(X,\xi)\mapsto(X,-\xi)$, the quadratic form $Q$ associated to the second variation of $D_n$ does not contain mixed terms.
\medskip

The tangential second variation can be identified as the second variation of $D_n$ at $id_{\Sph^n}:\Sph^n \rightarrow \Sph^n$ because the embedding is isometric; along a variation $X \in \Gamma (T \Sph^n)$, it is given by 
\[
Q^T(X):= \int_{\Sph^n} |\nabla id_{\Sph^n}| ^{n-2} [|\nabla X|^2-Ric_{\Sph^n}(X,X)+\tfrac{n-2}{n} (\Div X)^2 ] =\tfrac{1}{2} n^{\frac{n-2}{2} } \int_{\Sph^n} |(\nabla X+\nabla X^T)_0|^2.
\]
Here we have used that $|\nabla id_{\Sph^n}|=\sqrt{n}$, $Ric_{\Sph^n}=(n-1)g_{\Sph^n}$, and denoted by $(...)_0$ the traceless part of the symmetric sum above. This is non-negative and null exactly on the space $K_T$ of the conformal Killing vector fields. 
\smallskip

Consider now the normal second variation of $D_n$ at the equatorial embedding $\iota_i:\Sph^n \longrightarrow (\Sph^{n+1},g_{\Sph^{n+1} })$ in the round sphere, along a function $\xi: \Sph^n \rightarrow (T \Sph^n)^\perp$:
\[
Q^\perp (\xi)= n^{\frac{n-2}{2} } \int_{\Sph^n} |\nabla \xi|^2-n \xi^2.
\]
This quadratic form has a negative constant mode (corresponding to pulling the map towards a pole) and a non-trivial kernel $K_{\perp}$ of spherical first-order harmonics (corresponding to rotating to a different equatorial sphere). All other normal modes are positive. Denote by $\mathcal{K}:=K_T \perp K_\perp$ the Kernel of the full quadratic form $Q$. The Jacobi operator is invertible on its $L^2$-orthogonal complement $\mathcal{K}^\perp$ as a map from $C^{2,\beta}$ to $C^{0,\beta}$. We explicitly remark that the negative direction along the constant modes is included in this inversion. Identify the space of unoriented equatorial spheres with its unit normal vectors identified, hence with $\mathbb{RP}^{n+1}$. Near each $[e_i]\in \mathbb{RP}^{n+1}$, we choose smooth local rotations $R_\nu$ with $R_\nu e_i =\nu$, and parametrize locally maps by their variations in the orthogonal decomposition above, namely:
\[
U(\nu,Z):=R_\nu \exp_{\iota_i}^{g_{\Sph^{n+1} } }(Z), \quad \forall Z\in C^{2,\beta}(\iota_i^* T \Sph^{n+1}) \cap \mathcal{K}^\perp.
\]
Denote the energy in this local chart by $\mathcal{E}(\nu,Z,\tau):=D_n^{h_\tau}(U(\nu,Z))$. We seek critical points of this functional, by applying a Lyapunov-Schmidt reduction argument. First of all, we solve the null projection on $\mathcal{K}^\perp$ of its $Z$-variable gradient: indeed at $\tau=0$ and $Z=0$, its $Z$-derivative is exactly the restricted Jacobi operator, which is invertible uniformly for $\nu$ is a smaller chart by rotational invariance. The implicit function theorem produces a smooth solution $Z(\nu,\tau)$ with $Z(e_i,0)=0$ and $Z(\nu,\tau)=\mathcal{O}_{C^2(\nu)}(\tau)$ in $C^{2,\beta}$.
\smallskip

Let us introduce now the reduced functional
$\mathcal F_\tau(\nu):=\mathcal E(\nu,Z(\nu,\tau),\tau)$.
Put $R_{e_i}=\mathrm{Id}$. By rotational invariance, $R_\nu\circ\iota_i$
is critical for the round target metric for every $\nu$ in the chart.
Thus $D_Z\mathcal E(\nu,0,0)=0$ and, by uniqueness of solution to the projected
equation, $Z(\nu,0)=0$ throughout the chart. Taylor expanding the reduced functional we get
\[
  \mathcal{F}_\tau(\nu)=b_n+\tau\,\partial_\tau\mathcal{E}(\nu,0,0)+\mathcal{O}_{C^2(\nu)}(\tau^2).
\]
Setting $\iota_\nu:=R_\nu\circ\iota_i$ and
$\Sph^n_\nu:=\Sph^{n+1}\cap\nu^\perp$, we obtain
\begin{align*}
  \partial_\tau \mathcal{E}(\nu,0,0)
  &=\tfrac12 \int_{\Sph^n}|d\iota_\nu|^{n-2} \operatorname{tr}_{g_{\Sph^n}}
    \!\left(\iota_\nu^*\left.\partial_\tau h_\tau\right|_{\tau=0}\right)
    \,\dd \mu \\
  &=n^{\frac{n-2}{2}}\int_{\Sph^n_\nu}
    \operatorname{tr}_{T_y \Sph^n_\nu}(\Lambda)\,\dd \mu(y)
   =\tfrac{n b_n}{n+1}
    \bigl(\operatorname{tr}\Lambda-\langle\Lambda\nu,\nu\rangle\bigr).
\end{align*}
Let us set $u_{\nu,\tau}:=U(\nu,Z(\nu,\tau))$. At a critical point of
$\mathcal{F}_\tau$, the first variation of $D_n^{h_\tau}$ vanishes on all derivatives of the form $D_\nu u_{\nu,\tau}[\dot\nu]$. The projected equation
makes it vanish on the variations $D_ZU[W]$, $W\in\mathcal K^\perp$,
and the conformal invariance in the domain makes it vanish on $du_{\nu,\tau}(X)$
for every conformal Killing field $X$ on $\Sph^n$.
We claim that these variations span the entire space of variations. First of all, take $(\nu,\tau)=(e_i,0)$. Differentiating the geometric equation $\langle\nu,R_\nu\iota_i(x)\rangle=0$ we deduce
\[
  \left.\big\langle e_i,D_\nu u_{\nu,0}[\dot\nu](x)\big\rangle\right|_{\nu=e_i}
  =-\langle\dot\nu,\iota_i(x)\rangle,\qquad \text{where } \dot\nu\perp e_i .
\]
These normal components span exactly the first spherical harmonics, coming from rotations of the $i$-th coordinate $\Sph^n$.
Thus, the graph derivatives and the conformal domain variations form a basis
of $\mathcal{K}$ at $(e_i,0)$. This spanning property persists
for $(\nu,\tau)$ close to $(e_i,0)$, concluding the proof of the claim. In particular, every critical point of
$\mathcal{F}_\tau$ gives a critical map for $D_n^{h_\tau}$.

To compute the index of the reduced functional, we write $Z=Z(\nu,\tau)+W$ and set
$\widetilde{\mathcal E}_\tau(\nu,W)
:=\mathcal{E}(\nu,Z(\nu,\tau)+W,\tau)$. Projecting the equation on $\mathcal{K}^\perp$ gives
$D_W\widetilde{\mathcal E}_\tau(\nu,0) \equiv 0$ identically for $\nu$ in a small neighbourhood of $[e_i]$.
Differentiating this identity in $\nu$, we see that the mixed
terms in the Hessian of $\widetilde{\mathcal E}$ vanish at $W=0$. The $(\nu,\nu)$-block of that Hessian is $D^2\mathcal F_\tau$.
The $(W,W)$-block is a small perturbation of the invertible transverse
Jacobi operator at the round equator so, for $(\nu,W)$ in a small enough neighbourhood of $([e_i],0)$, its single negative eigenvalue persists. Its index therefore adds to that of $D^2\mathcal{F}_\tau$.
At a critical map the conformal directions lie in the kernel of the full
Hessian by domain conformal invariance.

We now verify the criticality at $[e_i]$. At $\nu=e_i$, the reflection across the coordinate plane $e_i^\perp$ preserves both the ellipsoid metric $h_\tau$ and the
projected equation on $\mathcal{K}^\perp$. By uniqueness of solution to the projected equation, the reflected map must coincide with $u_{e_i,\tau}$, so $u_{e_i,\tau}(\Sph^n)\subset \Sph^n_{e_i}$.
Along this map, the first variation vanishes on all normal vector fields (that is, normal to $\Sph^n_{e_i}$) by
reflection. The tangential $Z$-directions together with the domain
conformal variations span the tangential vector fields, exactly as for the round case $\tau=0$, so the
first variation vanishes on these fields as well. Hence $[e_i]$ is a
critical point of $\mathcal{F}_\tau$, and $v_i^\tau:=A_\tau\circ u_{e_i,\tau}$
is an $n$-harmonic embedding into $\mathbb{E}_\tau$ with image $\Sigma_i$.
Furthermore, after the composition with $A_\tau^{-1}$, its parametrization of the
coordinate sphere is $C^{1,\beta}$-close to the identity, and hence a degree-one
diffeomorphism. Substituting $\nu=[e_i]$ in the expansion above we obtain equation \eqref{eq.expansion}.

The leading term of its
Hessian at the $i$-th direction $[e_i]$, has $(n+1-i)$-negative directions by the ordered choice of the $\lambda_j$'s, with eigenvalues for all $j \neq i$ asymptotic to
\[
2 \tau \tfrac{n b_n}{n+1} (\lambda_i-\lambda_j).
\]
Consequently, for all fixed sufficiently small $\tau>0$ we have (recall we need to add the negative constant mode in the orthogonal direction to the index)
\[
 \operatorname{ind}(v_i^\tau)=n+2-i, \quad \ker D^2 D_n(v_i^\tau)= \left\{ dv_i^\tau(X) \mid X \text{ is a conformal Killing vector field on } \Sph^n \right\}.
\]
The transverse elliptic inverse at each of these maps, with only the conformal directions omitted, now gives persistence of these maps for every target metric $h$ sufficiently close to $h_\tau$ in $C^{3,\beta}$. Indeed, we first annihilate the projected
gradient in a fixed slice, then use the invariance under domain conformal changes to annihilate the
finite-dimensional residual as done above. The maps remain embeddings by $C^{1,\beta}$-closeness, and the
energies and Morse indices persist, with the energies depending continuously on the metric $h$. The sizes of the metric
neighborhoods may depend on the parameter $\tau$, since the eigenvalues just computed are of order $\tau$.
\end{proof}
\begin{remark}
For any fixed equator $\Sph^n_{\nu}=\Sph^{n+1}\cap\nu^\perp$, where $\nu \in \Sph^{n+1}$, and any metric $h$ sufficiently close to the round metric $g_{\Sph^{n+1} }$ in $C^{3,\beta}$, the tangential implicit-function argument used in Proposition \ref{prop.ellipsoid} gives an $n$-harmonic diffeomorphism from the round $(\Sph^n,g_{\Sph^n})$ to $(\Sph^n_\nu,h_\mid\Sph^n_\nu)$. Its composition with the inclusion into $(\Sph^{n+1},h)$ is $n$-harmonic whenever \(S_\nu^n\) is totally geodesic, as happens if $h$ is invariant under reflection across the plane $\nu^\perp$. For a general metric $h$, there may not be any totally geodesic submanifold at all, and even if it existed, we would not have control on the associated energy: therefore, we could not guarantee that the map found by this method would be inequivalent, and furthermore, we could not in general produce a further one via min-max as will be done below. For all these reasons, we opted to restrict our attention to ellipsoids with different axes.
\end{remark}

By possibly decreasing $\tau$ even more, using \eqref{eq.expansion} we can guarantee the pinching of the energies $d_+ <2 d_-$, so the proof of Theorem \ref{th.multiplicity} is reduced to the construction of a suitable min-max problem, for which we will proceed in steps. As done multiple times in this Section, we are going to define the homotopy class $\Gamma$ for the approximating min-max problem through a smooth representative, and identify it with the associated loop in $W^{1,p}$ for all $p>n$, as well as with the homotopy class $\Gamma_\infty$ for the limiting min-max problem at $p=n$. Moreover, we will implicitly adopt the following scheme already used throughout the entire Section: solve the approximating min-max problem and then take limit of a sequence of critical maps picked via Corollary \ref{cor.generaltarget} to realize the limiting width with a bubble tree, satisfying the energy identity.
\smallskip

Let $\Gamma$ be the homotopy class of a loop $\Phi$ in $W^{1,p}(\Sph^n;\Sph^{n+1})$ based at the constant map $y_0$, whose adjoint $\Phi:\Sph^1\times\Sph^n\rightarrow\Sph^{n+1}$ has degree one. Thus $[\Phi]$ generates the fundamental group
\[
\langle [\Phi] \rangle=\pi_1 \big(\text{Map}(\Sph^n;\Sph^{n+1}),y_0 \big) \simeq \pi_{n+1}(\Sph^{n+1})\simeq \mathbb Z.
\]
Consider for any target metric $h$, the associated min-max problem
\begin{equation}\label{eq.ellipsoidwidth}
c(h):=\inf_{\Phi \in \Gamma_\infty} \max_{t \in \Sph^1} D_n^{(h)}(\Phi_t).
\end{equation}
As usual $\Gamma_\infty$ consists of smooth families in $\Gamma$. We will call $c(h)$ the \textit{fundamental width} of the metric $h$. We claim that the fundamental width of the round sphere $(\Sph^{n+1}, g_{\Sph^{n+1} })$ is exactly $b_n$. Indeed, the fundamental sweepout given by the level sets of a coordinate function gives the upper bound $c(g_{\Sph^{n+1} }) \le b_n$. On the other hand, given a smooth sweepout in $\Gamma_\infty$, we can consider an associated family of full-dimensional integral currents: for all $t \in [0,1]$, let $C_t:=\Phi_\sharp \big([0,t] \times [\Sph^n] \big)$. Thus $C_0=0$ and $C_1 = [\Sph^{n+1}]$. We also define their boundary currents $T_t:=(\Phi_t)_\sharp [\Sph^n]=\partial C_t$. Since $C_t$ is full-dimensional, there exists an integer-valued multiplicity $\theta_t \in BV(\Sph^{n+1};\mathbb Z)$ such that $C_t=\theta_t[\Sph^{n+1}]$. For any $s<t \in [0,1]$ we have
\[
\| \theta_t-\theta_s \|_{L^1}= M(C_t-C_s) \le \int_{[s,t]\times \Sph^n} |Jac_{n+1}\Phi|.
\]
This $t \mapsto\theta_t$ is $L^1$-continuous. Let $E_t:=\left\{ y \mid \theta_t(y) \text{ is odd}\right\}$, so that we can write its characteristic function as $\textbf{1}_{E_t}=dist(\theta_t, 2 \mathbb Z)$, which is the composition of a $1$-Lipschitz with $\theta_t$. Therefore, by the BV chain rule for Lipschitz compositions \cite{amb}, we obtain
\[
P(E_t) \le |D\theta_t|(\Sph^{n+1})=M(T_t) \quad \text{and} \quad |E_t \Delta E_s| \le \| \theta_t-\theta_s \|_{L^1}.
\]
This means that $|E_t|$ varies continuously from $0$ to $\alpha_{n+1}$, so it equals $\alpha_{n+1}/2$ at some $t_* \in (0,1)$, and the spherical isoperimetric inequality (see \cite{sch}) ensures $P(E_{t_*}) \ge \alpha_n$. Combining with the inequality above and the arithmetic-geometric mean inequality, we obtain
\[
D_n(\Phi_{t^*})\ge n^{(n-2)/2} M(T_{t_*}) \ge n^{(n-2)/2} \alpha_n =b_n \Rightarrow c(g_{\Sph^{n+1} }) \ge b_n.
\]

We claim that for all $\tau$ as in Proposition \ref{prop.ellipsoid} we have the width upper bound $c(h_\tau) \le d_-$. Indeed, it suffices to exhibit a sweep-out whose energy is at most $d_-$, and we do it through the functions $v_i^\tau$ constructed in that Proposition. Fix the index $i$. Let us define for all $j \neq i$, functions $y_j:\Sph^n \rightarrow \R$ by $v_i^\tau(x)=:((1+\tau \lambda_j) y_j(x) )_{j \neq i}$. Notice that
\[
\sum_{j \neq i} y_j(x)^2=1.
\]
For all $t \in [0,1]$ we define the sweep-out $\Phi_i$ with the following components:
\[
\Phi_i(t,x)=\begin{cases}
    (1+\tau \lambda_i) \cos(\pi t) \quad \text{in the i-th component};\\
    (1+\tau \lambda_j)\sin(\pi t)y_j(x) \quad \text{for all } j\neq i.
\end{cases}
\]
Then $\Phi_i$ is valued in $\mathbb E_\tau$ and
\[
D_n^{h_\tau} (\Phi_i(t,\cdot))=\sin(\pi t)^n d_i \le d_i.
\]
The sweep-out $\Phi_i$ has degree $\pm 1$. By possibly reversing the orientation and returning to the
base map along a path of constant maps, with the two parameters flattened at the endpoints, we see that $\Phi_i \in \Gamma_\infty$ is a valid competitor.   If necessary, join the chosen base value to the initial pole and back by paths of constant maps. Varying $i=0,\ldots,n+1$ we obtain the claimed upper bound.
\begin{lemma}[Inflating the width]
Consider for a fixed $\tau$ small enough, a nearly round ellipsoid $\mathbb E_\tau$ with metric $h_\tau$ as in Proposition \ref{prop.ellipsoid}, and let $v_i$ be the coordinates $n$-harmonic spheres $\Sph^n$ constructed in its proof. There exists a smooth function $\chi \ge 0$, vanishing on a neighbourhood of every $\Sigma_i:=Im(v_i)$, such that, setting $\Tilde{h}_A:=(1+A \chi) h_\tau$, where $A \ge 0$, we have that $c(\Tilde{h}_A) \rightarrow +\infty$, as well as the energies and Jacobi operators of each $v_i$ remain unchanged. The function $\chi$ may be chosen invariant under every coordinate reflection.
\end{lemma}
\begin{proof}
Choose two balls $B\subset B'$ compactly supported away from all sections $\Sigma_i$. Choose a bump function  $\chi$ equal to one near $B$ and supported in $B'$. We can sum it with its reflected copies along the hyperplanes $\left\{x_i=0 \right\}$ for the last statement.
Choose a smooth degree-one map $P : \mathbb E_\tau \rightarrow \Sph^{n+1}$ constant outside $B$. After possibly composing with a rotation of the round sphere, we may assume that $P(y_0)=y_0$.
Set $L:=\sup_{\mathbb E_\tau} |\nabla P|_{h_\tau}>0$. Since $\nabla P=0$ outside $B$, we get
\[
|\nabla P|_{\Tilde{h}_A} \le c\tfrac{L}{\sqrt{1+A}}.
\]
Thus for every map $u:\Sph^n \rightarrow \mathbb E_\tau$, we get the bound 
\[
D_n^{g_{\Sph^{n+1} } }(P \circ u) \le c\tfrac{L^n}{(1+A)^{n/2} } D_n^{\Tilde{h}_A }(u).
\]
Since $P$ has degree one and fixes $y_0$, composing with $P$ preserves $\Gamma_\infty$. Hence, as $A\to+\infty$,
\[
c(\Tilde{h}_A) \ge c\tfrac{(1+A)^{n/2} }{L^n} \inf_{\Phi \in \Gamma_\infty} \max_{t \in \Sph^1} D_n^{g_{\Sph^{n+1} } }(\Phi_t) =c\tfrac{(1+A)^{n/2} }{L^n} b_n \longrightarrow+\infty.
\]
Since $\Tilde{h}_A \equiv h_\tau$ on open neighbourhoods of the $\Sigma_i$'s, the other assertions follow.
\end{proof}
\begin{proof}[Proof of Theorem \ref{th.multiplicity}]
From \eqref{eq.equivalentwidth}, we see that $A \longmapsto c(\Tilde{h}_A)$ is continuous. Since $c(\Tilde{h}_A) \rightarrow +\infty$ as $A \rightarrow +\infty$ and $c(\Tilde{h}_0)=c(h_\tau) \le d_{-}$ there exists some finite $A_*>0$ such that
\[
c(\Tilde{h}_{A^*})=\tfrac{d_+ +2 d_-}{2} \in (d_+,2 d_-).
\]

Since the prescribed constant map has zero energy and the width
is positive, Corollary~\ref{cor.generaltarget} gives a sequence
at the approximating widths satisfying \eqref{eq.entropy}. Its
limiting energy is $c(\widetilde h_{A^*})$. Thus the sum of the
energies of the base sphere and the bubbles equals this width.
The same argument applies to the nearby metrics below. From Lemma \ref{lemma-separation} we get the existence of a further $n$-harmonic sphere different from all the $v_i$'s.
\medskip

Consider now $h$ in a small enough neighbourhood of $\Tilde{h}_{A^*}=:h_*$. Since $h_* \equiv h_\tau$ on a neighbourhood of the $\Sigma_i$'s, each map $v_i^\tau$ has the same Jacobi operator as before the inflation. In particular, it remains non-degenerate modulo conformal transformations of the domain. Arguing through implicit function theorem and Lyapunov-Schmidt reduction as we did in Proposition \ref{prop.ellipsoid}, but at the metric $h_*$, we construct for all sufficiently close metric $h$, $n$-harmonic embeddings $v_i(h):\Sph^n \rightarrow(\Sph^{n+1},h)$. Defining as before analogous quantities $d_i(h),\, d_-(h),\,d_+(h)$ and $c(h)$, we obtain by their continuity the strict bound
\[
c(h)\in (d_+(h),2 d_-(h)) \quad \text{and} \quad d_i(h) \neq d_j(h) \ \ \forall \,i\neq j,
\]
for $h$ sufficiently close to $h_*$, and hence we can deduce the existence of the further sphere with the help of Lemma \ref{lemma-separation}.
\end{proof}

\appendix

\section{Uniformity in $\sigma$ of Theorem \ref{th.epsilon} }\label{appendix.uniformsigma}
Let us recall the rescaled quantities defined in \eqref{eq:densityrescaled} and \eqref{eq:weightrescaled}:
\[
 f_{p,\delta}^{(\sigma)}(s)=\frac{1}{p}\big[(\sigma+(\delta+s)^{n/2})^{p/n}-(\sigma+\delta^{n/2})^{p/n}\big],\qquad
 w_{p,\delta}^{(\sigma)}(s)=(\delta+s)^{(n-2)/2}(\sigma+(\delta+s)^{n/2})^{(p-n)/n}.
\]
For $s\ge0$, $p\ge n\ge2$ and $\delta,\, \sigma \in (0,1]$, we can compute
\begin{align*}
\tfrac{2s(w_{p,\delta}^{(\sigma)})'(s)}{w_{p,\delta}^{(\sigma)}(s)}
 &=(n-2)\tfrac{s}{\delta+s}+(p-n)\tfrac{s(\delta+s)^{(n-2)/2}}{\sigma+(\delta+s)^{n/2}} \Longrightarrow
 0\le \tfrac{2s(w_{p,\delta}^{(\sigma)})'(s)}{w_{p,\delta}^{(\sigma)}(s)}\le p-2.
\end{align*}
Setting $\mathcal A(Z)=w(|Z|^2)Z$, where $Z\in\R^{L\times n}$, we get from the above inequality for all $Z, \, \xi\in\R^{L\times n}$
\[
 \langle D\mathcal A(Z)\xi,\xi\rangle=w(|Z|^2)|\xi|^2+2w'(|Z|^2)(Z:\xi)^2
  \Longrightarrow w|\xi|^2\le \langle D\mathcal A(Z)\xi,\xi\rangle\le(p-1)w|\xi|^2.
\]
These inequalities justify the uniformity in $\sigma$ of the constants in (2.22) of \cite{DML}, whereas the uniformity of (2.19), (2.20) was already proven in there. For fixed parameters this allows us to apply the regularity theory for minimizers of \cite{Luckhaus}.
\medskip

The existence of a minimizer under small image expressed in \cite[Proposition 2.8]{DML} works for any $\sigma \in (0,1)$.
To see that (2.29) in \cite[Lemma~2.12]{DML} holds uniformly in $\sigma$, write $w_X=w(|X|^2)$. We have
\begin{align*}
 2\big(\mathcal A(X)-\mathcal A(Y)\big):(X-Y)
 &=(w_X+w_Y)|X-Y|^2\\
 &\quad +(w_X-w_Y)(|X|^2-|Y|^2),
\end{align*}
and the last term is non-negative since $w$ is non-decreasing.
For (2.30) in the same Lemma we set $F(Z):=\sqrt{w_Z}\,Z$. By the bound on $2sw'(s)/w(s)$ above,
\[
 \|DF(Z)\|_{\rm op}
 =\sqrt{w_Z}\left(1+\frac{|Z|^2w'(|Z|^2)}{w_Z}\right)
 \le \frac p2\sqrt{w_Z}.
\]
Integrating along the segment joining $X$ and $Y$, we obtain
\[
 |F(X)-F(Y)|\le \tfrac p2\max\{\sqrt{w_X},\sqrt{w_Y}\}\,|X-Y|.
\]

The proof of \cite[Lemma 2.14]{DML} relies only on Cauchy--Schwarz, so $\rho_0$ there can be chosen independently of $\sigma$.
\smallskip
For fixed $p>n$ and $\delta,\sigma>0$, the initial H\"older estimate follows from Morrey's embedding with $\beta=1-n/p$. For the uniform estimate we use instead \eqref{eq.holder}, obtained from Lemma~\ref{lemma.higherintegrability}. In both cases we can now proceed as in the proof of \cite[Theorem~1.3(a)]{DML}.
For the excess decay of the Euclidean comparison minimizer $h$ we apply \cite[Theorem~6.4]{die}. Indeed, writing $\phi(s):=f_{p,\delta}^{(\sigma)}(s^2)$, we have with uniform constants
    \[
   c s \phi''(s) \le \phi'(s) \le C s \phi''(s) \quad \text{and} \quad s |\phi'''(s)| \le C \phi''(s).
    \]
In fact, if we set $a(s)=w_{p,\delta}^{(\sigma)}(s^2)$, the formula above for
$s a'(s)/a(s)$ gives $0\le s(s a'(s)/a(s))'\le C$ by differentiation.
Since $\phi''=a(1+s a'/a)$, the required bounds follow. Integrating on
$[s/2,3 s/2]$ we obtain \cite[Assumption~2.2]{die} with exponent one.
In normal coordinates on a ball $B_r$, we freeze the domain metric at the center and let $h$ minimize $\int_{B_r}\phi(|\nabla h|)$ among $\R^L$-valued maps with trace $u$.
Projecting on the closed convex hull of the image of the boundary, we can estimate
$\|u-h\|_\infty\le\operatorname{osc}_{B_r}u\le Cr^\beta$.
The flux error is bounded by $Cr^2 a(|\nabla u|)|\nabla u|$ as in
Appendix~\ref{appendix.manifold} below. Testing with $u-h$ and using Young's
inequality, we absorb half the monotonicity term and leave on the right-hand-side
$Cr^4\int_{B_r}\mathfrak e$.

The second fundamental form term is bounded by $C\|u-h\|_\infty\int_{B_r}\mathfrak e$. Thus, putting
\[
 H(r):=[|F(\nabla u)|^2]_{B_r},\qquad
 \Psi(r):=\big[|F(\nabla u)-[F(\nabla u)]_{B_r}|^2\big]_{B_r},
\]
we get, by the two inequalities above,
\[
 \big[|F(\nabla u)-F(\nabla h)|^2\big]_{B_r}\le Cr^\beta H(r).
\]
Applying the excess decay estimate to $h$ gives the first inequality below, for some $\alpha>0$ and all $0<\theta<1/2$. For the second we subtract and add $[F(\nabla u)]_{B_r}$.
\begin{align*}
 \Psi(\theta r)&\le C\theta^\alpha\Psi(r)+C\theta^{-n}r^\beta H(r),\\
 H(\theta r)&\le 2H(r)+2\theta^{-n}\Psi(r).
\end{align*}
Fix $0<\kappa<\min\{\alpha,\beta/2\}$. Choosing first $\theta$ and then $r_0$ small enough, we obtain for $r\le r_0$
\[
 \Psi(\theta r)+(\theta r)^{\beta/2}H(\theta r)
 \le \theta^\kappa\big(\Psi(r)+r^{\beta/2}H(r)\big).
\]
Here $H(r_0)$ is finite for fixed parameters and uniformly bounded once we have \eqref{eq.higherintegrability}. By iteration and comparison of concentric balls we obtain $\Psi(r)\le Cr^\kappa$. For $|X|\ge |Y|$, put $c=\sqrt{w_Y/w_X}\le1$. Then $(1-c)|Y|\le|X-cY|$, whence $|X-Y|\le2|X-cY|$. As $w_X\ge |X|^{p-2}$, we deduce $|X-Y|^p\le 2^p|F(X)-F(Y)|^2$. Averaging in both variables gives
\[
 \big[|\nabla u-[\nabla u]_{B_r}|^p\big]_{B_r}\le C\Psi(r)\le Cr^\kappa.
\]
The changes of normal coordinates are uniformly bounded in $C^2$. Passing to a fixed chart and comparing balls, the additional error is at most $Cr^p[|\nabla u|^p]_{B_r}\le Cr^{p\beta}$ by H\"older's inequality, with a uniform constant in the case of \eqref{eq.higherintegrability}. Campanato's characterization now gives a uniform H\"older exponent $\kappa/P_0$ for $\nabla u$ in the latter case.

\section{Example of infinitely many perturbed wells}\label{appendix.exampleinfinite}

\begin{proposition}[Explicit perturbations with infinitely many bumps]\label{prop:explicitinfinite}
Consider the target manifold $(N,h_0)$ constructed in Theorem \ref{thm:infinite-theorem}. Let $\theta,\, \varepsilon \in (0,1/4)$, $\beta\in C_c^\infty((\theta,1-\theta))$, and let $T$ be any smooth symmetric $(0,2)$-tensor on $\Sph^n\times\Sph^1$ with $\|T\|_{h_0}\le1$. Define for all $j$ the tensorial functions
\[
 \phi_j(t,x):=\varepsilon e^{-1/\ell_j^2}\beta\!\left(\tfrac{t-t_{j+1}}{\ell_j}\right) T(t,x) \text{ on } [t_{j+1},t_j],
\quad\phi_j\equiv 0 \text{ on } \Sph^1 \setminus [t_{j+1},t_j].
\]
Then for sufficiently small $\varepsilon>0$, depending on $\lambda,\, \psi$ and $\beta$, the metric $h=h_0+\sum_{j\ge0}\phi_j$ is smooth, positive definite and satisfies the hypotheses of Theorem~\ref{thm:infinite-perturb}. If $\beta\not\equiv0$, one may choose $T$ with non-zero mixed terms and non-symmetric $x$-dependence so that $h$ is neither a warped product over the circle nor rotationally symmetric.
\end{proposition}
\begin{proof}
Since the supports of the $\phi_j$'s lie in strict interiors of pairwise disjoint slabs, the sum is pointwise finite away from $t=0$. For every $r\ge0$, we can estimate
\[
\|\nabla^r\phi_j\|_{L^\infty}\le C_r\varepsilon  e^{-1/\ell_j^2} \ell_j^{-r}\longrightarrow 0.
\]
This proves the smoothness of $h$ and infinite-order flatness of $h-h_0$ at $0$.
On the support of $\beta((t-t_{j+1})/\ell_j)$, the ratio $s=(t-t_{j+1})/\ell_j$ lies in $[\theta,1-\theta]$, so $\psi(s)\ge c_{\psi,\theta}>0$. On that support, we can also bound
\[
 d(t):=1-f(t)^{-2}\ge c\lambda e^{-1/\ell_j^2},
\]
for a uniform $c>0$. Taking $\varepsilon$ sufficiently small yields $|\phi_j|_{h_0}\le\eta d(t)$ with some fixed $\eta\in(0,1)$. Thus metric $h$ can be bounded as a symmetric tensor, where $f(t)>1$, in the following way:
\[
 h\ge(1-\eta d(t))h_0>f(t)^{-2} h_0.
\]
In the last inequality we used $1-\eta d-(1-d)=(1-\eta)d>0$. From this we deduce the relation between the comasses where $f(t)>1$
\[
 |\Omega|_{h}\le f(t)^{-n}(1-\eta d(t))^{-n/2}<1.
\]
On the set $K$, we have $\phi_j=0$ and $f=1$, hence equality holds and the minimizing fibers remain isometrically round. This proves the two assumptions of Theorem~\ref{thm:infinite-perturb}.

For the last assertion choose a point where one of the rescaled bumps is non-zero. In normal coordinates $y$ for $h_0$ at this point take $T=c\,y_2^2\,\dd y_1\otimes\dd y_1$ near the origin and cut it off. We can add a mixed term with non-constant $x$-dependence away from this neighbourhood, keeping $\|T\|_{h_0}\le1$ by taking both terms small. At the origin only the curvature component $R_{1212}$ changes, up to the curvature symmetries. Since $h_0$ is locally conformally flat, at this point we have $(W_h)_{1212}=\tfrac{n-2}{n}(R_{1212}(h)-R_{1212}(h_0))\ne0$ for $c\ne0$.
On the other hand, the Weyl tensor still vanishes on the fiber at $t=0$. A warped product over the circle is conformal, after reparametrization, to a product. In this product the vanishing of the Weyl tensor is independent of the circle variable. Every circle obtained by fixing a point of the other factor meets the fiber at $t=0$, since it represents a generator of $\pi_1(N)$. This would force the Weyl tensor to vanish everywhere. The mixed term also excludes invariance under the standard rotations of $\Sph^n$.
\end{proof}

\begin{remark}
The perturbation vanishes in a neighborhood of each isolated minimizing fiber
and is flat along the accumulation fiber at $t=0$. All minimizing fibers remain totally geodesic.
Intermediate fibers can change under the perturbation.
\end{remark}

\section{Domain Riemannian manifolds}\label{appendix.manifold}
In this Appendix we show how to use exact conservation laws valid intrisically on a domain manifold $(M,g)$ to obtain our diameter estimate instead of flattening the equation and estimating the resulting error terms.
\medskip

Throughout this entire Appendix, we fix a smooth closed Riemannian manifold $(M^n,g)$ as domain. There are $r_*>0$
and $C_g<\infty$, uniform in $x\in M$, such that geodesic polar
coordinates about $x$, for $0<r<r_*$, satisfy
\begin{equation}\label{eq:polar-g}
 g=\dd r^2+r^2h_{x,r},\qquad
 \dd \mu_g=r^{n-1}J_x(r,\omega)\dd r\dd\omega,\qquad
 C_g^{-1}\le J_x\le C_g,\quad
 |\partial_r\log J_x|\le C_g r.
\end{equation}
The metrics $h_{x,r}$ on the spherical factor are uniformly equivalent to the round metric, and all their derivatives are uniformly controlled. Decrease
$r_*$ so that
\begin{equation}\label{eq:radialdiv}
 \Div (r\partial_r)
 =n+r\partial_r\log J_x\ge n/2.
\end{equation}
If $X_j$ is a target Killing vector field, we define the vector field $J_j:=(w\langle\dd u,X_j(u)\rangle)^{\sharp}$.
For $C^1$ solutions on a neighbourhood of the closed geodesic ball, the proof of Lemma~\ref{lem:generalflux}, with radial cut-offs in the geodesic distance, gives
\begin{equation}\label{eq:gflux}
 \Div  J_j=0,\qquad
 \int_{\partial B_r^g(x)}w\langle\partial_ru,X_j(u)\rangle=0.
\end{equation}
This was the main ingredient for Theorems~\ref{th.sphericaldiameter} and \ref{th.homogeneousdiameter}.
\begin{theorem}[Diameter estimates on geodesic annuli]\label{thm:geodesic}
Theorems~\ref{th.sphericaldiameter} and \ref{th.homogeneousdiameter} hold on
$A_g(x;a,b)=B_b^g(x)\setminus\overline{B_a^g(x)}$, $b\le r_*$, and
\[
 \gamma=\sup_{A_g(x;a,b)}r |\nabla u|_g.
\]
The constants in the estimate are independent of $a,b$ and $b/a$.
\end{theorem}
\begin{proof}
For a spherical target, the angular elliptic equation becomes
$\Div (\Upsilon\nabla_g\vartheta)=0$, with the same non-negative scalar
coefficient $\Upsilon=w(u_q^2+u_j^2)$ as before. On its zero set in the angular chart we have $w=0$, hence $d u=0$ and $d \vartheta =0$. The overlap of the images only uses the no-flux assumption expressed in \eqref{eq:gflux} together with testing the inequality with a function of the form $F(\vartheta)$.
Consequently, its proof and the angular first exit argument apply verbatim in this domain manifold $(M,g)$.

For a homogeneous target, we still test the no flux equation \eqref{eq:gflux} by $\eta^2 c_{j,q}(u)$ and subtract the induced surface average $[c_j]$ to obtain
\begin{equation}\label{eq:gcutoff1}
 \int\eta^2 w |\nabla u|_g^2\dd \mu_g
 \le C \sum_{j=1}^\ell \int_a^b|\eta'|^2 
\left(\int_{\partial B_r^g(x)}w|c_{j,q}(u)-[c_j](|x|)|^2\dd S_g\right)\dd r.
\end{equation}
Holder's and Poincar\'e's inequalities for $(\Sph^{n-1},h_{x,r})$ imply
\[
 \int_{\partial B_r^g(x)} |\nabla u|_g^{q-2} |c_{j,q}(u)-[c_j](|x|)|^2 \dd S_g\le C r^2 \int_{\partial B_r^g(x)} |\nabla u|_g^{q} \dd S_g,
 \qquad q=n,p.
\]
Here $q>n-1$, and the constants are uniform for $n\le p\le P$, and also for all $x \in M$ because of the setting valid in this Appendix. For the constant term we apply directly the Poincar\'e's inequality
\[
\int_{\partial B_r^g(x)} |c_{j,q}(u)-[c_j](|x|)|^2 \dd S_g\le C r^2 \int_{\partial B_r^g(x)} |\nabla u|_g^{2} \dd S_g.
\]
Once again, by using \eqref{eq.elementary3}, and integrating by parts, we obtain the Caccioppoli estimate for $\mathfrak{e}$ expressed in Lemma~\ref{lem:full}:
\begin{equation}\label{eq:gcutoff2}
 \int\eta^2 \mathfrak{e}\dd \mu_g\le C\int r^2|\eta'|^2 \mathfrak{e}\dd \mu_g. 
\end{equation}
The recurrence argument on dyadic (geodetic) annuli and the first exit arguments hold verbatim once we define
\[
 m_x(r)=\frac1{|\Sph^{n-1}|}\int_{\Sph^{n-1}}u(\exp_x(r\omega))\dd\omega,
\]

where $\dd\omega$ is round spherical measure. Differentiating
this average therefore involves only $\partial_r u$. The radial
identity was proved directly for geodesic balls in Lemma~\ref{lem:dilation}.
\end{proof}

\begin{proof}[Proof of Theorem \ref{th.epsilon} on Riemannian manifolds]
Choose normal coordinates at the center and put $g_R(y)=(g_{ij}(Ry))$ on $B_2$. Compactness and the normal-coordinate expansion give $\|g_R-I\|_{C^1(B_2)}\le C_g R^2$, uniformly in the center. Fix $r_*(M,g)\le\min\{1,\operatorname{inj}(M,g)/4\}$. For $R\le r_*$ apply the argument below on balls of radius $2s$ centered in $B_{R/2}(x_0)$, with $s=\theta R$, $0<\theta\le1/4$. Choose $\theta=\theta(n,N,M,g)$ small enough for the metric error on each such ball to be absorbed. The energy smallness holds on every subball. The estimates at scale $s$ give the estimate at scale $R$ with a constant depending on $\theta$. For the gradient seminorm, use the local estimate for pairs at distance less than $s/2$ and the gradient supremum otherwise. Changes between these normal coordinates have uniformly bounded derivatives through order two. Write the expansions $g^{ij}=\delta^{ij}+O(\kappa)$ and
$\sqrt{\det g}=1+O(\kappa)$, where $\kappa$ can be made uniformly as small as we wish. In these coordinates the flux integrand can be written as
\[
 \sqrt{\det g}\, w_{p,s^2\delta}^{(s^n \sigma)} (|\nabla u|_g^2)g^{ij}\partial_j u.
\]
In these coordinates $|g-I|\le C\kappa$. Since $0\le t\,a'(t)/a(t)\le P_0-2$ for $a(t)=w_{p,s^2\delta}^{(s^n \sigma)} (t^2)$, the difference from the Euclidean flux is bounded by $C\kappa\, a(|du|)|du|$. The growth bound $a(t)t\le C(1+t^{p-1})$ holds also when $n=2$. After multiplication by $\eta^{p-1}$ the error is bounded by $C\kappa(1+|\nabla v|^{p-1})$, using the identity preceding \eqref{eq.localizederror}. With $X=\|\nabla v\|_{p+\nu}$, its pairing with $\nabla\varphi$ in \eqref{eq.hodge} is at most $C\kappa(X^{p+\nu}+X^{1+\nu})$. Derivatives falling on the cutoff contribute terms bounded by $C(1+|du|^{p-1})$. The second fundamental form term is estimated as in \eqref{eq.localizederror}, using equivalence of the two metric norms.

We now choose $\kappa$ small enough to absorb the term $C\kappa X^{p+\nu}$ in the proof of Lemma~\ref{lemma.higherintegrability}. This gives the higher-integrability bound and hence the uniform oscillation estimate on interior coordinate balls. On $B_s(z)$ set
$v_s(y):=u(\exp_z(sy))$ and $g_s(y):=(g_{ij}(sy))$ in normal coordinates at $z$. Put $q:=n+\nu_0$ and recall that $P_0<q$
by the choice made in Lemma~\ref{lemma.higherintegrability}. The uniform $L^q$ bound for $dv_s$ and
\eqref{eq.energy-upper} ensure, on any interior geodesic balls of radius $r\le1$,
\[
 r^{p-n}E^{(s^n\sigma)}_{p,s^2\delta}(v_s;B_r,g_s)
 \le C\bigl(r^{n(1-2/q)}+r^{n(1-P_0/q)}\bigr).
\]
Here the volumes of the balls are bounded by $Cr^n$, uniformly in the
center $z$ and in the radius $s$. As in the Euclidean case, we fix $r>0$ so small that the right-hand side is at most $\varepsilon_{\rm I}^{P_0}\le\varepsilon_{\rm I}^{p}$ and the oscillation of $v_s$ on each such ball is below the small-image radius. The small-image comparison argument in the
proof of Theorem~\ref{th.epsilon} applies with the domain metric $g_s$.
The map thus minimizes on these balls. By scaling, the left-hand side is
$(sr)^{p-n}E^{(\sigma)}_{p,\delta}(u;B_{sr},g)$. Applying
\cite[Theorem~1.3(a)]{DML} on this geodesic ball of the fixed manifold
$(M,g)$, with the uniformity in $\sigma$ proved in
Appendix~\ref{appendix.uniformsigma}, we obtain the gradient estimate on
a concentric ball of radius $\tau_0sr$, for a uniform $\tau_0$. Since $s=\theta R$ and $r$ is fixed, covering $B_{R/2}(x_0)$ allows us to conclude \eqref{eq.c1alpha}, as desired.
\end{proof}

\section{Non-trivial flux versus no-neck property}\label{appendix.fluxvsneck}
In the following proposition, we construct a sequence of ($\alpha$-)harmonic maps (i.e. critical for the functionals in \cite{sac}) whose fluxes are infinitesimal but not null, and whose image diameter is not infinitesimal.
\begin{proposition}[Infinitesimal flux does not imply no-neck]
For $n=2$, there are $\alpha_L\searrow1$ and smooth $\alpha_L$-harmonic maps $u_L$ defined on Euclidean annuli $A(0;a_L,1)$ with $0<a_L<1$ and $a_L\searrow0$, valued into $\Sph^1$
whose $E_{2\alpha_L,0}$-energies, bubbling gradient norms and fluxes tend all to zero, whilst their image diameters equal $\pi$.
\end{proposition}
\begin{proof}
First of all we construct harmonic maps satisfying similar properties, and then modify them to construct the $\alpha$-harmonic maps of the thesis. For $L>1$, let $a_L:=e^{-L}$ and $A_L:=A(a_L,1)$, and define in polar coordinates $h_L(r,\omega)=e^{i \pi \tfrac{\log r}{L} }$. Since $\Delta\log r=0$ away from the
origin in dimension $n=2$, $h_L$ is a harmonic map into $\Sph^1$. Moreover, we can easily compute
its bubbling gradient norm and its energy as
\[
\sup_{A_L}r|\nabla h_L|=\tfrac\pi L,\qquad
D_2(h_L;A_L)=\tfrac{1}{2} (2\pi) \tfrac{\pi^2}{L^2}\int_{\exp(-L)}^1\frac{\dd r}{r}=\tfrac{\pi^3}{L}.
\]
The diameter of the image of $h_L$ is $\pi$. For the Killing vector field of $\Sph^1$, identified by a multiplication by $i$, we can compute $h_L$'s flux as
\[
 \int_{\partial B_r}\langle\partial_r h_L,i h_L\rangle\dd S
 =2\pi^2 r\frac1{Lr}=\frac{2\pi^2}{L}\ne0.
\]
Let us now set $\alpha_L:=1+e^{-4 L}$. For $c_L>0$, let $y_L:(0,\infty) \rightarrow \R$ be the unique positive solution of
\begin{equation}
r (1+y_L(r)^2)^{\alpha_L-1} y_L(r)=c_L,
\end{equation}
and choose $c_L$ so that
\[
\int_{a_L}^1 y_L(r) \dd r =\pi.
\]
Define
\[
\theta_L(r):= \int_1^r y_L(s) \dd s,
\]
and, in polar coordinates, the radial function
\[
 u_L(r,\omega)= e^{i \theta_L(r)}.
\]
By construction, $u_L$ is an $\alpha_L$-harmonic map into $\Sph^1$: the equation in polar coordinate becomes
\[
\tfrac{1}{r} \tfrac{d}{d r} \Big( r (1+y_L(r)^2)^{\alpha_L-1} y_L(r) \Big) =\tfrac{1}{r} \tfrac{d}{d r} c_L=0.
\]
By monotonicity of $y \mapsto (1+y^2)^{\alpha-1} y$, it must be
\[
\tfrac{\pi}{L} \le c_L \le \tfrac{\pi}{L} \Big(1 +\tfrac{\pi^2}{L^2 a_L^2} \Big)^{\alpha_L-1} \Longrightarrow c_L \longrightarrow 0.
\]
For what regards its bubbling gradient norm and its flux, we obtain
\[
\sup_{A_L}r|\nabla u_L|\le c_L,\qquad
\int_{\partial B_r} (1+|\nabla u_L|^2)^{\alpha_L-1}\langle\partial_r u_L,i u_L\rangle\dd S
 =2\pi c_L \ne0.
\]
The $p=2 \alpha_L, \delta_L=0$-energy of $u_L$ is (recall that our normalization differs from \cite{sac})
\[
E_{2 \alpha_L,0}(u_L;A_L)=\tfrac{1}{2 \alpha_L} \int_{A_L} [(1+|\nabla u_L|^2)^{\alpha_L}-1] \le \tfrac{1}{2} \int_{A_L} (1+|\nabla u_L|^2)^{\alpha_L-1} |\nabla u_L|^2 = \pi^2 c_L \rightarrow 0.
\]
Meanwhile, the diameter of the image of $u_L$
is $\pi$, concluding the proof, since we can rewrite $L(\alpha):=-\tfrac{1}{4} \log(\alpha-1)$.
\end{proof}

\paragraph{\texorpdfstring{AI disclosure.}{AI disclosure.}}
The authors made substantial use of ChatGPT (OpenAI) in developing
mathematical ideas and proof strategies. They also used it for
proof checking, literature searches and revisions of the manuscript. The authors
take full responsibility for the content of this paper.

\end{document}